\pdfoutput=1

\documentclass[11pt,letter]{amsart}

\usepackage[a4paper, total={5.5in, 9in}]{geometry}  
\usepackage{lipsum}
\usepackage{sidecap}
\usepackage{float}
\usepackage{tgtermes} 
\usepackage{color}
\usepackage{mathrsfs}
\usepackage{comment}

\usepackage{enumitem}
\newlist{myQuoteEnumerate}{enumerate}{2}
\setlist[myQuoteEnumerate,1]{label=(\alph*)}
\setlist[myQuoteEnumerate,2]{label=(\alph*)}

\usepackage[usenames,dvipsnames,svgnames,table]{xcolor}
\definecolor{awesome}{rgb}{1.0, 0.13, 0.32}

\definecolor{airforceblue}{rgb}{0.36, 0.54, 0.66}

\usepackage[dvipsnames]{xcolor}
\usepackage{amsmath,amssymb,latexsym}
\usepackage[utf8]{inputenc}
\usepackage[english]{babel}
\usepackage{booktabs}
\newtheorem{thm}{Theorem}[section]
\newtheorem{defii}{Definition}[section]
\newtheorem{thmm}{Theorem}[section]
\newtheorem{cor}{Corollary}[section]
\newtheorem{lem}{Lemma}[section]

\newtheorem{defi}{Definition}[section]
\newtheorem{note}{Notation}[section]

\newtheorem{remark}{Remark}[section]

\newtheorem{prop}{Proposition}[section]

\newcommand{\Mane}{Ma\~n\'e}

\usepackage{siunitx}
\usepackage{xcolor}
\usepackage{booktabs,colortbl, array}
\usepackage{pgfplotstable}

\definecolor{rulecolor}{RGB}{0,71,171}
\definecolor{tableheadcolor}{gray}{0.92}

\newcommand{\R}{\mathbb{R}}
\newcommand{\bS}{\mathbb{S}}
\newcommand{\cS}{\mathcal{S}}
\newcommand{\N}{\mathbb{N}}
\newcommand{\C}{\mathbb{C}}

\newcommand{\cF}{\mathcal{F}}
\newcommand{\cG}{\mathcal{G}}
\newcommand{\cQ}{\mathcal{Q}}
\newcommand{\cR}{\mathcal{R}}
\newcommand{\sB}{\mathscr{B}}
\newcommand{\cM}{\mathcal{M}}
\newcommand{\cO}{\mathcal{O}}
\newcommand{\Z}{\mathbb{Z}}
\newcommand{\heta}{\tilde{\eta}}

\newcommand{\hbrd}{\operatorname{hbrd}}

\newcommand{\diam}{\operatorname{diam}}

\newcommand{\udx}{\underline{x}}

\newcommand{\supp}{\operatorname{supp}}

\newcommand{\tJeta}{\tilde{J}_\eta}

\newcommand{\tsigma}{\tilde{\sigma}}

\newcommand{\bfm}{\mathbf{m}}
\newcommand{\bfK}{\mathbf{K}}
\newcommand{\kh}{\mathfrak{h}}
\newcommand{\rx}{\mathring{x}}
\newcommand{\ry}{\mathring{y}}
\newcommand{\rudx}{\mathring{\underline{x}}}

\newcommand{\D}{\mathbb{D}}
\renewcommand{\leq}{\leqslant}
\renewcommand{\le}{\leqslant}
\renewcommand{\geq}{\geqslant}
\renewcommand{\ge}{\geqslant}

\numberwithin{equation}{section}

\newcommand\quotient[2]{
        \mathchoice
            {
                \text{\raise1ex\hbox{$#1$}\Big/\lower1ex\hbox{$#2$}}%
            }
            {
                #1\,/\,#2
            }
            {
                #1\,/\,#2
            }
            {
                #1\,/\,#2
            }
    }

\definecolor{aurometalsaurus}{rgb}{0.43, 0.5, 0.5}
\definecolor{darkjunglegreen}{rgb}{0.1, 0.14, 0.13}
\definecolor{coolblack}{rgb}{0.0, 0.18, 0.39}
\definecolor{cobalt}{rgb}{0.0, 0.28, 0.67}

\usepackage{hyperref}
\hypersetup{
     colorlinks   = true,
     citecolor    = blue
}

\title[Entropy,dimension and Lyapunov exponents]{Entropy, dimension, and Lyapunov exponents for multi-valued conformal repellers}
\author{Xiaoran Li }
\author{Carlos Siqueira }
\author{Yiwei Zhang}

\date{\today}

\address[C. Siqueira]{Departamento de Matem\'atica, IME-UFBA.  Salvador -- BA, Brazil. CEP 40170-115
}
\email{carlos.siqueira@ufba.br}

\address[X.~Li]{The Division of Physics, Mathematics and Astronomy, California Institute of Technology, 1200 E California Blvd, Pasadena CA 91125, USA}
\email{xiaoran@caltech.edu}

\address[Y.~Zhang]{School of Mathematical Sciences and big data, Anhui University of Science and Technology, Huainan, Anhui 232001, P.R. China}
\email{zhangyw@aust.edu.cn}

\begin{document}

\hypersetup{linkcolor=cobalt}

\begin{abstract}

We develop a dimension theory for multivalued conformal repellers, a framework that includes rational maps
and certain holomorphic and antiholomorphic correspondences. For an invariant probability measure $\eta$ on
the graph, we distinguish the total entropy $H_{\eta}^{+}$, the escape entropy $H_{\eta}^{-}$, and the residual entropy
$H_{\eta}=H_{\eta}^{+}-H_{\eta}^{-}$. Under the stated ergodicity assumptions, we prove a Ma\~n\'e--Manning-type formula for the
projected measure $\mu$, namely $\operatorname{HD}(\mu)=H_{\eta}/\chi_{\eta}$, where $\chi_{\eta}$ is the Lyapunov exponent. The key ingredient is a
fixed-scale local entropy formula identifying $H_{\eta}$ with the exponential decay rate of $\mu$ on orbit-dependent
dynamical balls. We also introduce two pressure functions, defined using $H_{\eta}$ and $H_{\eta}^{+}$, respectively. If $t^F$ and
$t^\sigma$ are their zeros, then $t^F\leq \operatorname{HD}(\Gamma)\leq t^\sigma$, and the gap $t^\sigma-t^F$ is controlled by $H_{\eta}^{-}/\chi_{\eta}$. We illustrate the resulting
strict pressure gap for a unicritical correspondence.

\end{abstract}


\maketitle

\tableofcontents

\section{Introduction}

Many dynamical systems are naturally described not by a single-valued map
but by a correspondence: to each point $x$, one assigns a set $F(x)$ of
possible images, and an orbit is any sequence $(x_n)_{n\geq 0}$ satisfying
$x_{n+1}\in F(x_n)$. In complex dynamics, holomorphic correspondences
defined by polynomial relations
\[
P(z,w)=0
\]
extend rational maps and arise naturally in matings between rational maps
and Kleinian groups. The program initiated by Bullett and Penrose
\cite{Bullett1994} has led to a detailed theory of modular matings
\cite{bullett2020mating,bullett2022dynamics,bullett2024mating}.
Connections among algebraic correspondences, rational dynamics, Kleinian
groups, and Schwarz reflection dynamics are surveyed in the recent ICM
article of Lomonaco and Mukherjee \cite{LomonacoMukherjeeICM}; see also the
references therein. Anti-holomorphic correspondences arise naturally in
Schwarz reflection dynamics and anti-holomorphic matings
\cite{Mukherjee}. Another important class is formed by
the unicritical correspondences
\[
(w-c)^q=z^p,\qquad p>q\geq 1,
\]
whose hyperbolic dynamics, holomorphic motions, and Julia-set dimension
have been studied in
in~\cite{SS17,siqueira2022dynamics,Proc22}.
In a different direction, Herrero, Menares, and Rivera-Letelier have
recently studied the statistical properties of Hecke correspondences on
modular curves over both $\mathbb{C}$ and $\mathbb{C}_p$
\cite{HerreroMenaresRiveraLetelier}.

Several foundations of an ergodic theory for correspondences are already available. Invariant measures for set-valued dynamical systems were developed by Miller and Akin \cite{Miller1999Invariant}. Two companion papers, developed in parallel with the present work, investigate complementary aspects of the theory: a thermodynamic formalism for correspondences is established in \cite{li2023thermodynamic}, while conformal measures for holomorphic and anti-holomorphic correspondences are constructed in \cite{hemmingsson2024conformal}. Together, these works provide natural notions of invariance, entropy, pressure, and conformal measure. The present paper addresses a different but complementary geometric question: for an expanding conformal correspondence, which entropy controls the local dimension of a measure on the base space, and how is this entropy related to the Lyapunov exponent and the Hausdorff dimension of the repeller?

The main difficulty is intrinsic to multi-valued dynamics. A correspondence
$F$ does not determine a unique forward orbit on the base space. It does,
however, induce a single-valued shift $\sigma$ on the full orbit space
$\mathcal O_\omega(F)$. The entropy of this shift records two different
sources of complexity: the geometric expansion of local branches and the
proliferation of admissible forward choices. Consequently, simply replacing a
single-valued map by the orbit shift in the classical Ma\~n\'e--Manning,
Brin--Katok, and Bowen formulas does not isolate the part of entropy that
governs the geometry of the projected measure.

To separate these two contributions, we associate three entropies with an
invariant probability measure $\eta$ on the graph of a finite correspondence.
In the expansive setting considered below, the \emph{total entropy}
$H_\eta^+$ is the measure-theoretic entropy of the induced shift on the orbit
space. The \emph{escape entropy} $H_\eta^-$ measures the conditional
uncertainty involved in choosing a forward image. Their difference
\[
  H_\eta:=H_\eta^+-H_\eta^-
\]
is the \emph{residual entropy}. It removes the contribution created solely by
forward branching and retains the component associated with geometric
expansion on the base. Theorem~A proves that $H_\eta$ is affine. Moreover, when
$F$ is single-valued, $H_\eta^-=0$ and $H_\eta=H_\eta^+$ reduces to the
classical measure-theoretic entropy.
Our principal results show that the residual entropy is precisely the entropy
entering the dimension theory of multi-valued conformal repellers. Theorem \ref{sdfasdfcbbsfsasdf}
establishes a Brin--Katok formula in which $H_\eta$ is the exponential decay
rate of the projected measure on dynamical balls. Combining this local formula
with bounded distortion gives the Ma\~n\'e--Manning formula of Theorem~\ref{adfasdfqdsdsdxcc},
\[
  \operatorname{HD}(\mu)=\frac{H_\eta}{\chi_\eta},
\]
under the ergodicity assumptions stated there. We then introduce two geometric
pressure functions: $P_F$, defined using the residual entropy $H_\eta$, and
$P_\sigma$, defined using the total entropy $H_\eta^+$. If $t^F$ and $t^\sigma$
denote their respective zeros, Theorem \ref{asdfbbdasdfswd} proves the Bowen inequalities
\[
  t^F\leq \operatorname{HD}(\Gamma)\leq t^\sigma
\]
and bounds the gap $t^\sigma-t^F$ in terms of the escape entropy. Thus, unlike
the single-valued case, a single Bowen equation need not describe the
Hausdorff dimension. The unicritical correspondence at $c=0$ provides a
concrete example in which
$t^F=\operatorname{HD}(\Gamma)<t^\sigma$ and the escape entropy is strictly
positive.

The proof of the local entropy formula requires a method different from a
direct application of the Shannon--McMillan--Breiman or Brin--Katok theorem to
the orbit shift, since either route detects $H_\eta^+$ rather than
$H_\eta$. We instead develop a Jacobian theory for invariant measures on the
graph and combine it with bounded distortion, a Besicovitch--Morse covering
theorem, and a Lebesgue differentiation theorem adapted to dynamical balls.
This provides a direct comparison between the mass of a projected dynamical
ball and the accumulated Jacobian along a chosen orbit.

The framework includes classical single-valued conformal repellers, suitable
hyperbolic restrictions of the Bullett--Harvey correspondences~\cite{bullett2000mating,Bullett1994},
and genuinely multi-valued unicritical repellers near simple centers
\cite{siqueira2022dynamics,Proc22}. The mating correspondences considered in
\cite{bullett2020mating,bullett2022dynamics,bullett2024mating,Mukherjee}
motivate the broader setting, although the presence of parabolic periodic
points means that they are not, in general, covered directly by our uniformly
expanding hypotheses. Section~2 discusses these examples and the scope of the
main theorems in detail.

Let us begin by recalling the classical relations among entropy, Lyapunov
exponents, and Hausdorff dimension for hyperbolic rational maps. This will make
clear both the origin of our formulas and the precise role played by residual
entropy in their multi-valued extensions.

\subsection{Entropy, Lyapunov exponents, and Hausdorff dimension for hyperbolic
rational maps on the Riemann sphere}

Before turning to correspondences, we recall how metric entropy, Lyapunov
exponents and Hausdorff dimension are related in the
classical single-valued setting. Hyperbolic rational maps provide a model in
which these relations take particularly transparent forms. This discussion
will also indicate which part of the classical picture must be modified when
forward trajectories are no longer uniquely determined.

Let $\widehat{\mathbb C}$ be the Riemann sphere equipped with the spherical
metric, and let $f\colon\widehat{\mathbb C}\to\widehat{\mathbb C}$ be a rational
map of degree $D\geq 2$. We denote its Julia set by $J(f)$ and write
$\mathcal M_f(J(f))$ and $\mathcal M_f^e(J(f))$ for the sets of $f$-invariant
and ergodic $f$-invariant Borel probability measures supported on $J(f)$,
respectively. For $\nu\in\mathcal M_f(J(f))$, let $h_\nu(f)$ denote its
measure-theoretic entropy and set
\[
  \chi_\nu(f)
  :=\int_{J(f)}\log \lvert f'(z)\rvert_{\mathrm{sph}}\,d\nu(z),
\]
where $\lvert f'(z)\rvert_{\mathrm{sph}}$ is the norm of the derivative in the
spherical metric. We use the standard definition
\[
  \operatorname{HD}(\nu)
  :=\inf\bigl\{\operatorname{HD}(Y):Y\subset J(f)\text{ is Borel and }
  \nu(Y)=1\bigr\}.
\]

Recall that $f$ is \emph{hyperbolic} if
\[
  \operatorname{Post}(f)
  :=\overline{\bigcup_{n\geq 1}f^n(\operatorname{Crit}(f))}
\]
is disjoint from $J(f)$. Equivalently, $f$ is uniformly expanding on $J(f)$
with respect to a conformal metric defined on a neighborhood of $J(f)$. In
particular, $\chi_\nu(f)>0$ for every $\nu\in\mathcal M_f(J(f))$.

\subsubsection{The Ma\~n\'e--Manning formula}

The work of Manning~\cite{manning1984dimension} in the polynomial case and of
Ma\~n\'e~\cite{Mane1988} for rational maps yields the following dimension formula.

\begin{thmm}\label{thm:classical-mane-manning}
Let $f$ be a hyperbolic rational map on $\widehat{\mathbb C}$. Then, for every
$\nu\in\mathcal M_f^e(J(f))$,
\begin{equation}\label{eq:classical-mane-manning}
  \operatorname{HD}(\nu)=\frac{h_\nu(f)}{\chi_\nu(f)}.
\end{equation}
\end{thmm}

Formula~\eqref{eq:classical-mane-manning} is usually called the
Ma\~n\'e--Manning formula. Ma\~n\'e's result applies more generally to an
ergodic invariant measure of a rational map whenever its Lyapunov exponent is
positive.

Related formulas were obtained by Young~\cite{young1982dimension} for surface diffeomorphisms and, for piecewise monotone interval maps, by Hofbauer and Raith~\cite{hofbauer1992hausdorff}.

\subsubsection{The Brin--Katok local entropy formula}

For $x\in J(f)$, $r>0$, and $n\geq 1$, define the Bowen ball
\[
  B_n(x,r)
  :=\bigl\{y\in J(f):d(f^j(x),f^j(y))<r
       \text{ for }0\leq j<n\bigr\}.
\]
The Brin--Katok local entropy formula~\cite{brin1983katok} states that, for every
$\nu\in\mathcal M_f^e(J(f))$ and for $\nu$-almost every $x$,
\begin{equation}\label{eq:classical-brin-katok}
\begin{split}
  h_\nu(f)
  &=\lim_{r\downarrow 0}\liminf_{n\to\infty}
      -\frac{1}{n}\log\nu(B_n(x,r)) \\
  &=\lim_{r\downarrow 0}\limsup_{n\to\infty}
      -\frac{1}{n}\log\nu(B_n(x,r)).
\end{split}
\end{equation}
Thus, measure-theoretic entropy is the exponential decay rate of the mass of
sets of points that follow the same orbit segment.

\subsubsection{Pressure and Bowen's equation}

For $t\in\mathbb R$, consider the geometric pressure
\begin{equation}\label{eq:classical-pressure}
  P_f(t)
  :=P\!\left(f|_{J(f)},-t\log\lvert f'\rvert_{\mathrm{sph}}\right)
  =\sup_{\nu\in\mathcal M_f(J(f))}
       \bigl\{h_\nu(f)-t\chi_\nu(f)\bigr\}.
\end{equation}
For a hyperbolic rational map, thermodynamic formalism implies that $P_f$ is
real analytic, convex, and strictly decreasing, with $P_f(0)=\log D>0$ and
$P_f(t)\to-\infty$ as $t\to+\infty$. Hence it has a unique zero, denoted by
$t^*>0$. Bowen's equation, in the form proved for hyperbolic rational maps by
Ruelle~\cite{Ruelle}, is the following.

\begin{thmm}\label{thm:classical-bowen}
Let $f$ be a hyperbolic rational map on $\widehat{\mathbb C}$. Then
\begin{equation}\label{eq:classical-bowen}
  \operatorname{HD}(J(f))=t^*.
\end{equation}
\end{thmm}

The relation between Theorems~\ref{thm:classical-mane-manning} and
\ref{thm:classical-bowen} is worth making explicit. If $\nu_{t^*}$ is an
equilibrium state for the potential
$-t^*\log\lvert f'\rvert_{\mathrm{sph}}$, then
\[
  h_{\nu_{t^*}}(f)=t^*\chi_{\nu_{t^*}}(f).
\]
The Ma\~n\'e--Manning formula therefore gives
$\operatorname{HD}(\nu_{t^*})=t^*$, and hence
$t^*\leq\operatorname{HD}(J(f))$. The reverse inequality follows from the
standard pressure-covering argument, which uses inverse branches and bounded
distortion to construct covers of $J(f)$. Thus the upper bound is a geometric
consequence of pressure, rather than a consequence of the variational
principle alone.

The preceding formulas show that, for a single-valued conformal expanding
system, the same quantity $h_\nu(f)$ measures orbit complexity, governs local
mass decay, appears in the dimension formula, and enters geometric pressure.
For a correspondence these roles separate: the entropy of the orbit shift also
records the choice among several forward images. The residual entropy
introduced above is designed to remove this branching contribution when one
studies the geometry of the projected measure, while the total entropy remains
relevant to the pressure of the full orbit space.

Sections~\ref{alkjsdpfoijpqkjdfs}--\ref{subsec:BKformula} make this distinction precise. When the correspondence is
single-valued, the escape entropy vanishes and the residual and total entropies
coincide, so the classical Ma\~n\'e--Manning, Brin--Katok, and Bowen formulas are
recovered. In the genuinely multi-valued setting, the possible difference
between these two entropies is exactly what leads to the two pressure zeros and
to the Bowen inequalities of Theorem~\ref{asdfbbdasdfswd}.

\subsection{Total entropy, escape entropy, and residual entropy for correspondences}\label{alkjsdpfoijpqkjdfs}
We introduce several notions of entropy for correspondences, which serve as a cornerstone for precisely characterizing entropy escape in our main results.

In what follows, a \emph{correspondence} \( F \) on a Polish space (i.e., a completely metrizable separable space) \( X \) is a multivalued map that assigns to each point \( x \in X \) a closed subset \( F(x) \subset X \) such that its graph
\[
\cG(F) := \{(x, y) \in X^2 : y \in F(x)\}
\]
is a closed subset of the product space \( X^2 \).

For such a correspondence \( F \), we define the correspondence\footnote{The map \( F^{-1} \) is a correspondence on \( X \) because its graph is obtained by reversing the order of the two coordinates in the graph of \( F \). Thus, the graph of \( F^{-1} \) is closed in \( X^2 \).} \( F^{-1} \) on \( X \) by
\begin{equation*}
    F^{-1}(y) := \{ x \in X : y \in F(x) \}.
\end{equation*}

A correspondence $F$ is called \emph{finite} if there are positive constants $M$ and $M'$, such that for each $x  \in X$, we have
\begin{equation}\label{finite image preimage}
    \# F(x)\leqslant M \quad \text{ and } \quad \# F^{-1} (x) \leqslant M'.
\end{equation}

Given a correspondence \( F \) on \( X \), we call $(x_0, x_1 \dots, x_n) \in X^{n+1}$, where $n \geqslant 1$, a \emph{finite orbit of $F$} if $x_i \in F(x_{i-1})$ for all $i \in [1,n] \cap \Z$. We define the orbit space as
\begin{equation}
    \cO_\omega(F) := \{ (x_i)_{i=0}^\infty : x_{i+1} \in F(x_i) \text{ for all } i \geqslant 0 \}
\end{equation}
and equip it with the product topology.
There is a natural shift map \(\sigma\) on \(\cO_\omega(F)\) given by
\begin{equation}\label{sigma}
	\sigma(x_0, x_1, x_2, \dots) = (x_1, x_2, x_3, \dots),
\end{equation}
which is continuous on \(\cO_\omega(F)\).  

For any finite or infinite sequence \((x_j)\) in \( X \), define
\begin{equation}\label{adfadfqeoifasdfasdf}
	\pi_n(x_0, x_1, \dots) = x_n, 
	\quad \text{and} \quad  
	\pi_{n,n+1}(x_0, x_1, \dots) = (x_n, x_{n+1}).
\end{equation}

The domains of the maps in \eqref{adfadfqeoifasdfasdf} are intentionally left unspecified.  
For example, if \( m \) is a measure on \(\cG_F\), then the push-forward \( m \circ \pi_0^{-1} \) is meaningful only if the domain of \(\pi_0\) is taken to be \(\cG_F\).  
In a different context, if \( m \) is a measure defined on \(\cO_\omega(F)\), then the push-forward is well defined only if the domain of \(\pi_0\) is the entire orbit space \(\cO_\omega(F)\).

In the remainder of Section~\ref{alkjsdpfoijpqkjdfs}, we assume that \textbf{$X$ is a compact metric space and $F$ is a correspondence on $X$}.  

There are three natural spaces of invariant probability measures associated with $F$, namely  
$\cM_F$, $\cM_{2,F}$, and $\cM_{\omega,F}$. Since $X$ is compact, they can be defined as follows:  

\begin{enumerate}
    \item $\cM_{\omega,F}$ is the set of all invariant probability measures for the shift map 
    $\sigma: \cO_\omega(F) \to \cO_\omega(F)$, i.e.,
    \begin{equation*}
        \cM_{\omega,F} := \{ \nu : \nu \text{ is a Borel probability measure on } \cO_\omega(F) 
        \text{ with } \nu \circ \sigma^{-1} = \nu \}.
    \end{equation*}
    \item $\cM_{2,F}$ is the set of all projections of measures in $\cM_{\omega,F}$ onto $\cG_F$ via $\pi_{01}$, i.e.,
    \begin{equation*}
        \cM_{2,F} := \{ \eta : \eta \text{ is a Borel probability measure on } \cG(F) 
        \text{ with } \eta = \nu \circ \pi_{01}^{-1} \text{ for some } \nu \in \cM_{\omega,F} \}.
    \end{equation*}
    \item $\cM_F$ is the set of all projections of measures in $\cM_{2,F}$ onto $X$ via $\pi_0$, i.e.,
    \begin{equation*}
        \cM_F := \{ \mu : \mu \text{ is a Borel probability measure on } X 
        \text{ with } \mu = \eta \circ \pi_0^{-1} \text{ for some } \eta \in \cM_{2,F} \}.
    \end{equation*}
\end{enumerate}
While these definitions highlight the relationships among the three spaces and set the stage for the upcoming results, they are not intrinsic.
We provide the intrinsic formulations in Definition~\ref{def: invariant measures} and establish their equivalence to the previous ones in Proposition~\ref{3props: relations between invariant measure spaces}.

The set of extremal points in each space of invariant measures will be denoted with a superscript $e$, e.g., $\cM_{\omega,F}^{e}, \cM_{2,F}^{e},$ and $\cM_F^e$.

Throughout this paper, we use the following convention:  
\begin{itemize}
    \item $\mu$ always denotes a measure on $X$;  
    \item $\eta$ always denotes a measure on $\cG(F)$;
    \item $\nu$ always denotes a measure on $\cO_\omega(F)$.  
\end{itemize}

By a \emph{probability kernel} on $X$ we mean a map $\cQ$ that associates every $x \in X$ to a Borel probability measure $\cQ_x$ on $X$ such that $x\mapsto \cQ_x(A)$ is a Borel measurable function for any Borel set $A \subseteq X$.

Let $\eta \in \cM_{2,F}$. By Remark~\ref{tototo}, the projected measure 
\[
\mu := \eta \circ \pi_0^{-1}
\] 
belongs to $\cM_F$. According to Proposition~\ref{decompose a product measure on Polish spaces}, there exist unique (up to $\mu$-a.e. equality) probability kernels $\cQ$ and $\cR$
on $X$ such that
\begin{equation}\label{ndsa}
\eta(A \times B) = \int_{A} \cQ_x(B)\,\mathrm{d}\mu(x) 
= \int_{B} \cR_y(A)\,\mathrm{d}\mu(y),
\end{equation}
for all Borel sets $A,B \subseteq X$.  
We refer to $\cQ$ and $\cR$ as the \emph{forward kernel} and the \emph{backward kernel} of $\eta$, respectively.  

For a probability measure $m$ on a space, we define its \emph{information entropy} as follows:
\begin{equation}\label{defeq: information entropy}
	H(m) := \begin{cases}
	    \sum_{x :\, m(x) > 0} -m(x) \log m(x) \;\geqslant 0, & \text{ if } m \text{ is purely atomic,}\\
        +\infty, & \text{ otherwise}.
	\end{cases} 
\end{equation}
By Jensen’s inequality, if a set with $p \in \mathbb{N}$ elements has total measure $1$, then
\[
H(m) \leqslant \log p.
\]

For the forward and backward kernels $\cQ$ and $\cR$ above, Proposition~\ref{decompose a product measure on Polish spaces} implies that $\cQ_x$ is supported on $F(x)$ and $\cR_x$ is supported on $F^{-1} (x)$ for $\mu$-a.e.~$x \in X$. If $F$ is finite such that \eqref{finite image preimage} holds, then
\begin{equation}\label{logM}
    H(\cQ_x) \in [0, \log M] \;\; \text{and} \;\; H(\cR_x) \in [0, \log M'] \quad \text{for $\mu$-a.e.~$x \in X$}.
\end{equation}
This guarantees that the entropies defined below are finite when $F$ is finite.

\begin{defi}
Let $F$ be a correspondence on a compact metric space $X$, and let $\eta \in \cM_{2,F}$.  
Suppose $\mu = \eta \circ \pi_0^{-1} \in \cM_F$, and let $\cQ, \cR$ be the forward and backward kernels of $\eta$.  

The \emph{total entropy} and the \emph{escape entropy} of $\eta$ are defined by
\begin{equation}\label{defeq:totalescapeentropy}
    H^+_\eta := \int_X H(\cR_x)\,\mathrm{d}\mu(x) \in [0,+\infty] 
    \quad \text{and} \quad 
    H^-_\eta := \int_X H(\cQ_x)\,\mathrm{d}\mu(x) \in [0,+\infty],
\end{equation}
respectively.
If, moreover, $F$ is finite, we define
the \emph{residual entropy} of $\eta$ as
\begin{equation}\label{equ:residueentropy}
    H_\eta := H^+_\eta - H^-_\eta.
\end{equation}
\end{defi}
By \eqref{logM}, when $F$ is finite (with two positive constants $M$ and $M'$ as in \eqref{finite image preimage}), we have
\begin{equation}\label{logM2}
    H_\eta^- \in [0, \log M] \quad \text{ and } \quad H_\eta \leq H_\eta^+ \in [0, \log M'].
\end{equation}

These quantities satisfy the following properties:

\begin{thm}\label{thm: properties of entropies}
Let $F$ be a finite correspondence on a compact metric space $X$. Then:
\begin{enumerate}
    \item 
    If $F$ is single-valued, then $H^-_\eta = 0$ for all $\eta \in \cM_{2,F}$.  
    Moreover, if $F$ is also expansive, then
    \[
    H^+_\eta = H_\eta = h_{\eta \circ \pi_0^{-1}}(F),
    \]
    where the right-hand side denotes the classical measure-theoretic entropy.  
    \item The residual entropy $H_\eta$ is affine in $\eta \in \cM_{2,F}$.  
    That is, if $m$ is a Borel probability measure on $\cM_{2,F}$, then 
    \[
    \rho := \int \eta \,\mathrm{d}m(\eta) \in \cM_{2,F},
    \]
    and
    \begin{equation}\label{vkkvkkk}
        H_\rho = \int H_\eta \,\mathrm{d}m(\eta).
    \end{equation}
\end{enumerate}
\end{thm}

Although the entropies are well-defined for all finite correspondences $F$ on a compact metric space $X$, we now assume further that $F$ is a correspondence such that the shift map $\sigma$ on $\cO_\omega (F)$ is expansive\footnote{See Corollary~\ref{lem:expansive} for the definition of expansiveness. The condition ``$\sigma : \cO_\omega (F) \rightarrow \cO_\omega (F)$ is expansive'' is not so direct for $F$, but some direct characterization of $F$ implies this condition. For example, if for any two distinct orbits $(x_i)_{i=0}^\infty,\, (y_i)_{i=0}^\infty \in \cO_\omega (F)$, there exists $n \in \N$ such that the distance between $x_n$ and $y_n$ is greater than a constant $\delta$ not depending on the orbits, then $\sigma$ is expansive.}, in which case the Rokhlin formula (Theorem~\ref{thm: rokhlin formula}) holds, leading to some special interpretations\footnote{When $\sigma$ is not expansive, some of the interpretations are not appropriate. For example, the residual entropy in \eqref{equ:residueentropy} may be negative.} for the entropies:

First, Theorem~\ref{thm: rokhlin formula} shows that the total entropy $H^+_\eta$ is the measure-theoretic entropy of the shift map $\sigma$ on the full orbit space $\cO_\omega (F)$ under a measure induced by $\eta$. This entropy is driven by two characteristics of $F$: expansion and multi-valuedness. Specifically, the expansion of $F$ drives that of $\sigma$, while its multi-valuedness expands the orbit space by creating branching forward trajectories.

The escape entropy $H_\eta^-$ is defined as the average of $H(\cQ_x)$, where $\cQ$ is the forward kernel of $\eta$. Because $H(\cQ_x)$ measures the uncertainty of the distribution $\cQ_x$, $H_\eta^-$ evaluates the expected conditional uncertainty of $y \in F(x)$ given $x$ for a pair $(x,y) \in \cG (F)$ sampled from $\eta$. Thus, $H_\eta^-$ perfectly captures the multi-valuedness of $F$ with respect to $\eta$.

Finally, the residual entropy $H_\eta$ arises solely from the expansion of $F$. Heuristically, $H_\eta$ can be viewed as \emph{the measure-theoretic entropy of a hypothetical single-valued map comprising all local branches of $F$} with respect to $\eta$. This interpretation makes sense in four respects: 
First, since the total entropy incorporates the enlarged orbit space $\cO_\omega(F)$ and the escape entropy quantifies the multi-valuedness of $F$, their difference, the residual entropy, naturally corresponds to a single-valued analog of $F$.
Second, $H_\eta$ reduces to the classical measure-theoretic entropy when $F$ is single-valued (Theorem~\ref{thm: properties of entropies}(1)).
Third, $H_\eta$ preserves the affineness of classical entropy (Theorem~\ref{thm: properties of entropies}~(2)), an essential property for proving the classical Bowen formula, whereas $H_\eta^+$ and $H_\eta^-$ generally lack this property.
Fourth, $H_\eta$ naturally plays the role of classical entropy in our Mañé-Manning (Theorem~\ref{adfasdfqdsdsdxcc}) and Brin-Katok formulas (Theorem~\ref{sdfasdfcbbsfsasdf}).

\subsection{Entropy, Lyapunov exponent and dimension for Multi-valued conformal repellers}\label{sec_entropymultivalue}

\begin{defii}[\bf Multi-valued conformal repeller]\normalfont \label{sdgsdgweldb}
    Let $\alpha \in (0,1]$, $\epsilon_0 >0$, and $S$ be a real, finite-dimensional connected complete conformal manifold equipped with a conformal metric\footnote{We refer to Section~\ref{asdgasoiugscvxd} for the exact notions of conformal manifolds and conformal metrics employed here.} $\mathfrak{g}$. Let $\Gamma$ be a non-empty compact subset of $S$ and $U_{\epsilon_0} (\Gamma)$ be its $\epsilon_0$-neighborhood, i.e.,
    \begin{equation*}
        U_{\epsilon_0} (\Gamma) := \{ x \in S: d(x,y) <\epsilon_0 \text{ for some } y \in \Gamma \},
    \end{equation*}
    where $d(x,y)$ refers to the length of the shortest geodesic between $x$ and $y$.
    Let $F$ be a correspondence on $U_{\epsilon_0} (\Gamma)$.
    We say that $(\Gamma, F)$ is a \emph{$C^{1 +\alpha}$ multi-valued conformal repeller} with expansion rate $\lambda >1$ and expansive constant $\epsilon_0$ if there exist integers $M, M'\geqslant 1$ and a family of diffeomorphisms onto their images
    \begin{equation*}
        \{ g_{yx} : U_{\epsilon_0} (y) \rightarrow U_{\epsilon_0} (x) \}_{x, y \in \Gamma,\, y \in F(x)},
    \end{equation*}
    where $U_{\epsilon_0} (x)$ and $U_{\epsilon_0} (y)$ are $\epsilon_0$-neighborhoods of $x$ and $y$, respectively,
    such that the following properties hold:
    \begin{enumerate}
        \item[(a)] (Backward invariance) $F^{-1} (\Gamma) =\Gamma$, i.e., for each $x \in \Gamma$, we have $F(x) \cap \Gamma \neq \emptyset$ and $F^{-1} (x) \subseteq \Gamma$;
        \item[(b)] (Finiteness) For each $x \in \Gamma$, we have $\# F(x) \cap \Gamma \leqslant M$ and $\# F^{-1} (x) \leq M'$;
        \item[(c)] (Separation of preimages) For any $y \in \Gamma$ and distinct preimage points $x_1, x_2 \in F^{-1} (y)$, we have $d(x_1, x_2) >4 \epsilon_0$;
        \item[(d)] (Existence of local backward branches) For any $y \in \Gamma$ and $z \in U_{\epsilon_0} (y)$, we have
        \begin{equation*}
            F^{-1} (z) =\{ g_{yx} (z) :x \in F^{-1} (y) \}.
        \end{equation*}
        \item[(e)] (Conformality and $\lambda$-expansion) For each $x,y \in \Gamma$ with $y \in F(x)$ and any $z \in U_{\epsilon_0} (y)$, the linear map $g_{yx}' (z)$ is conformal and contracting in the sense that
        \begin{equation*}
        \|g_{yx}' (z)\|_{\mathfrak{g}} \in (0, \lambda^{-1}) \  \text{ and } \ 
        |g_{yx}' (z) v|_{\mathfrak{g}} = \|g_{yx}' (z)\|_{\mathfrak{g}} \cdot |v|_{\mathfrak{g}} \text{ for all } v \in T_z S.
        \end{equation*}
        \item[(f)] ($C^{1+\alpha}$) For each $x,y \in \Gamma$ with $y \in F(x)$, the map $z \mapsto \|g_{yx}' (z)\|_{\mathfrak{g}}$ is $\alpha$-H\"older continuous on $U_{\epsilon_0} (y)$.
    \end{enumerate}
\end{defii}

When $(\Gamma, F)$ is a $C^{1+\alpha}$ multi-valued conformal repeller with expansion rate $\lambda >1$ and expansive constant $\epsilon_0$, we will use the following notations throughout the paper.
\begin{note}
    Let $F_\Gamma$ be the correspondence on $\Gamma$ given by
    \begin{equation*}
        F_\Gamma (x) := F(x) \cap \Gamma \quad \text{ for all } \quad x \in \Gamma.
    \end{equation*}
\end{note}
\begin{note}\label{notaor2}
    We use the family of diffeomorphisms onto their images $\{ g_{yx} \}_{x, y \in \Gamma,\, y \in F(x)}$ satisfying (d)-(f) in Definition~\ref{sdgsdgweldb} to denote the local backward branches of $F$. The property (d) implies that for $x, y \in \Gamma$ with $y \in F(x)$, we have $g_{yx} (y) \in F^{-1} (y) \cap U_{\epsilon_0} (x)$, and from (c), we can see that $x$ is the only point in $F^{-1} (y) \cap U_{\epsilon_0} (x)$, thus
    \begin{equation}\label{gyxy=x}
        g_{yx} (y) =x.
    \end{equation}
    For a finite orbit $(x_0, \dots, x_n)$ of $F_\Gamma$, define the composition of the local backward branches of $F$ along the finite orbit as follows:
    \begin{equation*}
        g_{x_n \dots x_1 x_0} = g_{x_1 x_0} \circ g_{x_2 x_1} \circ \cdots \circ g_{x_n x_{n-1}} : U_{\epsilon_0} (x_n) \rightarrow U_{\epsilon_0} (x_0).
    \end{equation*}
  It is a diffeomorphism onto its image. The property (e) implies
    \begin{equation}\label{veffb117}
        \| g_{x_n \dots x_0} ' \|_\mathfrak{g} < \lambda^{-n}.
    \end{equation}
    For $x, y \in \Gamma$ with $y \in F(x)$, define the local forward branch of $F$ sending $x$ to $y$ \footnote{That $F_{xy}$ indeed sends $x$ to $y$ follows from \eqref{gyxy=x}.} as
    \begin{equation*}
        F_{xy} =g_{yx}^{-1} : g_{yx} (U_{\epsilon_0} (y)) \rightarrow U_{\epsilon_0} (y).
    \end{equation*}
    It is a diffeomorphism. For any $x,y \in \Gamma$ with $y \in F(x)$ and any $z \in g_{yx} (U_{\epsilon_0} (y))$, by (e) and (d), we have $w :=F_{xy} (z) \in F(z)$,
    \begin{equation}\label{erg21}
        F_{xy} ' (z) =g_{yx} '(w)^{-1} \; \text{ is conformal and } \; \| F_{xy} ' (z) \|_\mathfrak{g} = \| g_{yx} '(w) \|_\mathfrak{g}^{-1} > \lambda.
    \end{equation}
\end{note}

The \emph{Lyapunov exponent} of $F$ with respect to a measure $\eta \in \cM_{2, F_\Gamma}$ is defined as
\begin{equation}\label{eq:defchi}
    \chi_{\eta} := \int_{\mathcal{G} (F_\Gamma)} \log \|F_{x_0 x_1}'(x_0) \|_{\mathfrak{g}} d\eta(x_0, x_1) \geq \log \lambda.
\end{equation}

Ma\~n\'e-Manning formula for multi-valued conformal repellers is stated as follows.

\begin{thm}[\bf Ma\~n\'e-Manning formula] \label{adfasdfqdsdsdxcc}
Let $\alpha \in (0,1]$ and $(\Gamma, F)$ be a $C^{1+\alpha}$ multi-valued conformal repeller. Suppose $\eta \in \cM_{2,F_{\Gamma}}$ and $\mu := \eta \circ \pi_0^{-1} \in \cM_{F_\Gamma}$ satisfy one of the following:
\begin{enumerate}
    \item There exists $\nu \in \cM_{\omega, F_\Gamma}^e$ with $\eta =\nu \circ \pi_{01}^{-1}$ and $\mu =\nu \circ \pi_0^{-1}$;
    \item $\mu \in \cM_{F_\Gamma}^e$ and $\eta \in \cM_{2,F_\Gamma}$ is arbitrary such that $\mu = \eta \circ \pi_0^{-1}$.
\end{enumerate}
Then
\begin{equation}\label{equ:mane-manningformula}
H_{\eta}\geq 0,~~\chi_{\eta}>0 \quad \mbox{and}\quad
\operatorname{HD}(\mu) = {H_{\eta}/\chi_{\eta}}. 
\end{equation}
\end{thm}
It is worth noting that by Proposition~\ref{prop: extreme points}, for every $\mu \in \cM_{F_\Gamma}^{e}$, there exists $\eta \in \cM_{2,F_\Gamma}$ such that $\mu = \eta \circ \pi_0^{-1}$, so such $(\mu, \eta)$ satisfies (2) in Theorem~\ref{adfasdfqdsdsdxcc}. In contrast to hyperbolic rational maps, it is possible in \eqref{equ:mane-manningformula} that $\operatorname{HD}(\mu) =H_\eta =0$.  

\medskip

Based on Theorem \ref{adfasdfqdsdsdxcc}, we can further investigate the Bowen (in)equalities for multi-valued conformal repellers. For either the correspondence $F$ or the shift map $\sigma$ on the orbit space, define the associated \emph{pressure functions} by 
\begin{equation}\label{equ:zeropressurelow}
P_F (t): = \sup \bigl\{ H_\eta   -t \chi_\eta  : \eta \in \cM_{2,F_\Gamma} \bigr\}, \quad \forall t\in\mathbb{R},
\end{equation}
\begin{equation}\label{equ:zeropressureupper}
P_\sigma (t)
:=\sup \bigl\{ H^{+}_{\eta} -t\chi_\eta  : \eta \in \cM_{2,F_\Gamma} \bigr\},\quad\forall t\in \mathbb{R}.
\end{equation}
From Proposition \ref{lkjasdfopijakjlsdfcsdcc}, the pressure functions $P_\sigma$ and $P_F$ are non-negative at $t=0$, continuous, convex, strictly decreasing, diverging to $-\infty$ as $t\to +\infty$, and have unique zeros, denoted by $t^\sigma$ and $t^F$, respectively. Moreover,  $P_\sigma (t) \geqslant P_F (t)$ for all $t \in \R$ and $0 \leqslant t^F \leqslant t^\sigma$.

\begin{thm}[\bf Bowen inequality]\label{asdfbbdasdfswd} 	Let $(\Gamma , F)$ be a $C^{1+\alpha}$ multi-valued conformal repeller.  Let $t^{\sigma}$ and $t^{F}$ be the unique zeros of  the pressure functions $P_\sigma$ and $P_F$. Then we have 
    \begin{equation}\label{equ:dimensioninequality}
    t^F \leqslant \operatorname{HD}(\Gamma) \leqslant  t^\sigma \textrm{\  \ and  \ }  t^{\sigma} - t^{F} \leqslant H^{-}_{\eta}/\chi_{\eta}
    \end{equation}
\noindent for any $\eta$ in $\cM_{2, F_\Gamma}$ such that \( H^{+}_{\eta} - t^\sigma \chi_{\eta}=0.\) \footnote{Such \( \eta\) always exists by Proposition~\ref{prop:VP}.} In particular, if $\# F(x) \cap \Gamma \leq M$ for all $x \in \Gamma$ and $\lambda >1$ is an expansion rate of $(\Gamma, F)$, then \eqref{logM2} and \eqref{eq:defchi} imply
\begin{equation}\label{equ:dimensiongap}
    t^{\sigma} - t^{F} \leqslant \log M /\log \lambda.
\end{equation}
\end{thm}

The lower bound of \eqref{equ:dimensioninequality} follows immediately from Theorem~\ref{adfasdfqdsdsdxcc} and the affineness of $H_\eta$. To bound $\operatorname{HD}(\Gamma)$ from above, we first apply the variational principle for the shift map to derive a topological formulation of $P_\sigma$, and then use a topological argument.

We have two remarks on Theorem \ref{asdfbbdasdfswd} as follows. 

First, there exists a multi-valued conformal repeller $(\Gamma,F)$ with
\begin{equation}\label{equ:counterexample}
t^{F}=\operatorname{HD} (\Gamma)<t^{\sigma},
\end{equation}
see Proposition~\ref{prop:unicriticalfamily} and Remark~\ref{coa03},
but it is an open problem whether the classical Bowen formula for single-valued systems can be generalized to all $C^{1+\alpha}$ multi-valued conformal repellers $(\Gamma, F)$ as $\operatorname{HD} (\Gamma) =t^F$.

Second,  two natural assumptions can be proposed to get an equality expression \eqref{vern32} for $\operatorname{HD} (\Gamma)$. To be more precise, let $(\Gamma, F)$ be a $C^{1+\alpha}$ multi-valued conformal repeller with expansive constant $\epsilon_0 >0$ and expansion rate $\lambda >1$. Define correspondences $F^n \, (n \in \N)$ on $U_{\epsilon_0} (\Gamma)$ inductively as follows:
\begin{equation*}
    F^1 :=F,\quad F^{n+1} (x) =\bigcup_{y \in F(x)} F^n (y), \, \text{ for all } x \in U_{\epsilon_0} (\Gamma).
\end{equation*}
We let $t^{\sigma, n}$ and $t^{F,n}$ be the corresponding zeros by replacing $F$ with $F^n$ and assume
\begin{enumerate}
    \item For each $n \in \N$, $(\Gamma, F^n)$ is a $C^{1+\alpha}$ multi-valued conformal repeller;
   \item The number of images under\footnote{Note that $F_\Gamma^n (x) =F^n (x) \cap \Gamma$ for all $x \in \Gamma$ due to $F^{-1} (\Gamma) =\Gamma$.} $F_\Gamma^n$ grows subexponentially in $n$, i.e., 
    \begin{equation}\label{eq: subexponantial}
        \lim_{n \to +\infty} \frac{1}{n}\log \sup_{x \in \Gamma} \# F^n (x) \cap \Gamma =0.
    \end{equation}
\end{enumerate}
Then by conformality, $\lambda^n$ is an expansion rate for $F^n$, so \eqref{equ:dimensiongap} in Theorem~\ref{asdfbbdasdfswd} implies
    \begin{equation*}
        t^{\sigma, n} -t^{F,n} \leqslant \frac{\log \sup_{x \in \Gamma} \# F^n (x) \cap \Gamma}{n \log \lambda},
    \end{equation*}
which goes to 0 as $n \to +\infty$ by \eqref{eq: subexponantial}. Then \eqref{equ:dimensioninequality} in Theorem~\ref{asdfbbdasdfswd} implies
\begin{equation}\label{vern32}
    \operatorname{HD}(\Gamma) =\lim_{n \to +\infty} t^{\sigma, n} =\lim_{n \to +\infty} t^{F,n}.
\end{equation}

\subsection{Proof strategy of Theorem \ref{adfasdfqdsdsdxcc} and the Brin-Katok formula}\label{subsec:BKformula}
In this section, we explain the proof strategy of Theorem~\ref{adfasdfqdsdsdxcc}.

In the setting of a $C^{1+\alpha}$ multi-valued conformal repeller $(\Gamma, F)$ on a conformal manifold $S$, \emph{Bowen's dynamical balls} are defined as
\begin{equation}\label{dynamical level}
    B_n(\udx, \delta) := g_{x_n \dots x_0} (B(x_n, \delta)) \subset S
\end{equation}
for any $\delta \in (0,\epsilon_0)$, $n \in \N$, and $\udx =(x_i)_0^\infty \in \cO_\omega (F_\Gamma)$, where $g_{x_n \dots x_0}$ is the inverse branch along the finite orbit $(x_0, \dots, x_n)$ introduced in Notation~\ref{notaor2}.

Following \Mane's proof of the \Mane-Manning formula for hyperbolic rational maps \cite{Mane1988}, we prove Theorem~\ref{adfasdfqdsdsdxcc} using the bounded distortion property for the dynamical balls (Theorem~\ref{bounded distortion for Euclidean dynamic balls}~(1)) and the following Brin-Katok formula:

\begin{thm}[\bf Brin-Katok formula]\label{sdfasdfcbbsfsasdf}

Let $\alpha \in (0,1]$, $(\Gamma, F)$ be a $C^{1+\alpha}$ multi-valued conformal repeller, and $\eta \in \cM_{2,F_\Gamma}$. Then we have $H_{\eta}\geq 0$. 
Moreover,
if
\begin{equation}\label{propery:theoremE}
\eta =\nu \circ \pi_{01}^{-1}~~\mbox{for some}~~\nu \in \cM_{\omega, F_\Gamma}^e
\end{equation}
and we let
$\mu := \eta \circ \pi_0^{-1} \in \cM_{F_\Gamma}$,
then there exists a constant $\epsilon_3>0$ depending only on $(\Gamma, F)$, such that for every $\delta \in (0, \epsilon_3)$, the following holds for $\nu$-almost every $\udx \in \cO_\omega (F_\Gamma)$:
\begin{equation}\label{vwh93a}
    \lim_{n \to +\infty} -\frac{1}{n} \log \mu (B_n (\udx, \delta)) = H_{\eta}.
\end{equation}
\end{thm}

Analogous to Theorem \ref{adfasdfqdsdsdxcc}, by Proposition~\ref{prop: extreme points}~(2), for every $\eta\in \cM_{2,F_\Gamma}^{e}$, there exists $\nu \in \cM_{\omega, F_\Gamma}^e$ satisfying \eqref{propery:theoremE}.

The proof of Theorem \ref{sdfasdfcbbsfsasdf} is the most technical part of the paper.
In the formal proof, due to the simplicity of Euclidean geometry, rather than using Bowen's dynamical balls, we introduce \emph{dynamical balls in coordinate charts} (defined in Section~\ref{sct_dynamical_balls_in_coordinate_charts}). We first prove that the two versions of \eqref{vwh93a} are equivalent, and then establish \eqref{vwh93a} using these new dynamical balls. However, for simplicity in this overview, we will not distinguish between the two types.

First, note that $-\log \mu (B_n (\udx, \delta))$ is approximately the sum of $n$ terms of the form 
\begin{equation}\label{garv}
     \log \frac{\mu (B_k (\sigma(\underline{z}), \delta))}{\mu (B_{k+1} (\underline{z}, \delta))}.
\end{equation}
Since for large $k$, the dynamical ball $B_{k+1} (\underline{z}, \delta)$ is very small and
\begin{equation*}
    F_{z_0 z_1} (B_{k+1} (\underline{z}, \delta)) =B_k (\sigma (\underline{z}), \delta),
\end{equation*}
we expect the ratio in \eqref{garv} to approximate the Radon-Nikodym derivative $\mathrm{d} \mu '_{\mathrm{a}} /\mathrm{d} \mu$, where $\mu' :=\mu \circ F_{z_0 z_1}$ and $\mu '_{\mathrm{a}}$ denotes the absolutely continuous part of $\mu '$ with respect to $\mu$. Such Radon-Nikodym derivative is called the \emph{Jacobian} and will be studied in Section~\ref{sct_Jacobian}.

To analyze further, we will establish the Besicovitch-Morse covering property for dynamical balls (Theorem~\ref{thm:BM-dynamical-balls}). This property implies a Lebesgue differentiation theorem for dynamical balls, which can realize the approximation expected above (Theorem~\ref{thm:corrected-jacobian}). It also allows us to estimate the accumulated log-error between the ratio in \eqref{garv} and the Jacobian. Then \eqref{vwh93a} will follow from the estimation of such accumulated log-error.

\subsection{Organization of the Paper}
In Section~\ref{sect:application}, we give two families of examples to which our results apply. In Section~\ref{sct: Invariant measures for correspondences}, we study the three spaces of invariant measures $\cM_F$, $\cM_{2,F}$, and $\cM_{\omega,F}$ for correspondences and the Jacobians for invariant measures. In Section~\ref{asdgasoiugscvxd}, we establish some geometric properties (bounded distortion and convexity) of dynamical balls of multi-valued conformal repeller and prove the Besicovitch–Morse Covering property and a Lebesgue Differentiation Theorem for dynamical balls. In Section~\ref{sct:BD}, we prove Theorems~\ref{sdfasdfcbbsfsasdf} and~\ref{adfasdfqdsdsdxcc}. In Section~\ref{lkjaspoiakjjjhsdhfscefd}, we study the pressure functions \eqref{equ:zeropressurelow}  and \eqref{equ:zeropressureupper} and prove Theorem~\ref{asdfbbdasdfswd}. In Section~\ref{sct: Proof of TheoremA}, we use tools from probability theory and information theory to prove Theorem~\ref{thm: properties of entropies}.

\section{Applications of our main results} \label{sect:application}
In this section, we apply our results to distinct classes of conformal expanding repellers arising in the study of algebraic  correspondences.

\subsection{Single-valued conformal repellers}\label{sct_Single-valued conformal repellers}

We say that a ($C^{1+\alpha}$) multi-valued conformal repeller \((\Gamma,F)\), as defined in Definition~\ref{sdgsdgweldb}, reduces to a \emph{single-valued conformal repeller} if
\[
F(x)\cap \Gamma
\]
is a singleton for every \(x\in\Gamma\).

This concept includes the classical \emph{conformal repeller} introduced by Ruelle \cite[p.~146]{Ruelle78}.
In particular, if \(f:\widehat{\mathbb{C}}\to\widehat{\mathbb{C}}\) is a hyperbolic rational map and \(J(f)\) denotes its Julia set, then the pair \((J(f),f)\) forms a single-valued conformal repeller.

For every single-valued conformal repeller \((\Gamma,F)\), there is no entropy escape, and the residual entropy reduces to the classical measure-theoretic entropy of \(F\). Consequently, Theorems~\ref{adfasdfqdsdsdxcc} and~\ref{asdfbbdasdfswd} reduce to the following proposition, originally due to Ruelle \cite{Ruelle}.
\begin{prop}\label{sdfasdfcbbsfsasde}
Let \((\Gamma,F)\) be a single-valued conformal repeller. Then, for every
\(\nu\in\mathcal{M}_{F}^{e}\),
\[
\operatorname{HD}(\nu)=\frac{h_{\nu}(F)}{\chi_{\nu}(F)}.
\]
Moreover,
\[
\operatorname{HD}(\Gamma)=t^{F}=t^{\sigma}=t^{*},
\]
where \(t^{*}\), \(t^{F}\), and \(t^{\sigma}\) denote the unique zeros of the pressure functions defined in
\eqref{eq:classical-bowen}, \eqref{equ:zeropressurelow}, and \eqref{equ:zeropressureupper}, respectively.
\end{prop}

Theorems~\ref{adfasdfqdsdsdxcc} and~\ref{asdfbbdasdfswd} can be further applied to the study of the Hausdorff dimension of Julia sets associated with certain holomorphic correspondences.

Recall that a holomorphic correspondence on the Riemann sphere \(\widehat{\mathbb{C}}\) is a multi-valued map \(z\mapsto w\) defined implicitly by a polynomial relation
\[
P(z,w)=0,
\]
where \(P\) is a polynomial in two complex variables. Rational maps constitute a particular class of holomorphic correspondences. Indeed, if $f(z) =p(z) /q(z)$,
then the relation \(w=f(z)\) is equivalently described by
\[
P(z,w) :=wq(z)-p(z)=0.
\]

Beyond rational maps, holomorphic correspondences encompass a broad class of dynamical systems, including finitely generated Kleinian groups and certain \emph{matings} between rational maps and Kleinian groups. In 1994, Bullett and Penrose~\cite{Bullett1994} introduced a remarkable family of such matings whose connectedness locus was long conjectured to be homeomorphic to the Mandelbrot set. This conjecture was recently confirmed by Bullett and Lomonaco~\cite{bullett2024mating}; see also \cite{bullett2022dynamics,bullett2020mating}.

Anti-holomorphic correspondences likewise play a fundamental role in the theory of matings. In particular, Lee, Lyubich, Makarov, and Mukherjee~\cite{Mukherjee} introduced a family of anti-holomorphic matings whose connectedness locus admits a combinatorial model homeomorphic to the Tricorn, the anti-holomorphic analogue of the Mandelbrot set.
However, our results do not generally apply to the two classes of correspondences described above, since they are typically not multi-valued conformal repellers due to the presence of parabolic periodic points in their limit sets; see \cite{hemmingsson2024conformal} for results concerning the dimension theory of such correspondences. For a recent comprehensive overview of this circle of ideas and an
extensive bibliography, we refer to
\cite{LomonacoMukherjeeICM}.

However, there exists an important class of algebraic correspondences, closely related to the Bullett--Penrose correspondences, to which our results do apply. In \cite{bullett2000mating}, Bullett and Harvey  studied the family of correspondences \(\mathcal{F}_{a,k}\), defined by the relation \(z\mapsto w\) whenever \(z\) and \(w\) satisfy
\begin{equation}\label{bncs}
\left( \frac{aw-1}{w-1} \right)^2
+
\left( \frac{aw-1}{w-1} \right)
\left( \frac{az+1}{z+1} \right)
+
\left( \frac{az+1}{z+1} \right)^2
=
3k,
\end{equation}
where \(a\in\mathbb{C}\setminus\{1\}\) and \(k\in\mathbb{C}\) are parameters.

The family \(\mathcal{F}_{a,k}\) may be viewed as a natural extension of quadratic polynomial dynamics in the sense described by Bullett and Penrose~\cite{bullett2020mating}. Each correspondence \(\mathcal{F}_{a,k}\) acts properly discontinuously on a regular domain, whose complement is, by definition, the limit set \(\Gamma_{a,k}\). This limit set decomposes into two disjoint subsets,
\[
\Gamma_{a,k}=\Gamma_{a,k}^{-}\sqcup \Gamma_{a,k}^{+}.
\]
We refer the reader to \cite[\S 3]{bullett2000mating} for a detailed discussion of these sets and their dynamical properties.

The subset \(\Gamma_{a,k}^{-}\) is particularly relevant from the viewpoint of hyperbolic dynamics, since the correspondence restricts on \(\Gamma_{a,k}^{-}\) to a degree-two holomorphic map. In particular, \(\Gamma_{a,k}^{-}\) naturally serves as a candidate for a conformal expanding repeller. Indeed, the following result holds.

\begin{prop}\label{prop:Bullett-Harvey correspondences}
There exist complex parameters \(a\) and \(k\) such that the correspondence
\(\mathcal{F}_{a,k}\), defined by \eqref{bncs}, restricts on
\(\Gamma_{a,k}^{-}\) to a single-valued conformal repeller. In this case,
\[
\operatorname{HD}(\Gamma_{a,k}^{-})
=
t^{\mathcal{F}_{a,k}}
=
t^{\sigma}
=
t^{*},
\]
where \(t^{\mathcal{F}_{a,k}}\), \(t^{\sigma}\), and \(t^{*}\) denote the unique zeros of the pressure functions defined in
\eqref{equ:zeropressurelow},
\eqref{equ:zeropressureupper}, and
\eqref{eq:classical-bowen}, respectively.
\end{prop}

\begin{proof}[Proof of Proposition \ref{prop:Bullett-Harvey correspondences}]
It is well known from \cite{Bullett1994}, and in particular from \cite[p.~28]{bullett2000mating}, that every quadratic Julia set (including all hyperbolic quadratic Julia sets for parameters in the interior of the Mandelbrot set) can be realized as a limit set \( \Gamma_{a,k}^{-} \) of the family of algebraic correspondences \eqref{bncs}, for suitable choices of the parameters \(a\) and \(k\).

In the hyperbolic setting, the correspondence \( \mathcal{F}_{a,k} \) restricts on \( \Gamma_{a,k}^{-} \) to a single-valued conformal repeller; see \cite[\S 3]{bullett2000mating}. Consequently, the escape entropy vanishes on this invariant set. It follows that the upper and lower bounds obtained in Theorem~\ref{asdfbbdasdfswd} coincide, thereby yielding the exact Hausdorff dimension of \( \Gamma_{a,k}^{-} \).
\end{proof}

\subsection{Julia sets of unicritical correspondences} 
\label{sec:Juliasetcorrespondence}
Beyond the Bullett--Harvey correspondence, the unicritical family of correspondences
\[
\mathbf{f}_c(z)=z^{p/q}+c,\qquad p/q>1,\; p,q\in\mathbb{Z},\; c\in\mathbb{C},
\]
which provides a distinct generalization of quadratic polynomials, has been studied by Siqueira and Smania~\cite{SS17, siqueira2022dynamics, Proc22}. Each $\mathbf{f}_{c}$ is a holomorphic correspondence determined by the relation
\[
(w-c)^{q}=z^{p}.
\]
Thus $\mathbf{f}_{c}$ sends each point $z\neq 0$ to a set consisting of $q$ distinct images.  
In~\cite{siqueira2022dynamics}, Siqueira introduces the notion of a \emph{simple center}.  
By definition, a parameter $c$ is a simple center of the unicritical family when the critical
point lies on a periodic cycle (a periodic orbit originating at $0$), and every other forward
orbit of the critical point, aside from this critical cycle, escapes to infinity.  The term \emph{center} follows the classical Douady--Hubbard theory \cite{DH84, DH85},  
according to which every hyperbolic component $U$ of the Mandelbrot set has a unique center:  
the parameter $c\in U$ for which the critical point of $\mathbf{f}_c(z)=z^{2}+c$ lies on a periodic cycle.  
Combinatorially, each hyperbolic component is thus characterized by a unique solution of
$\mathbf{f}_c^{n}(0)=0$ for some $n>0$.  
This provides a countably infinite collection of components, each determined by one such solution as $n$ varies.

\begin{figure}[H]
    \centering
    \includegraphics[width=0.8\linewidth]{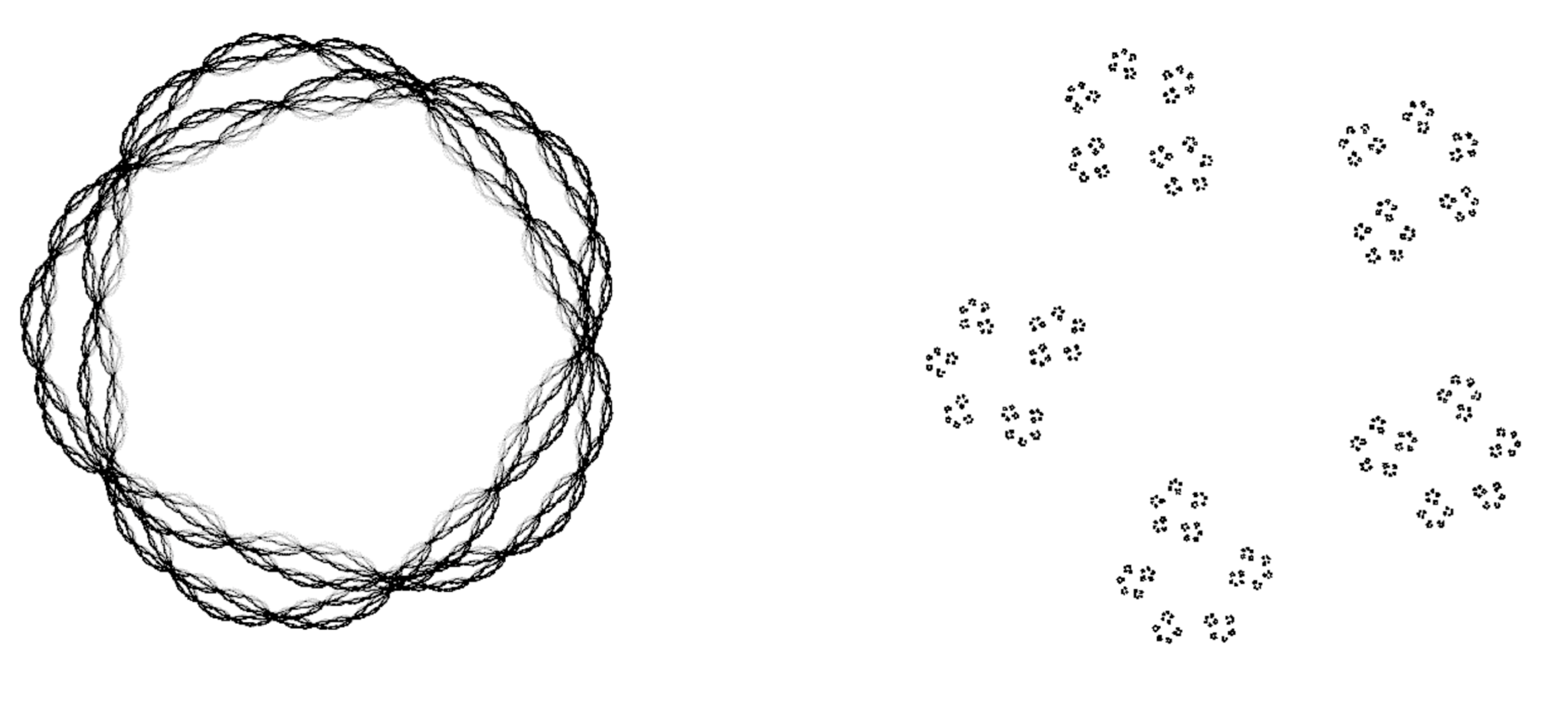}
    
    \caption{
    Julia sets associated with the algebraic correspondence
    \[
    (w-c)^2=z^5,
    \]
    for the parameters $c=(1+i)/5$ (left) and $c=2+i$ (right).}

    \label{fig:unicricitical}
\end{figure}

\noindent {\bf A geometric and dynamical interpretation of Figure \ref{fig:unicricitical}.}
By definition, the Julia set \(J_c\) is the closure of the repelling periodic points of the correspondence depicted in Figure~\ref{fig:unicricitical}. For the parameter values considered in Figure~\ref{fig:unicricitical}, the set \(J_c\) is backward invariant and expanding: every preimage of a point in \(J_c\) remains in \(J_c\), and every local inverse branch is uniformly contracting with respect to a conformal metric defined on a neighborhood of \(J_c\); see Proposition~\ref{prop:unicriticalfamily} and its proof for a justification of these properties. Hence, the main results of this paper apply to these examples.
In the left figure, corresponding to $c=(1+i)/5$, the visible geometric overlaps in $J_c$ reflect the multivalued nature of the dynamics and strongly suggest the presence of strictly positive escape entropy (we provide a rigorous proof only in the case $c=0$; see Proposition~\ref{prop:unicriticalfamily}).

In contrast, for $c=2+i$ (right figure), the Julia set $J_c$ looks much like a Cantor set, or the disconnected Julia sets of hyperbolic polynomials. This strongly suggests that the dynamics of $\mathbf{f}_c$ restricted to $J_c$ is conjugate to the shift map on a suitable symbolic space. From this perspective, the multivalued character of the correspondence is no longer reflected in the dynamics on $J_c$: although the correspondence remains multivalued as a global object, each point of the Julia set follows a unique forward orbit within $J_c$. If the above holds, Proposition~\ref{sdfasdfcbbsfsasde} will imply that no escape entropy is produced in this regime.

In fact both pictures can be justified by an elementary trapping argument. Write $\mathbf f_c$ for the correspondence $(w-c)^2=z^5$.
For the left parameter $c=0.2+0.2i$ we have $|c|=\sqrt2/5\approx0.283$; put $A:=\{0.71\leq|z|\leq1.16\}$. If $w\in A$ and $z^5=(w-c)^2$, then
\[
0.71<(0.71-|c|)^{2/5}\leq|z|\leq(1.16+|c|)^{2/5}<1.16,
\]
so $\mathbf f_c^{-1}(A)\subseteq A$, and $|\mathbf f_c'(z)|=\tfrac52|z|^{3/2}>1.5$ on $\mathbf f_c^{-1}(A)$. Since $c\notin A$, every $w\in A$ has five distinct preimages, at mutual distance at least $2\cdot0.71\sin(\pi/5)>0.8$, which depend holomorphically on $w$; hence $\Gamma:=\bigcap_{n\geq0}\mathbf f_c^{-n}(A)$ is a multi-valued conformal repeller in the sense of Definition~\ref{sdgsdgweldb}. It contains all repelling periodic points of $\mathbf f_c$: forward orbits of points with $|z|>1.16$ tend to $\infty$, and a periodic orbit in $\{|z|<0.71\}$ stays in $\{|z|\leq0.37\}$, where $|\mathbf f_c'|<0.6$.

For $c=2+i$ put $D:=\{|z|\leq 1.8\}$. If $w\in D$ and $z^5=(w-c)^2$, then
\[
0.71<(|c|-1.8)^{2/5}\leq|z|\leq(|c|+1.8)^{2/5}<1.75,
\]
so $\mathbf f_c^{-1}(D)\subseteq D$ and $|\mathbf f_c'(z)|=\tfrac52|z|^{3/2}>1.5$ on $\mathbf f_c^{-1}(D)$. Exactly as above, $\Gamma:=\bigcap_{n\geq0}\mathbf f_c^{-n}(D)$ is a multi-valued conformal repeller, and it contains all periodic points of $\mathbf f_c$, since every forward orbit of a point with $|z|>1.75$ tends to $\infty$. Moreover, if $z\in\Gamma$ and $w\in\mathbf f_c(z)\cap\Gamma$, then the other image $2c-w$ of $z$ satisfies $|2c-w|\geq2\sqrt5-1.8>1.8$, so it does not lie in $\Gamma$. Hence $(\Gamma,\mathbf f_c)$ is a single-valued conformal repeller. Its escape entropy vanishes identically, and $\operatorname{HD}(\Gamma)=t^{\mathbf f_c}=t^{\sigma}$ by Proposition~\ref{sdfasdfcbbsfsasde}.

\begin{prop}
\label{prop:unicriticalfamily}
Let $c_{0}$ be a simple center of the unicritical family.  
If $c$ is sufficiently close to $c_{0}$, then the Julia set $J_{c}$ of $\mathbf{f}_{c}$ satisfies: there exist a conformal metric $\rho(z)\,|dz|$ on a neighborhood of $J_{c}$ 
and a constant $\lambda>1$ such that
\[
\|\varphi'(z)\|_{\rho} > \lambda
\]
for all $z\in J_{c}$ and all local branches $\varphi$ of $\mathbf{f}_{c}$ mapping $z$ into $J_{c}$.
In particular, $(J_{c},\mathbf{f}_{c})$ is a multivalued conformal repeller and
\[
t^{\mathbf{f}_c} \leqslant \operatorname{HD}(J_{c}) \leqslant t^{\sigma},
\]
as stated in Theorem~\ref{asdfbbdasdfswd}.

For the parameter $c=0$, the Julia set $J_{0}$ is the unit circle, and one has $t^{\sigma}>1$ and $H_{\eta}^{-}>0$ for every $\eta$ as in Theorem~\ref{asdfbbdasdfswd}. Hence the escape entropy at $c=0$ is strictly positive.
\end{prop}

We observe that in this case the unit circle is both forward and backward invariant under the correspondence, and hence the dynamics is genuinely multivalued.

\begin{proof}[Proof of Proposition \ref{prop:unicriticalfamily}]
The first assertion follows from \cite[Theorem~5.1]{siqueira2022dynamics}, from which we conclude that 
$(J_{c},\mathbf{f}_{c})$ is a multivalued conformal repeller.  
In \cite[Remark~4.1]{Proc22} a proof is given that $t^{\sigma}>1$; in that reference the quantity 
$t^{\sigma}$ is denoted by $t_{0}$, so the notation differs slightly from the one used here.  
The remaining conclusions follow directly from these facts.

Indeed,
\[
\operatorname{HD}(J_{0}) = 1 < t^{\sigma}.
\]
Thus, by Theorem~\ref{asdfbbdasdfswd}, we have $t^{\sigma} - t^{\mathbf{f}_0} > 0$, and consequently
\[
H^{-}_{\eta} \;\geqslant\; \chi_{\eta}\,(t^{\sigma} - t^{\mathbf{f}_0}) \;>\; 0,
\]
showing that the escape entropy at $c=0$ is strictly positive.
\end{proof}

\begin{remark}[The exact calculation of $t^{\mathbf{f}_0}$.]\label{coa03}
    Let $\mu$ and $\eta$ denote the uniform probability measures on $\bS^1$ and $\cG(\mathbf{f}_0)$, respectively. The forward and backward transition kernels of $\eta$ are $\cQ_x(y)=1/q$ for every $x\in\bS^1$ and $y\in\mathbf{f}_0(x)$, and $\cR_y(x)=1/p$ for every $y\in\bS^1$ and $x\in\mathbf{f}_0^{-1}(y)$. Therefore, by \eqref{defeq:totalescapeentropy} and \eqref{equ:residueentropy}, we obtain $H_\eta^+=\log p$, $H_\eta^-=\log q$, and $H_\eta=\log(p/q)$. Since $|\mathbf{f}_0'|=p/q$ everywhere, it follows that $\chi_\eta=\log(p/q)$. Substituting $\eta$ into \eqref{equ:zeropressurelow} yields
$P_{\mathbf{f}_0}(t)\ge (1-t)\log(p/q)$ for every $t\in\R$. Hence $P_{\mathbf{f}_0}(t)>0$ whenever $t<1$, so the unique zero satisfies $t^{\mathbf{f}_0}\ge 1$. Conversely, the first inequality in \eqref{equ:dimensioninequality} of Theorem~\ref{asdfbbdasdfswd} gives $t^{\mathbf{f}_0}\le \operatorname{HD}(\bS^1)=1$. Therefore, $t^{\mathbf{f}_0}=1$.

\end{remark}

\begin{remark}\label{lkjslkjwefcsddd} \normalfont
Since $H_{\eta}^{-}$ is at most $\log(M)$, it then follows from \eqref{equ:dimensioninequality} that both $t^{\sigma}$ and $t^{F}$ are very close to the actual Hausdorff dimension of $\Gamma$, provided that the Lyapunov exponent $\chi_{\eta}$ is sufficiently large, or, in particular, whenever the expansion rate $\lambda$ of $(\Gamma,F)$ in \eqref{equ:dimensiongap} is sufficiently large. We have addressed this issue through the asymptotic Bowen formula for the correspondence, which shows that the gap between $t^{\sigma}$, $t^{F}$, and $\dim_H(\Gamma)$ tends to zero as the expansion rate tends to infinity.
\end{remark}

\section{Measure theory for correspondences}\label{sct: Invariant measures for correspondences}

The theory of invariant measures for correspondences has been studied since \cite{Miller1999Invariant} and is a basis for our paper. 
In this section, we will study several families of invariant measures for correspondences and discuss the Jacobian for invariant measures.

\subsection{Three spaces of invariant measures for correspondences}\label{sct:hhaeb}

For a topological space $X$, we denote by $\cF (X)$ the set of all closed subsets of $X$ and always equip $X$ with its Borel $\sigma$-algebra. In this paper, we will always assume that $X$ is a \emph{Polish space}, i.e., a separable completely metrizable topological space, and discuss correspondences on Polish spaces.

Recall from subsection~\ref{alkjsdpfoijpqkjdfs} that a \emph{correspondence} \( F \) on a Polish space \( X \) is a multivalued map that assigns each point \( x \in X \) a closed subset \( F(x) \subset X \), such that its graph
\begin{equation*}
    \cG(F) :=\{(x, y) \in X^2 : y \in F(x) \}
\end{equation*}
is a closed subset of the product space \( X^2 \).
For such a correspondence $F$, the orbit space $\cO_\omega (F)$ consists of all sequences $(x_i)_0^{\infty}$ in $X$ with $x_{k+1} \in F(x_k)$, for every $k$.
Let $\mathbb{N}_0=\mathbb{Z}\cap[0, \infty)$ and let  $X^{\omega}$ denote the product space  $X^{\mathbb{N}_0}.$ Notice that $\cO_\omega (F)$ is a closed subset of $X^{\omega}$, so it is a Polish space, and, moreover, if $X$ is compact, then $X^\omega$ and $\cO_\omega (F)$ are both compact. The natural shift map $\sigma$ on either $X^\omega$ or $\cO_\omega (F)$ is given by \eqref{sigma},
which is continuous on $X^\omega$ and $\cO_\omega (F)$. 
Recall from \eqref{adfadfqeoifasdfasdf} that $\pi_n$ and $\pi_{n, n+1}$ are the canonical projection maps. The following are three spaces of invariant measures for correspondences:

\begin{defi}\normalfont \label{def: invariant measures}
	Let $F$ be a correspondence on a Polish space $X$.
	\begin{enumerate}
		\item A Borel probability measure $\mu$ on $X$ is called \emph{$F$-invariant} if $\mu (B) \leqslant \mu (F^{-1} (B))$ for all Borel sets $B \subseteq X$. Define $\cM_F$ as the set of all $F$-invariant Borel probability measures on $X$.
		\item Define $\cM_{2,F}$ as the set of all Borel probability measures $\eta$ on $\mathcal{G}_F$ satisfying $\eta \circ \pi_0^{-1} =\eta \circ \pi_1^{-1}$.
		\item Define $\cM_{\omega, F}$ (resp., $\cM_{\omega, F}^e$) as the set of all (resp., ergodic) $\sigma$-invariant Borel probability measures on $\cO_\omega (F)$.
	\end{enumerate}
\end{defi}

\begin{remark}
    Definition~\ref{def: invariant measures}~(1) actually generalizes the notion of invariant measures of single-valued maps. Indeed, if the correspondence $F$ is single-valued (i.e., $F(x)$ is a singleton for all $x \in X$) and $\mu \in \cM_F$ in the sense of Definition~\ref{def: invariant measures}~(1), then for any Borel set $B \subseteq X$, we have $\mu (B) \leqslant \mu (F^{-1} (B))$ and $\mu (X \setminus B) \leqslant \mu (F^{-1} (X \setminus B))$. The single-valued property of $F$ implies $F^{-1} (X \setminus B) =X \setminus F^{-1} (B)$, so both sides of the inequalities add up to 1, and thus the equality $\mu (B) =\mu (F^{-1} (B))$ holds.
\end{remark}

Recall that a \emph{probability kernel} from a measurable space $(Y, \sB (Y))$ to a measurable space $(Z, \sB (Z))$ is a map $\cQ$ that associates every $y \in Y$ to a probability measure $\cQ_y$ on $(Z, \sB (Z))$ such that $y\mapsto \cQ_y(A)$ is a measurable function for any $A \in \sB (Z)$.
When $Y$ and $Z$ are topological spaces, we often omit their Borel $\sigma$-algebras and write ``a probability kernel from $Y$ to $Z$''. If, moreover, $Y=Z$, $\cQ$ is also called a \emph{probability kernel on $Y$}.

We can always decompose a Borel probability measure on the product of two Polish spaces into conditional probabilities, see, for example, \cite[Theorem~3.4]{kallenberg2021fmp}. The following proposition is obtained by applying this principle to a measure $\eta$ on $X^2$.

\begin{prop}\label{decompose a product measure on Polish spaces}
    Let $F$ be a correspondence on a Polish space $X$ and $\eta \in \cM_{2,F}$. Let $\mu :=\eta \circ \pi_0^{-1} =\eta \circ \pi_1^{-1}$ (this equality follows from Definition~\ref{def: invariant measures}~(2)). Then there exists $\mu$-a.e. unique probability kernels $\cQ$ and $\cR$ on $X$, respectively, such that
\begin{equation}\label{ndsa2}
\eta(A \times B) = \int_{A} \cQ_x(B) \,\mathrm{d} \mu(x) =\int_B \cR_y (A) \,\mathrm{d} \mu (y)
\end{equation}
for all Borel subsets $A,\, B \subseteq X$.
Moreover, they also satisfy
\begin{equation}\label{double expectation formula QR}
		\int_{X^2} \! f \, \mathrm{d} \eta =\int_X \! \int_X \! f(x,y) \, \mathrm{d} \cQ_x (y) \, \mathrm{d} \mu (x) =\int_X \! \int_X \! f(x,y) \, \mathrm{d} \cR_y (x) \, \mathrm{d} \mu (y).
\end{equation}
for every bounded or non-negative Borel measurable $f : X^2 \rightarrow \R$. In addition, $\cQ_x$ is supported on $F(x)$ and $\cR_x$ is supported on $F^{-1} (x)$ for $\mu$-a.e. $x \in X$.
\end{prop}

Recall from subsection~\ref{alkjsdpfoijpqkjdfs} that the \emph{forward kernel} and \emph{backward kernel} of $\eta$ are the $\mu$-a.e. unique probability kernels $\cQ$ and $\cR$, respectively.

\begin{thmm}\label{adfopiasdpoicadfwe} Let $\mu$ be a Borel probability measure on a Polish space $X.$ Suppose $\mathcal{Q}$ is a probability kernel on $X.$ There exists a unique probability measure on $X^{\omega}$, denoted by $\mu \mathcal{Q}^{\omega}$, whose value at every  Borel set  of the form $A_0 \times A_1 \cdots \times A_n \times X^{\omega}$  is given by the iterated integral
\begin{equation}\label{iterated int}
    \int_{A_0} \cdots \int_{A_{n-2}} \int_{A_{n-1}} \mathcal{Q}_{x_{n-1}}(A_n) \mathrm{d} \mathcal{Q}_{x_{n-2}}(x_{n-1})\mathrm{d} \mathcal{Q}_{x_{n-3}} (x_{n-2}) \cdots \mathrm{d} \mu(x_0),
\end{equation}
where $x_k$ is assumed to be an independent variable in $A_k.$ Moreover, if $\mu$ is invariant under pulling back by $\cQ$, i.e.,
\begin{equation}\label{mu invariant under Q}
    \mu (A) =\int_X \! \cQ_x (A) \, \mathrm{d} \mu (x)
\end{equation}
for all Borel set $A \subseteq X$, then $\mu \mathcal{Q}^{\omega}$ is invariant under the shift map $\sigma$ on $X^{\omega}.$
\end{thmm}

\begin{remark}\normalfont  The measure $\mu \mathcal{Q}^{\omega}$ can be interpreted as the \emph{distribution of the Markov process with initial distribution $\mu$ and transition probability kernel $\mathcal{Q}$. }\end{remark}

\begin{proof}[Proof of Theorem \ref{adfopiasdpoicadfwe} ]
See \cite[Theorem~11.4 and Lemma~11.11]{kallenberg2021fmp}.
\end{proof}

\begin{defi}\normalfont \label{adfaqweadkkfdlcsdf} Let $\eta\in \mathcal{M}_{2, F}$, $\mu =\eta \circ \pi_0^{-1}$, and $\mathcal{Q}$  be the forward kernel of $\eta$. 
Using the notation of  Theorem \ref{adfopiasdpoicadfwe}, we define $\heta = \mu \cQ^{\omega}.$ \end{defi}

\begin{prop}\label{asdfaksoilksdfsaacllksdf}
    Let $\eta\in \mathcal{M}_{2, F}$. Then $\heta \in \cM_{\omega, F}$ and $\heta \circ \pi_{01}^{-1} =\eta$.
\end{prop}

\begin{proof}
    Let $\mu :=\eta \circ \pi_0^{-1} =\eta \circ \pi_1^{-1}$ and $\cQ$ be the forward kernel of $\eta$, then \eqref{mu invariant under Q} follows by letting $A=X$ in \eqref{ndsa2}. Thus, by Theorem~\ref{adfopiasdpoicadfwe}, $\heta =\mu \cQ^\omega$ is $\sigma$-invariant. Moreover, since $\eta$ is supported on $\cG(F)$, $\cQ_x$ is supported on $F(x)$ for $\mu$-almost every $x \in X$, and thus $\heta =\mu \cQ^\omega$ is a probability measure supported on $\cO_\omega (F)$.
    This shows $\heta \in \cM_{\omega, F}$.

    Finally, $\heta \circ \pi_{01}^{-1} =\eta$ follows by \eqref{ndsa2} and letting $n=1$ in \eqref{iterated int}.
\end{proof}

Let $F$ be a correspondence on a Polish space $X$.
For a closed subset $\Gamma \subseteq X$, define $F_\Gamma$ as the correspondence on $\Gamma$:
\begin{equation*}
	F_\Gamma (x) := F(x) \cap \Gamma
\end{equation*}
for all $x \in \Gamma$. Then $\cG (F_\Gamma) =\cG (F) \cap \Gamma^2$, $(F_\Gamma)^{-1} (x) =(F^{-1})_\Gamma (x) =F^{-1} (x) \cap \Gamma$, and $\cO_\omega (F_\Gamma) =\{ (x_i)_0^\infty \in \cO_\omega (F) : x_i \in \Gamma$ for all $i \}$.
A probability measure $\mu$ on $\Gamma$ can be extended naturally to a probability measure on $X$ by assigning $\mu (A) =0$ for every Borel set $A \subseteq X \setminus \Gamma$. Thus, we can see $\cM_{F_\Gamma}$ as the subset of $\cM_F$ consisting of all measures in $\cM_F$ supported on $\Gamma$. Similarly, $\cM_{2,F_\Gamma}$ consists of all measures in $\cM_{2,F}$ supported on $\cG (F_\Gamma)$, and $\cM_{\omega,F_\Gamma}$ consists of all measures in $\cM_{\omega,F}$ supported on $\cO_\omega (F_\Gamma)$.

In the remaining part of this subsection, we assume that $X$ is compact and discuss the relations between the structures of $\cM_F$, $\cM_{2,F}$, and $\cM_{\omega, F}$. We will use the notations $\pi_{0*} : C(\cG (F))^* \rightarrow C(X)^*$ and $\pi_{01*} : C(\cO_\omega (F))^* \rightarrow C(\cG (F))^*$ given by
\begin{equation*}
	\pi_{0*} (\eta) := \eta \circ \pi_0^{-1}, \quad \pi_{01*} (\nu) := \nu \circ \pi_{01}^{-1},
\end{equation*}
where $C(Y)^*$ is the space of signed Radon measure on a compact metrizable space $Y$ equipped with the weak* topology. Then $\pi_{0*}$ and $\pi_{01*}$ are continuous and linear.

\begin{prop}\label{3props: relations between invariant measure spaces}
    Let $F$ be a correspondence on a compact metric space $X$. Then
    \begin{enumerate}
        \item $\pi_{01*} (\cM_{\omega, F}) =\cM_{2,F}$ and $\pi_{0*} (\cM_{\omega, F}) =\pi_{0*} (\cM_{2,F}) =\cM_F$.
        \item Suppose $\nu \in \cM_{\omega, F}$, $\eta =\nu \circ \pi_{01}^{-1}$, and $\mu =\nu \circ \pi_0^{-1}$. Then $\nu \circ \pi_n^{-1} =\mu$ and $\nu \circ \pi_{n, n+1}^{-1} =\eta$ for all $n \in \N \cup \{0\}$.
    \end{enumerate}
\end{prop}

\begin{proof}
    We first prove (2). For each $n \in \N \cup \{0\}$, since $\pi_0 \circ \sigma^n =\pi_n$ and $\pi_{01} \circ \sigma^n =\pi_{n, n+1}$, we have $$\nu \circ \pi_n^{-1} =\nu \circ \sigma^{-n} \circ \pi_0^{-1} =\nu \circ \pi_0^{-1} =\mu,$$and, similarly, $\nu \circ \pi_{n, n+1}^{-1} =\eta$.

    Now we prove (1). First, \cite[Theorem~3.2]{Miller1999Invariant} says $\pi_{0*} (\cM_{\omega, F}) =\pi_{0*} (\cM_{2,F}) =\cM_F$. Proposition~\ref{asdfaksoilksdfsaacllksdf} implies $\pi_{01*} (\cM_{\omega, F}) \supseteq \cM_{2,F}$. To show $\pi_{01*} (\cM_{\omega, F}) \subseteq \cM_{2,F}$, let $\nu \in \cM_{\omega, F}$ be arbitrary and let $\eta :=\nu \circ \pi_{01}^{-1}$ and $\mu := \nu \circ \pi_0^{-1}$. By (2) we have
    $$\eta \circ \pi_i^{-1} =\nu \circ \pi_{01}^{-1} \circ \pi_i^{-1} =\nu \circ \pi_i^{-1} =\mu$$
    for $i=0,1$, so $\eta\circ \pi_0^{-1} =\eta\circ \pi_1^{-1}$. Thus, $\eta \in \cM_{2,F}$ follows by noting that, since $\nu$ is supported on $\cO_\omega (F),$  $\eta$ is supported on $\cG (F)$. Hence $\pi_{01*} (\cM_{\omega, F}) \subseteq \cM_{2,F}$ and (1) follows.
\end{proof}

\begin{remark}\label{tototo}
    In particular, Proposition~\ref{3props: relations between invariant measure spaces}~(1) implies the following:
    \begin{enumerate}
        \item If $\eta \in \cM_{2,F}$, then $\eta \circ \pi_0^{-1} \in \cM_F$.
        \item If $\nu \in \cM_{\omega, F}$, then $\nu \circ \pi_{01}^{-1} \in \cM_{2,F}$ and $\nu \circ \pi_0^{-1} \in \cM_F$.
    \end{enumerate}
\end{remark}

Recall $\cO_\omega (F)$ is compact when $X$ is compact. By \cite[Theorem~6.10]{WaltersErgodicTheory}, $\cM_{\omega, F}$ is a convex and compact, and $\cM_{\omega, F}^e$ consists of all extreme points of $\cM_{\omega, F}$. Since $\pi_{0*}$ and $\pi_{01*}$ are linear and continuous, by Proposition~\ref{3props: relations between invariant measure spaces}~(1), $\cM_{2,F} =\pi_{01*} (\cM_{\omega, F})$ and $\cM_F =\pi_{0*} (\cM_{\omega, F})$ are compact and convex. Let $\cM_F^e$ (resp. $\cM_{2,F}^e$) be the set of all extreme points of $\cM_F$ (resp. $\cM_{2,F}$). By Krein–Milman Theorem, $\cM_F$ (resp. $\cM_{2,F}$) is the closed convex hull of $\cM_F^e$ (resp. $\cM_{2,F}^e$). Moreover, we have the following:
\begin{prop}\label{prop: extreme points}
	Let $F$ be a correspondence on a compact metric space $X$.
	\begin{enumerate}
		\item For each $\mu \in \cM_F^e$, $\pi_{0*}^{-1} (\mu) \cap \cM_{2,F}$ is a non-empty compact convex subset of $\cM_{2,F}$ and every extreme point of $\pi_{0*}^{-1} (\mu) \cap \cM_{2,F}$ is an extreme point of $\cM_{2,F}$.
		\item For each $\eta \in \cM_{2,F}^e$, $\pi_{01*}^{-1} (\eta) \cap \cM_{\omega,F}$ is a non-empty compact convex subset of $\cM_{\omega,F}$ and every extreme point of $\pi_{01*}^{-1} (\eta) \cap \cM_{\omega,F}$ is an extreme point of $\cM_{\omega,F}$.
	\end{enumerate}
\end{prop}

\begin{proof}
	Let $\mu \in \cM_F^e$ be arbitrary.
	First, $\pi_{0*}^{-1} (\mu) \cap \cM_{2,F}$ is non-empty because $\pi_{0*} (\cM_{2,F}) =\cM_F$. It is compact and convex because $\pi_{0*}$ is linear and continuous. Let $\eta$ be an extreme point of $\pi_{0*}^{-1} (\mu) \cap \cM_{2,F}$. Suppose $\eta =a \eta ' +(1-a) \eta ''$, where $\eta ',\, \eta '' \in \cM_{2,F}$, and $a \in (0,1)$. Then $\mu =\pi_{0*} (\eta) =a\pi_{0*} (\eta ') +(1-a) \pi_{0*} (\eta '')$, and thus $\pi_{0*} (\eta ') =\pi_{0*} (\eta '') =\mu$ as $\mu \in \cM_F^e$. Thus, $\eta ',\, \eta '' \in \pi_{0*}^{-1} (\mu) \cap \cM_{2,F}$. Then we get $\eta '=\eta ''=\eta$ because $\eta$ be an extreme point of $\pi_{0*}^{-1} (\mu) \cap \cM_{2,F}$. This shows that $\eta \in \cM_{2,F}^e$. Hence (1) holds, and the same argument shows (2).
\end{proof}

\subsection{Jacobians}\label{sct_Jacobian}
Now we discuss the Jacobian for invariant measures for some correspondences.
For two $\sigma$-finite measures $\mu$ and $\mu'$ on a measurable space, suppose the unique Lebesgue decomposition of $\mu'$ with respect to $\mu$ is $\mu' =\mu_0 ' +\mu_1 '$, where $\mu_1 '$ and $\mu$ are singular, and $\mu_0 '$ is absolutely continuous with respect to $\mu$. We denote by $D_\mu \mu '$ the Radon-Nikodym derivative $\mathrm{d} \mu_0 ' /\mathrm{d} \mu$.
Given a local map $f$ on a Polish space, when we say the Jacobian for a measure $\mu$, roughly speaking, we refer to $D_\mu (\mu \circ f)$. 

We start by clarifying the local branch of a general correspondence.

\begin{defi}\label{def:branch of graph}
    Let $X$ be a Polish space. We say that a non-empty Borel subset $C$ of $X^2$ is \emph{unbranched}, if the following properties hold:
	\begin{enumerate}
		\item For each $x \in X$, there is at most one $y \in X$ with $(x,y) \in C$.
		\item For each $y \in X$, there is at most one $x \in X$ with $(x,y) \in C$.
	\end{enumerate}
    Let $F$ be a correspondence on $X.$ When an unbranched subset $C$ is contained in $\cG (F)$, we define the bijection $F^C \colon \pi_0 (C) \rightarrow \pi_1 (C)$ as follows: for each $x \in \pi_0 (C)$, $F^C (x)$ is the only point $y$ in $X$ such that $(x,y) \in C$.
\end{defi}

To simplify notations, for a measure $m$ and a singleton $\{x\}$, we write $m(x) := m(\{x\})$.

Let $F$ be a correspondence on a Polish space $X$ and $\eta \in \cM_{2,F}$. 
Write $\mu := \eta \circ \pi_0^{-1} =\eta \circ \pi_1^{-1}$. Let $\cQ$ and $\cR$ be the forward and backward kernel of $\eta$, respectively. Applying \eqref{double expectation formula QR} for the indicator function of an arbitrary Borel subset $C$ of $\cG (F)$ gives
\begin{equation}\label{vgir9h3wfoisdnkj}
	\begin{aligned}
		\eta (C) &=\int_X \! \cQ_x (\{y \in X \colon (x,y) \in C \}) \, \mathrm{d} \mu (x)\\
		&= \int_X \! \cR_y (\{x \in X \colon (x,y) \in C \}) \, \mathrm{d} \mu (y).
	\end{aligned}
\end{equation}
If, moreover, $C$ is unbranched, then \eqref{vgir9h3wfoisdnkj} gives
\begin{equation*}
	\eta (C) = \int_{\pi_0 (C)} \! \cQ_x (F^C (x)) \, \mathrm{d} \mu (x) =\int_{\pi_1 (C)} \! \cR_y ((F^C)^{-1} (y)) \, \mathrm{d} \mu (y).
\end{equation*}

If we let $\mu_0^C$ and $\mu_1^C$ be measures on $C$ defined as
\begin{equation*}
    \mu_i^C (U) := \mu (\pi_i (U)), \quad U \subseteq C,\, i =0,\, 1
\end{equation*}
we can rewrite the equation above as
\begin{equation*}
	\eta (C) =\int_C \! \cQ_x (y) \, \mathrm{d} \mu_0^C (x,y) =\int_C \! \cR_y (x) \, \mathrm{d} \mu_1^C (x,y).
\end{equation*}
Since $C$ can be replaced by any Borel subset of $C$, which is still unbranched, this implies that $\eta$ is absolutely continuous with respect to $\mu_0^C$ and $\mu_1^C$ on $C$, and, moreover,
\begin{equation*}
	(\mathrm{d} \eta / \mathrm{d} \mu_0^C) (x,y) =\cQ_x (y) \quad \text{ and } \quad (\mathrm{d} \eta / \mathrm{d} \mu_1^C) (x,y) =\cR_y (x)
\end{equation*}
on $C$. This implies
\begin{equation}\label{ja9e8a}
    D_{\mu_0^C} \mu_1^C (x,y) =\cQ_x (y) /\cR_y (x)
\end{equation}
on $\{ (x,y) \in C \colon \cR_y (x) \neq 0 \}$. This leads us to define $\cQ_x (y) /\cR_y (x)$ on $\cG (F)$ as the Jacobian. 
To make it well-defined, we assume

\emph{$F$ is a finite correspondence.}

In this case, for $\mu$-a.e. $x \in X$, $\cQ_x$ is supported on the finite set $F(x)$, and thus is purely atomic. The same argument shows $\cR_x$ is purely atomic for $\mu$-a.e. $x \in X$. 
Then for $\mu$-almost every $x \in X$,
$\cQ_x (\{ y \in X \colon \cQ_x (y) =0 \}) =0$. Then \eqref{vgir9h3wfoisdnkj} implies $\eta (\{ (x,y) \in X^2 \colon \cQ_x (y) =0 \})=0$, i.e., $\cQ_x (y) >0$ for $\eta$-almost every $(x,y) \in X^2$. The same argument shows $\cR_y (x) >0$ for $\eta$-almost every $(x,y) \in X^2$. Consequently, the quantity $\cQ_x (y)/ \cR_y (x)$ is well-defined and positive for $\eta$-almost every $(x,y) \in X^2$. Moreover, the $\mu$-almost everywhere uniqueness of $\cQ$ and $\cR$ implies that $\cQ_x (y)/ \cR_y (x)$, defined for $\eta$-almost every $(x,y) \in X^2$, is independent of the choices of $\cQ$ and $\cR$, and only depends on $F$ and $\eta$, so we define a positive real-valued function
\begin{equation}\label{J=Q/R}
	J_\eta (x,y) := \frac{\cQ_x (y)}{\cR_y (x)}
\end{equation}
for $\eta$-almost every $(x,y) \in \cG (F)$. 
Projecting $(x,y)$ in \eqref{ja9e8a} via $\pi_0|_C$ gives
\begin{prop}\label{236nte}
    Let $F$ be a finite correspondence on a Polish space $X$, $\eta \in \cM_{2,F}$, and $\mu =\eta \circ \pi_0^{-1}$. Then for an unbranched subset $C \subseteq \cG (F)$,
    \begin{equation}\label{Jacobian is derivative}
		D_\mu (\mu \circ F^C) (x) =J_\eta (x,y)
	\end{equation}
	holds for $\eta$-almost every $(x,y) \in C$.
\end{prop}

Recall that $\heta$ is the distribution of the Markov process with initial distribution $\mu$ and transition probability kernel $\cQ$. It is $\sigma$-invariant. 
Also recall
\begin{equation*}
    H_\eta^+ =\int_X \! H(\cR_y)\, \mathrm{d} \mu (y), \quad H_\eta^- =\int_X \! H(\cQ_x)\, \mathrm{d} \mu (x), \quad \text{and} \quad H_\eta =H_\eta^+ -H_\eta^-,
\end{equation*}
where
\begin{equation}\label{rrrrrrrv}
    H(\cR_y) =\sum_{x :\, \cR_y (x) >0} -\cR_y (x) \log \cR_y (x) =\int \! -\log \cR_y (x) \,\mathrm{d} \cR_y (x)
\end{equation}
when $\cR_y$ is purely atomic.

\begin{lem}\label{vehhsh9009s9c9xhshxx}
	Let $F$ be a finite correspondence on a Polish space $X$ and $\eta \in \cM_{2,F}$. Then
    \begin{equation}\label{fevbhcjjskmmmm}
		\int_{\cG (F)} \! \log J_\eta \, \mathrm{d} \eta =H_\eta,
	\end{equation}
\end{lem}

\begin{proof}
	By \eqref{double expectation formula QR} and \eqref{rrrrrrrv},	\begin{equation}\label{cjkkcd0s0dj0v0d}
	\begin{aligned}
		H_{\eta}^+ &= \int_X \! H(\cR_y) \, \mathrm{d} \mu (y) =\int_X \! \int_X \! -\log \cR_y (x) \, \mathrm{d} \cR_y (x) \, \mathrm{d} \mu (y)\\
		&=-\int_{X^2} \! \log \cR_y (x) \, \mathrm{d} \eta (x,y).
	\end{aligned}
	\end{equation}
	Replacing $\cR$ with $\cQ$, we can get a similar equation:
	\begin{equation}\label{fg89xxxx}
		-\int_{X^2} \! \log \cQ_x (y) \, \mathrm{d} \eta (x,y) =H_\eta^-.
	\end{equation}
    Then \eqref{fevbhcjjskmmmm} follows from \eqref{J=Q/R}, \eqref{cjkkcd0s0dj0v0d}, and \eqref{fg89xxxx}.
\end{proof}

\begin{cor}\label{prop: Birkhoff average of J}
	Let $F$ be a finite correspondence on a Polish space $X$ and $\eta \in \cM_{2,F}$ such that $\eta =\nu \circ \pi_{01}^{-1}$ for some ergodic measure $\nu \in \cM_{\omega, F}^e$.
	Then for $\nu$-almost every $(x_i)_0^\infty \in \cO_\omega (F)$, we have
	\begin{equation}\label{Birkhoff average of J}
		\lim_{n \to +\infty} \frac{1}{n} \sum_{k=0}^{n-1} \log J_\eta (x_k, x_{k+1}) =
		H_\eta.
	\end{equation}
\end{cor}

\begin{proof}
	For $\nu$-almost every $(x_i)_0^\infty$, define $\tJeta (x_0, x_1, \dots) =J_\eta (x_0,x_1)$, then it is well-defined and, by Lemma~\ref{vehhsh9009s9c9xhshxx}, $\int \! \log \tJeta \, \mathrm{d} \nu =H_\eta$ because $\nu \circ \pi_{01}^{-1} =\eta$. Since $\nu$ is an ergodic $\sigma$-invariant measure, by the Birkhoff ergodic theorem, for $\nu$-almost every $(x_i)_0^\infty$,
	\begin{equation*}
		\lim_{n \to +\infty} \frac{1}{n} \sum_{k=0}^{n-1} \log J_\eta (x_k, x_{k+1}) =\lim_{n \to +\infty} \frac{1}{n} \sum_{j=0}^{n-1} \log \tJeta \circ \sigma^j (x_0, x_1, \dots) =\int \! \log \tJeta \, \mathrm{d} \nu.
	\end{equation*}
	Hence \eqref{Birkhoff average of J} follows.
\end{proof}

\section{Geometric Properties for multi-valued conformal repellers}\label{asdgasoiugscvxd}

This section is devoted to establishing various useful properties for multivalued conformal repellers,  which will be the basis of the proof of Theorems \ref{sdfasdfcbbsfsasdf} and \ref{adfasdfqdsdsdxcc}.

Let us first recall the several notions of conformality. A linear bijection \( A: X \to Y \) between inner product spaces is said to be \emph{conformal} if
\[
\langle Av, Au \rangle_Y \;=\; \|A\|^2 \, \langle v, u \rangle_X,
\]
for all vectors \( v, u \in X \). A smooth map $f$ between Euclidean spaces is said to be \emph{conformal} if for any $x$ in its domain, $f' (x)$ is a conformal linear bijection between the corresponding tangent spaces.
In this paper, by a \emph{real, finite-dimensional complete conformal manifold} we always mean a real, finite-dimensional complete Riemannian manifold equipped with a maximal\footnote{Here maximality is understood with respect to inclusion. Such a maximal atlas exists by Zorn's lemma.} atlas whose coordinate changes are all conformal.

Let \( S \) be a real, finite-dimensional complete conformal manifold. By a \emph{conformal metric} on $S$ we mean a smooth Riemannian metric $\mathfrak{g}$ on $S$ such that, for every chart \( x: U \to \mathbb{R}^n \) in the atlas of $S$, the differential \( dx_p :T_p S \rightarrow \R^n \) is a conformal linear bijection for all $p \in U$.

Throughout this paper, we always assume that {\bf $S$ is a real, finite-dimensional connected complete conformal manifold with conformal metric $\mathfrak{g}$ and $(\Gamma, F)$ is a $C^{1+\alpha}$ multi-valued conformal repeller on $(S,\mathfrak{g})$ with $\alpha\in (0,1]$, expansive constant $\epsilon_0 >0$, and expansion rate $\lambda >1$}. We will use
\begin{equation*}
    g_{x_n \dots x_0} :U_{\epsilon_0} (x_n) \rightarrow U_{\epsilon_0} (x_0) \quad \text{ and } \quad F_{xy} : g_{yx} (U_{\epsilon_0} (y)) \rightarrow U_{\epsilon_0} (x)
\end{equation*}
to denote the local backward and forward branches, respectively. See Notation~\ref{notaor2}.
The following proposition shows that the local backward branches of $F$ are locally unique.
\begin{prop}\label{lkjsddsdew}
    Let $(\Gamma, F)$ be a $C^{1+\alpha}$ multi-valued conformal repeller. Suppose $(x_i)_{i=0}^n, (y_i)_{i=0}^n$ are finite orbits of $F_\Gamma$ with $d(x_i, y_i) < 2\epsilon_0$ for all $i \in [0,n] \cap \Z$. Then $g_{y_n \dots y_0}$ coincides with $g_{x_n \dots x_0}$ on $U_{\epsilon_0} (x_n) \cap U_{\epsilon_0} (y_n)$.
\end{prop}
\begin{proof}
    It is sufficient to show $g_{y_i y_{i-1}} =g_{x_i x_{i-1}}$ on $U_{\epsilon_0} (x_i) \cap U_{\epsilon_0} (y_i)$ for every $i \in [1,n] \cap \Z$, then the conclusion follows by composition.

    Indeed, fix $i \in [1,n] \cap \Z$ and $z \in U_{\epsilon_0} (x_i) \cap U_{\epsilon_0} (y_i)$, and put $w:=g_{y_i y_{i-1}} (z)$. By Definition~\ref{sdgsdgweldb}~(d), applied to $y_i\in\Gamma$ and $z\in U_{\epsilon_0}(y_i)$, we have $w\in F^{-1}(z)$. Applying Definition~\ref{sdgsdgweldb}~(d) once more, now to $x_i\in\Gamma$ and $z\in U_{\epsilon_0}(x_i)$, we find $x\in F^{-1}(x_i)$ such that $w=g_{x_i x}(z)$. Recall that the range of $g_{yx}$ is contained in $U_{\epsilon_0} (x)$. Thus
    \begin{equation*}
        d(w, y_{i-1}) <\epsilon_0 \quad \text{ and } \quad d(w, x) <\epsilon_0.
    \end{equation*}
    Together with $d(x_{i-1}, y_{i-1}) <2\epsilon_0$, the triangle inequality gives $d(x,x_{i-1})<4\epsilon_0$. Since $x$ and $x_{i-1}$ both belong to $F^{-1}(x_i)$ and $x_i\in\Gamma$, Definition~\ref{sdgsdgweldb}~(c) forces $x=x_{i-1}$. Hence $g_{y_i y_{i-1}} (z) =w=g_{x_i x_{i-1}} (z)$.
\end{proof}

From this section we will frequently use closed balls:
\begin{note}
    Given a metric space $(W, d_W)$, we denote by
    \begin{equation*}
        B(x, \epsilon) := \{ y \in W: d_W (x,y) \leqslant \epsilon \}
    \end{equation*}
    the closed ball centered at $x \in W$ with radius $\epsilon >0$. When we write $B(x, \epsilon)$ without clarifying the metric space $(W, d_W)$, we tacitly assume that $(W, d_W)$ is the ambient metric space where $x$ lives. For example, if $x \in \R^d$, the metric space is $\R^d$ with the Euclidean metric; if $x \in U_\epsilon (\Gamma)$, where $(\Gamma, F)$ is a multi-valued conformal repeller on $(S, \mathfrak{g})$, then the metric space is $S$ with the geodesic distance induced by the Riemannian metric $\mathfrak{g}$.
\end{note}

The following lemma will be useful in this section:
\begin{lem}\label{bounded distortion: charts}
    Let $(S, \mathfrak{g}), (S', \mathfrak{g}')$ be real, finite-dimensional connected complete Riemannian manifolds and $W$ be an open subset of $S$. Suppose $\psi : W \rightarrow S'$ is a diffeomorphism onto its image satisfying that for every $x \in W$ and $y \in \psi (W)$,
    \begin{equation}\label{vhre99wfcjjowsj8212}
        \| \psi '(x) \|_{\mathfrak{g} \to \mathfrak{g}'} \leqslant a \quad \text{ and } \quad \| (\psi^{-1})' (y) \|_{\mathfrak{g}' \to \mathfrak{g}} \leqslant b.
    \end{equation}
    If $x \in W$ and $\delta >0$ satisfies $B(x, \delta) \subseteq W$, then
    \begin{equation}\label{vsd57}
        B(\psi (x), b^{-1} \delta) \subseteq \psi (B(x, \delta)) \subseteq B(\psi (x), a\delta).
    \end{equation}
\end{lem}

\begin{proof}
    Let $z \in B(x, \delta)$ and consider a geodesic $\gamma$ in $B(x, \delta)$ connecting $x$ to $z$ with length at most $\delta$. By \eqref{vhre99wfcjjowsj8212}, the image path $\psi \circ \gamma$ in $S'$ connects $\psi (x)$ to $\psi (z)$ and has length at most $a \delta$. Thus, $\psi (z) \in B(\psi (x), a \delta)$, proving the second inclusion in \eqref{vsd57}.

    Now we argue by contradiction and prove the first inclusion in \eqref{vsd57}, i.e., we assume
    \begin{equation}
        s:= \max \{ r \geqslant 0: B(\psi (x), r) \subseteq \psi (B(x, \delta)) \} <b^{-1} \delta,
    \end{equation}
    where the maximum exists because $S$ is complete $\implies B(x, \delta)$ is compact $\implies \psi (B(x, \delta))$ is compact. We claim that there is $y \in \partial B(x, \delta)$ such that $d (\psi (y), \psi (x)) \leqslant s$. Otherwise, for every $z \in B(\psi (x), s)$, $\psi^{-1} (z)$ is in the interior of $B(x, \delta)$, so we can choose an open neighborhood $U_z$ of $z$ in the interior of $B(x, \delta)$. Since $\psi$ is a diffeomorphism onto its image, every $\psi (U_z)$ is open in $S'$. Since $z \in \psi (U_z)$ for all $z$, the family $\{ \psi (U_z) \}_{z \in B(\psi (x), s)}$ is an open cover of $B(\psi (x), s)$. By completeness of $S'$, $B(\psi (x), s)$ is compact, so we can find $s' >s$ such that $\{ \psi (U_z) \}_{z \in B(\psi (x), s)}$ covers $B(\psi (x), s')$. This implies
    \begin{equation}
        B(\psi (x), s') \subseteq \psi (B(x, \delta)),
    \end{equation}
    contradicting the maximality of $s$.

    Hence, we can choose $y \in \partial B(x ,\delta)$ such that $d (\psi (y), \psi (x)) \leqslant s$. Since $S'$ is complete, we can choose a geodesic $\gamma$ from $\psi (x)$ to $\psi (y)$ with length at most $s$. This geodesic is in $B(\psi (x), s) \subseteq \psi (B(x, \delta))$, so $\psi^{-1} \circ \gamma$ is a well-defined path from $x$ to $y$. By the norm of $(\psi^{-1})'$ in \eqref{vhre99wfcjjowsj8212}, the length of $\psi^{-1} \circ \gamma$ is at most $bs$. Recall $s <b^{-1} \delta$, so $d(x,y) \leqslant bs <\delta$, which implies that $y$ is in the interior of $B(x ,\delta)$. We get a contradiction, so the first inclusion in \eqref{vsd57} holds.
\end{proof}

\subsection{Dynamical balls in coordinate charts}\label{sct_dynamical_balls_in_coordinate_charts}
Recall from \eqref{dynamical level} that the Bowen's dynamical balls are defined as
\begin{equation}\label{dynamical level2}
    B_n(\underline{x}, \delta) = g_{x_n \dots x_0} (B(x_n, \delta))
\end{equation}
for any $\udx =(x_i)_0^\infty \in \cO_\omega (F_\Gamma)$, $n \in \N$, and $\delta \in (0, \epsilon_0)$. In this subsection, we will define another type of dynamical balls and show some properties.

For each $x \in S$, let $\psi_x : U_x' \to \R^d$ be a chart containing $x$ and satisfying $\|\psi_x'(x)\| = 1$.\footnote{We tacitly use $\| \cdot \|$ to denote the operator norm of a linear map between inner product spaces. A tangent space $T_x S$ of $S$ at a point $x \in S$ is always equipped with the inner product $\mathfrak{g}_x$. $\R^d$ and any tangent space of $\R^d$ at some point are always equipped with the Euclidean metric.} Since $\psi_x$ is smooth, there exists an open subset $U_x \subset U_x'$ containing $x$ such that 
\[
\lambda^{-1/4} \leq \|\psi_x'\| \leq \lambda^{1/4} \quad \text{on } U_x.
\]

Since $\Gamma$ is compact, we can select finitely many points $z_1, \dots, z_{\bfm}$ such that $\{U_{z_i}\}_{1 \le i \le \bfm}$ covers $\Gamma$. We then set $U_i := U_{z_i}$ and $\psi_i := \psi_{z_i}|_{U_i}$. The resulting conformal charts 
\[
\{\psi_i : U_i \to \R^d\}_{i = 1}^{\bfm}
\]
cover $\Gamma$ 
and we have
\begin{equation}\label{vhre99wfcjjowsj821}
\lambda^{-1/4} \le \|\psi_i'(z)\| \le \lambda^{1/4}, 
\quad 
\lambda^{-1/4} \le \|(\psi_i^{-1})'(w)\| \le \lambda^{1/4}
\end{equation}
for all $1 \le i \le \bfm$, $z \in U_i$, and $w \in \psi_i(U_i)$.

We now fix $\epsilon_1 > 0$ such that $\lambda \epsilon_1 <\epsilon_0$ and, for each $x \in \Gamma$, we can choose $i_x \in \{1, \dots, \bfm\}$ with $B(x, \lambda \epsilon_1) \subseteq U_{i_x}$. 
Then we introduce notations describing the dynamics in the coordinate charts $\psi_1(U_1), \dots, \psi_{\bfm}(U_{\bfm})$. For each $x \in \Gamma$, set
\(
\rx := \psi_{i_x}(x).
\)
Applying Lemma~\ref{bounded distortion: charts} to $\psi_{i_x}$ (satisfying \eqref{vhre99wfcjjowsj821}) and the inclusion $B(x,\lambda \epsilon_1) \subseteq U_{i_x}$, we obtain
\begin{equation}\label{lllllcllllclclcdwi}
	B(\rx, \epsilon_1) \subseteq \psi_{i_x} (B(x,\lambda^{1/4} \epsilon_1)) \subseteq \psi_{i_x}(U_{i_x}).
\end{equation}
This also implies that the domain of $\psi_{i_x}^{-1}$ contains $B(\rx, \epsilon_1)$ and
\begin{equation}\label{evp02}
    \psi_{i_x}^{-1}(B(\rx, \epsilon_1)) \subseteq B(x, \lambda^{1/4}\epsilon_1) \subseteq U_{\epsilon_0} (x),
\end{equation}
which ensures the following is well-defined because $g_{x_n \dots x_0}$ is defined on $U_{\epsilon_0} (x_n)$.

\begin{defi}\label{g38dnr}
    For $x \in \Gamma$ and $\epsilon \in (0, \epsilon_1]$, define
\begin{equation}\label{wu000woo1n}
	B'(x, \epsilon) := \psi_{i_x}^{-1} \bigl( B(\rx, \epsilon) \bigr) \subseteq S.
\end{equation}
For each $\udx =(x_i)_{i=0}^\infty \in \cO_\omega (F_\Gamma)$, $n \in \N$, and $\epsilon \in (0, \epsilon_1]$, we then define
\begin{equation}\label{the0wm}
	B_n'(\udx, \epsilon) := g_{x_n \dots x_0} \bigl( B'(x_n, \epsilon) \bigr) \subseteq S.
\end{equation}
\end{defi}

For $x \in \Gamma$ and $\epsilon \in (0, \epsilon_1]$, applying Lemma~\ref{bounded distortion: charts} to $\psi_{i_x}^{-1}$ (satisfying \eqref{vhre99wfcjjowsj821}) gives
\begin{equation}\label{vrfdmf34re}
    B(x, \lambda^{-1/4} \epsilon) \subseteq B'(x, \epsilon) \subseteq B(x, \lambda^{1/4}\epsilon) 
\end{equation}
Recall from \eqref{veffb117} that $\| g_{x_n \dots x_0}' \|_{\mathfrak{g}} <\lambda^{-n}$.
By \eqref{vrfdmf34re} and applying Lemma~\ref{bounded distortion: charts} to $g_{x_n \dots x_0}$,
\begin{equation}
    B_n'(\udx, \epsilon_1) \subseteq g_{x_n \dots x_0} \bigl( B(x_n, \lambda^{\frac{1}{4}} \epsilon_1) \bigr) \subseteq B(x_0, \lambda^{\frac{1}{4} -n} \epsilon_1) \subseteq U_{i_{x_0}}.
\end{equation}
This ensures the following is well-defined:
\begin{defi}\label{egorigjuyf}
    For $\udx =(x_i)_{i=0}^\infty \in \cO_\omega (F_\Gamma)$, $n \in \N$, and $\epsilon \in (0, \epsilon_1]$, define
    \begin{equation}\label{vrkp}
        B_n (\rudx, \epsilon) := \psi_{i_{x_0}} (B_n'(\udx, \epsilon)) =\psi_{i_{x_0}} \circ g_{x_n \dots x_0} \circ \psi_{i_{x_n}}^{-1}\!\bigl(B(\rx_n, \epsilon)\bigr) \subseteq \R^d.
    \end{equation}
\end{defi}

We refer to the sets $B_n'(\udx, \epsilon)$ and $B_n (\rudx, \epsilon)$ defined above as \emph{dynamical balls in the coordinate charts}. 
They will be used extensively in this and the following subsections, as $B_n (\rudx, \epsilon)$ is contained in $\R^d$ equipped with the Euclidean metric.

\subsection{Bounded distortion and convexity of dynamical ball}
Let us state the bounded distortion and convexity properties for dynamical balls.

\begin{thmm}\label{bounded distortion for Euclidean dynamic balls}
    There exists $\epsilon_2 \in (0, \epsilon_1)$ and $\bfK >0$ such that for any $n \in \N$ and $\udx =(x_0, x_1, \dots) \in \cO_\omega (F_\Gamma)$, the following properties hold for several types of dynamical balls:
    \begin{enumerate}
        \item Bounded distortion: let $g:= g_{x_n \dots x_0}$, then for any $\epsilon \in (0, \epsilon_2]$,
        \begin{equation}\label{24j521}
    B \!\left(x_0, \epsilon \mathbf{K}^{-1} \| g'(x_n)\|_{\mathfrak{g}} \right) 
    \subseteq B_n (\udx, \epsilon) 
    \subseteq B \!\left(x_0, \epsilon \mathbf{K} \| g'(x_n)\|_{\mathfrak{g}} \right).
        \end{equation}
        \begin{equation}\label{wj9g32gm}
            B \big( \rx_0, \lambda^{-1/2}\epsilon \mathbf{K}^{-1} \| g'(x_n)\|_{\mathfrak{g}} \big)
		\subseteq B_n(\rudx, \epsilon)
		\subseteq B \big( \rx_0, \lambda^{1/2} \epsilon \mathbf{K} \| g'(x_n)\|_{\mathfrak{g}} \big)
        \end{equation}
        \begin{equation}\label{2222222222220kkp}
	B_n(\udx, \epsilon \lambda^{-1/4}) \subseteq B_n'(\udx, \epsilon) \subseteq B_n(\udx, \epsilon \lambda^{1/4}).
\end{equation}
        \item Convexity: for any $\epsilon \in (0, \epsilon_2]$,
        $B_n(\rudx, \epsilon)$ is convex in $\R^d$.
    \end{enumerate}
\end{thmm}

\begin{proof}
For each $\epsilon >0$, let
\begin{equation}
    \cS^2_\epsilon := \{ (x,y) \in \cG (F): x,y \in U_\epsilon (\Gamma) \}.
\end{equation}
Let $(x,y) \in \cS^2_{\epsilon_0}$. We can find $y_0 \in \Gamma$ with $d(y,y_0) <\epsilon_0$. By Definition~\ref{sdgsdgweldb}~(d), there exists $x_0 \in F^{-1} (y_0)$ such that $x= g_{y_0 x_0} (y)$. Define $\phi (x,y):= \log \| g_{y_0 x_0} '(y) \|_{\mathfrak{g}}$. It is well-defined because the map $g_{y_0 x_0}$ on a small neighborhood of $y$ does not depend on the choice of $(x_0, y_0)$ by Proposition~\ref{lkjsddsdew}. Moreover, it is locally $\alpha$-H\"{o}lder continuous by the mean value theorem applied to the logarithm and Definition~\ref{sdgsdgweldb}~(f). Since $\Gamma$ is compact and the manifold $S$ is complete, the closure of $\cS^2_{\epsilon_1}$ in $S^2$ is also compact, and, thus, $\phi$ is globally $\alpha$-H\"{o}lder continuous on it. Thus, there exists $C>0$ such that for any $(x,y), (z,w) \in \cS^2_{\epsilon_1}$,
	$$|\phi(x,y) - \phi(z, w)| \leqslant C (d(x, z)+d(y,w))^{\alpha}. $$

Now let $\udx =(x_0, x_1, \dots) \in \cO_\omega (F_\Gamma)$, $z_n \in U_{\epsilon_1} (x_n)$ be arbitrary and $z_k :=g_{x_{n} \dots x_k} (z_n)$. Then $(z_i)_{i=0}^n$ is a finite orbit of $F$. By \eqref{veffb117} we have $\| g_{x_n \dots x_k}' \| \leqslant \lambda^{k-n}$. Applying Lemma~\ref{bounded distortion: charts} to $g_{x_n \dots x_k}$, we get $d(z_k, x_k) \leqslant \lambda^{k-n} \epsilon_1$. 
Thus, for every $k \in [0, n) \cap \Z$,
	\begin{equation} \label{lkjsdfoijwdd}
    |\phi(x_k, x_{k+1}) - \phi(z_k, z_{k+1}) | \leqslant C \lambda^{(k+1-n)\alpha} (2\epsilon_1)^{\alpha}.
\end{equation}
	
	Since $$\sum_{k=0}^{n-1}\phi(x_k, x_{k+1}) = \log \|g_{x_n \cdots x_0}'(x_n)\|_{\mathfrak{g}}, \quad \sum_{k=0}^{n-1}\phi(z_k, z_{k+1}) = \log \|g_{x_n \cdots x_0}'(z_n)\|_{\mathfrak{g}},$$

	by the triangle inequality and \eqref{lkjsdfoijwdd}, it follows that
	\begin{equation}\label{lkjsdfsdf}
		\left | \log \frac{\|g_{x_n \cdots x_0}'(x_n)\|_{\mathfrak{g}}}{\|g_{x_n \cdots x_0}'(z_n)\|_{\mathfrak{g}}} \right| \leqslant C \sum_{k=0}^{n-1} \lambda^{(k+1-n)\alpha}(2\epsilon_1)^\alpha \leqslant \frac{C}{1- \lambda^{-\alpha}} (2\epsilon_1)^{\alpha}.
	\end{equation}

       Thus, if we let $\bfK =\exp (C\frac{1}{1- \lambda^{-\alpha}} (2\epsilon_1)^{\alpha})$, then
    \begin{equation}\label{vwsduhh8c9ref8d}
		\bfK^{-1} \|g_{x_n \dots x_0}'(x_n)\|_{\mathfrak{g}} \leqslant  \|g_{x_n \dots x_0}'(z)\|_{\mathfrak{g}} \leqslant \bfK \|g_{x_n \dots x_0}'(x_n)\|_{\mathfrak{g}}
	\end{equation}
    holds for all $z\in U_{\epsilon_1} (x_n)$. Recall 
    $B_n (\udx, \epsilon) =g (B(x_n, \epsilon))$, where $g =g_{x_n \dots x_0}$. Thus, \eqref{24j521} follows by \eqref{vwsduhh8c9ref8d} and Lemma~\ref{bounded distortion: charts}.
    By \eqref{dynamical level2} and \eqref{the0wm}, the inclusions \eqref{2222222222220kkp} follow by applying $g$ to both sides of \eqref{vrfdmf34re}. Then \eqref{24j521} (whose proof is valid for every radius smaller than $\epsilon_1$; we assume, as we may, that $\lambda^{1/4}\epsilon_2<\epsilon_1$) and \eqref{2222222222220kkp} imply
    \begin{equation}\label{24j522}
    B \big(x_0, \lambda^{-1/4}\epsilon \mathbf{K}^{-1} \| g'(x_n)\|_{\mathfrak{g}} \big) 
    \subseteq B_n ' (\udx, \epsilon) 
    \subseteq B \big(x_0, \lambda^{1/4} \epsilon \mathbf{K} \| g'(x_n)\|_{\mathfrak{g}} \big).
        \end{equation}
    Recall from Definition~\ref{egorigjuyf} that $B_n (\rudx, \epsilon) = \psi_{i_{x_0}} (B_n'(\udx, \epsilon))$, so \eqref{24j522} implies
    \begin{equation*}
        \psi_{i_{x_0}} \big(B \big(x_0, \lambda^{-1/4}\epsilon \mathbf{K}^{-1} \| g'(x_n)\|_{\mathfrak{g}} \big) \big) 
    \subseteq B_n (\rudx, \epsilon) \subseteq \psi_{i_{x_0}} \big(B \big(x_0, \lambda^{1/4}\epsilon \mathbf{K} \| g'(x_n)\|_{\mathfrak{g}} \big) \big).
    \end{equation*}
    This implies \eqref{wj9g32gm} by applying Lemma~\ref{bounded distortion: charts} to $\psi_{i_{x_0}}$ (satisfying \eqref{vhre99wfcjjowsj821}).

    Now it remains to prove that there is $\epsilon_2 \in (0, \epsilon_1)$ such that $B_n(\rudx, \epsilon)$ is convex in $\R^d$ for all $\udx \in \cO_\omega (F_\Gamma)$, $n \in \N$ and $\epsilon \in (0, \epsilon_2]$.
Let us first set a notation.

For $(x,y) \in \cG(F_\Gamma)$, define $\kh_{yx} : B(\ry, \epsilon_1) \longrightarrow B(\rx, \epsilon_1)$ as
\[
\kh_{yx} := \psi_{i_x} \circ g_{yx} \circ \psi_{i_y}^{-1}.
\]
Then $\kh_{yx}$ is conformal and $\kh_{yx} (\ry) =\rx$.
We show that this map is well defined. Indeed, from \eqref{lllllcllllclclcdwi} we have
\[
\psi_{i_y}^{-1}(B(\ry, \epsilon_1)) \subseteq B(y, \lambda^{1/4}\epsilon_1).
\]
Applying Lemma~\ref{bounded distortion: charts} to $g_{yx}$ (recalling from Definition~\ref{sdgsdgweldb}~(e) that $\| g_{yx}' \|_\mathfrak{g} <\lambda^{-1}$) and $\psi_{i_x}$ (satisfying \eqref{vhre99wfcjjowsj821}), we obtain
\[
\psi_{i_x}\bigl(g_{yx} \big( B(y, \lambda^{1/4}\epsilon_1)\big) \bigr) \subseteq \psi_{i_x} \big( B(x, \lambda^{-3/4}\epsilon_1) \big) \subseteq B(\rx, \epsilon_1).
\]
Hence, $\kh_{yx}$ is well defined. 
Moreover, 
by \eqref{vhre99wfcjjowsj821} and $0< \| g_{yx}' \|_\mathfrak{g} <\lambda^{-1}$ from Definition~\ref{sdgsdgweldb}~(e),
\begin{equation}\label{c00000w999f99vdh1}
	0< \|\kh_{yx}'\| < \lambda^{-1/2}
	\ \  \text{on } B(\ry, \epsilon_1).
\end{equation}

Now, given any finite orbit $(x_0, \dots, x_n)$, define
\[
\kh_{x_n \dots x_0} : B(\rx_n, \epsilon_1) \longrightarrow B(\rx_0, \epsilon_1),
\qquad
\kh_{x_n \dots x_0} := \kh_{x_1 x_0} \circ \cdots \circ \kh_{x_n x_{n-1}}.
\]
Equation~\eqref{vrkp} implies that the dynamical balls in the coordinate charts can also be written in terms of $\kh$:
For each $n \in \N$, $\epsilon \in (0, \epsilon_1]$, and $\udx \in \cO_\omega(F_\Gamma)$, we have
\begin{equation}\label{cdsjjjciiie}
	B_n(\rudx, \epsilon) 
	= \kh_{x_n \dots x_0}\!\bigl(B(\rx_n, \epsilon)\bigr).
\end{equation}

Recall $d$ is the dimension of the manifold $S$.

If $d=1$, since $B(x,\epsilon)$ is connected for all $x \in S$ and $\epsilon > 0$ (indeed, every point in $B(x,\epsilon)$ can be joined to $x$ by a geodesic of length $<\epsilon$), it follows that $B_n(\rudx,\epsilon)$, being the continuous image of a connected set, is connected in $\R$. Therefore it is convex.

If $d \geqslant 3$, 
from \eqref{cdsjjjciiie}, the set $B_n(\rudx, \epsilon)$ is a conformal image of a ball. By Liouville’s theorem, every conformal map on $\R^d$ is a M\"obius transformation. Moreover, \eqref{wj9g32gm} in Theorem~\ref{bounded distortion for Euclidean dynamic balls} implies that $B_n(\rudx,\epsilon)$ is bounded. Hence $B_n(\rudx,\epsilon)$ must be a ball, and thus convex.

Now we assume $d=2$.

We may identify $\R^2$ with $\C$. In this case, each map $\kh_{yx}$ can be viewed as holomorphic or anti-holomorphic. Without loss of generality, we assume all $\kh_{yx}$ are holomorphic. Otherwise, by composing with complex conjugation when necessary, one obtains an equivalent representation of $B_n(\rudx,\epsilon)$ whose convexity is unaffected. Thus we may reduce to the holomorphic setting.
We will use the following classical result (see \cite[Theorem~2.11]{duren1983univalent} or \cite[p.~65]{pommerenke1992boundary}):
	Let $f : \D \to \C$ be holomorphic, where $\D$ is the open unit disk. If $f'(z) \neq 0$ and
	\begin{equation}\label{pandddduuuu}
		\Re\!\left( 1 + \frac{z f''(z)}{f'(z)} \right) > 0,
	\end{equation} for all 
	$z \in \mathbb{D},$  then $f$ is injective and $f(\mathbb{D})$ is convex.

	We first claim that there exists $A_1>0$ such that
	\begin{equation}\label{c909d2bh1bb2uiw}
		\left| \frac{\kh_{yx}''(z)}{\kh_{yx}'(z)} \right| \leqslant A_1
	\end{equation}
	for all $(x,y) \in \cG(F_\Gamma)$ and $z \in B(\ry, \epsilon_1/4)$.

	Indeed, since $i_x, i_y \in \{ 1, \dots, \bfm \},$ it is enough to consider the case $i_x =j,\, i_y =l$ for any fixed $j,l$. Also, since $\cG(F_\Gamma)$ is compact, it suffices to prove boundedness under the assumption that $x \in B_1$ and $y \in B_2$, where $B_1, B_2 \subseteq S$ are sets of diameter at most $\epsilon_0/2$. Then
    Proposition~\ref{lkjsddsdew} implies that $g_{yx} (w)$ depends only on $w$ but not on $x$ or $y$ when $x \in B_1, y \in B_2$, and $w \in U_{\epsilon_0 /2} (B_2)$. Thus, $\kh_{yx} (z) =\psi_j (g_{yx} (\psi_l^{-1} (z)))$ only depends on $z$ when $z \in U_{\epsilon_1 /2} (\psi_l (y))$ for some $y \in B_2$, and so is $\kh_{yx} '' (z) /\kh_{yx} '(z)$. Recall from \eqref{c00000w999f99vdh1} that $\kh_{yx} '(z) \neq 0$, hence the claim holds. 

	Now, since $\kh_{x_n \dots x_0} = \kh_{x_1 x_0} \circ \cdots \circ \kh_{x_n x_{n-1}}$, the chain rule yields
	\begin{equation}\label{iigitiii3998dyh2bccvbttre}
		\frac{\kh_{x_n \dots x_0}''(z)}{\kh_{x_n \dots x_0}'(z)}
		= \sum_{j=1}^n 
		\frac{\kh_{x_j x_{j-1}}''\bigl(\kh_{x_n \dots x_j}(z)\bigr)}
		     {\kh_{x_j x_{j-1}}'\bigl(\kh_{x_n \dots x_j}(z)\bigr)}
		\cdot \kh_{x_n \dots x_j}'(z).
	\end{equation}
    Combining \eqref{c00000w999f99vdh1}, \eqref{c909d2bh1bb2uiw}, and \eqref{iigitiii3998dyh2bccvbttre}, for $z \in B(\rx_n, \epsilon_1 /4)$, we obtain
	\begin{equation*}
		\left| \frac{\kh_{x_n \dots x_0}''(z)}{\kh_{x_n \dots x_0}'(z)} \right|
		\leqslant \sum_{j=1}^n A_1 \lambda^{-(n-j)/2}
		< \frac{A_1}{1-\lambda^{-1/2}} =: A.
	\end{equation*}

Fix arbitrary $n \in \N$ and $\udx \in \cO_\omega(F_\Gamma)$. Consider
\[
f(z) := \kh_{x_n \dots x_0}(\epsilon z +\rx_n), \qquad z \in \mathbb{D},
\]
where $\epsilon \in (0,\epsilon_2 ]$, where $\epsilon_2 :=\min\{1/A,\epsilon_1/4\}$. Then
\[
\left| \frac{f''(z)}{f'(z)} \right|
= \left| \frac{\epsilon^2 \kh_{x_n \dots x_0}''(\epsilon z +\rx_n)}{\epsilon \kh_{x_n \dots x_0}'(\epsilon z +\rx_n)} \right|
< \epsilon A \leqslant 1, \qquad \forall z \in \mathbb{D}.
\]
Hence condition \eqref{pandddduuuu} holds for $f$, and, hence, $B_n(\rudx,\epsilon) = f(\mathbb{D})$ is convex.  
\end{proof}

We now fix constants $\epsilon_2 >0$ and $\bfK > 1$ such that Theorem~\ref{bounded distortion for Euclidean dynamic balls} holds.

\subsection{Covering lemmas and differentiation theorem}
\label{sec:covering-differentiation}

In this subsection, we prove a Lebesgue differentiation theorem for the
dynamical balls associated with a $C^{1+\alpha}$ multi-valued conformal
repeller. The point that requires some care is that the family of
dynamical balls is indexed simultaneously by an orbit, an iterate, and a
radius.  We therefore formulate it as a centered differentiation relation
and obtain convergence uniformly over all sufficiently deep dynamical
balls.  This uniform formulation is needed in Theorem~\ref{thm:corrected-jacobian}
and in the proof of Theorem~\ref{sdfasdfcbbsfsasdf}.

Throughout the subsection, Radon measures on $\Gamma$ are regarded as
Radon measures on $S$ supported on $\Gamma$.  Thus, for any Borel set
$A\subset S$, we write $\mu(A)$ for $\mu(A\cap\Gamma)$.
We use $\mathbb N_0:=\mathbb N\cup\{0\}$ and the harmless convention
$B_0'(\underline{x},\epsilon):=B'(x_0,\epsilon)$.
Likewise we put $B_0(\rudx,\epsilon):=B(\rx_0,\epsilon)$ and $g_{x_0}:=\mathrm{id}$; with these conventions the inclusions and the convexity in Theorem~\ref{bounded distortion for Euclidean dynamic balls} hold trivially for $n=0$.

We first recall the geometric notion used in the Besicovitch--Morse
covering theorem.  If $A\subset\mathbb R^d$ and $a\in A$, the hub radius of
$A$ at $a$ is
\[
 \hbrd_a(A):=
 \sup\bigl\{r>0:
 tb_1+(1-t)b_2\in A\text{ for all }
 b_1\in B(a,r),\ b_2\in A,\ t\in[0,1]\bigr\},
\]
with the convention $\sup\varnothing=-\infty$.  If $A$ is convex, then
\begin{equation}
 \hbrd_a(A)=\sup\{r>0:B(a,r)\subset A\}.
 \label{eq:hub-radius-convex}
\end{equation}

Morse's covering theorem applies to closed star-shaped subsets of
$\mathbb R^d$ for which both the diameters and the ratios of the diameters
to the corresponding hub radii are uniformly bounded; see
\cite[Theorems~5.10 and~4.8]{morse1947}.

\begin{defi}
\label{def:BM-covering}
Let $M$ be a metric space and let
$\mathscr F=\{(z_i,A_i)\}_{i\in I}$ be a family of centered sets, where
$z_i\in A_i\subset M$.  For $J\subset I$, put
$Z_J:=\{z_i:i\in J\}$.  We say that $\mathscr F$ has the
\emph{Besicovitch--Morse covering property} if there exists $L\in\mathbb N$
such that, for every $J\subset I$, one can find
$D_1,\ldots,D_L\subset J$ satisfying
\begin{enumerate}[label=\textup{(\alph*)}]
 \item $Z_J\subset\displaystyle\bigcup_{q=1}^L\bigcup_{i\in D_q}A_i$;
 \item for each $q\in\{1,\ldots,L\}$, the family
       $\{A_i:i\in D_q\}$ is pairwise disjoint.
\end{enumerate}
The least relevant value of $L$ will not be needed; only its uniformity
over all subfamilies matters.
\end{defi}

\begin{thmm}
\label{thm:BM-dynamical-balls}
Let $\epsilon_2>0$ and $K>1$ be the constants fixed after
Theorem~4.1.  As before, $x_0=\pi_0(\underline{x})$ denotes the zeroth
coordinate of an orbit $\underline{x}$.  The Besicovitch--Morse covering
property holds for both families
\begin{equation}
 \left\{
   \bigl(\mathring{x}_0,B_n(\mathring{x},\epsilon)\bigr)
 \right\}_{
   (\underline{x},n,\epsilon)\in
   O_\omega(F_\Gamma)\times\mathbb N_0\times(0,\epsilon_2]}
 \label{eq:coordinate-family}
\end{equation}
and
\begin{equation}
 \left\{
   \bigl(x_0,B_n'(\underline{x},\epsilon)\bigr)
 \right\}_{
   (\underline{x},n,\epsilon)\in
   O_\omega(F_\Gamma)\times\mathbb N_0\times(0,\epsilon_2]}.
 \label{eq:manifold-family}
\end{equation}
\end{thmm}

\begin{proof}
Fix $(\underline{x},n,\epsilon)\in
\cO_\omega(F_\Gamma)\times\mathbb N_0\times(0,\epsilon_2]$ and put
$g:=g_{x_n\cdots x_0}$.  By Theorem~\ref{bounded distortion for Euclidean dynamic balls}(2),
$B_n(\rudx,\epsilon)$ is convex.  Hence \eqref{wj9g32gm} and
\eqref{eq:hub-radius-convex} give
\[
 \diam B_n(\rudx,\epsilon)
 \leq 2\lambda^{1/2}\epsilon \bfK\|g'(x_n)\|_{\mathfrak{g}}
\]
and
\[
 \hbrd_{\mathring{x}_0}\bigl(B_n(\rudx,\epsilon)\bigr)
 \geq \lambda^{-1/2}\epsilon \bfK^{-1}\|g'(x_n)\|_{\mathfrak{g}}.
\]
Consequently,
\begin{equation}
 \frac{\diam B_n(\mathring{x},\epsilon)}
 {\hbrd_{\mathring{x}_0}(B_n(\mathring{x},\epsilon))}
 \leq 2\lambda \bfK^2.
 \label{eq:diameter-hub-ratio}
\end{equation}
Moreover, (1.17) implies that the diameters of all the sets in
\eqref{eq:coordinate-family} are uniformly bounded.  Morse's covering
theorem therefore shows that \eqref{eq:coordinate-family} has the
Besicovitch--Morse covering property.

It remains to transfer the conclusion back to $S$.  This step is not
obtained by applying all the coordinate changes at once.  Instead, given
an arbitrary subfamily of \eqref{eq:manifold-family}, partition it
according to the finitely many values of the chart index
$i_{x_0}\in\{1,\ldots,\bfm\}$. On the part for which $i_{x_0}=j$, Definition~\ref{egorigjuyf}
gives
\[
 \psi_j\bigl(B_n'(\underline{x},\epsilon)\bigr)
 =B_n(\rudx,\epsilon).
\]
Apply the covering property of \eqref{eq:coordinate-family} in the
$j$th chart and pull the selected families back by $\psi_j^{-1}$.
Both centeredness and pairwise disjointness are preserved. Taking the
union over the $\bfm$ chart classes gives the required cover by at most
$\bfm L_0$ pairwise-disjoint subfamilies,  where $L_0$ is a covering constant
for \eqref{eq:coordinate-family}.  This proves the result.
\end{proof}

We now make explicit the differentiation relation that will be used
below.  For $x\in\Gamma$, set
\[
 \mathscr V(x):=
 \left\{
 B_n'(\underline{x},\epsilon):
 \begin{array}{l}
  \underline{x}=(x_i)_{i=0}^\infty\in \cO_\omega(F_\Gamma),\quad x_0=x,\\
  n\in\mathbb N,\quad 0<\epsilon\leq\epsilon_2
 \end{array}
 \right\},
\]
and let $\mathscr V:=\{(x,B):x\in\Gamma,\ B\in\mathscr V(x)\}$.
Every member of $\mathscr V(x)$ is compact and contains its center $x$.
Furthermore, (4.21) and (1.17) imply the uniform tail estimate
\begin{equation}
 \sup_{\substack{n\geq N,\ 0<\epsilon\leq\epsilon_2\\
       \underline{x}\in O_\omega(F_\Gamma)}}
 \diam B_n'(\underline{x},\epsilon)
 \leq 2\lambda^{1/4}\bfK\epsilon_2\lambda^{-N}
 \xrightarrow[N\to\infty]{}0.
 \label{eq:uniform-tail-diameter}
\end{equation}
Thus $\mathscr V$ is centered and fine.  Its sets are Borel, and
Theorem~\ref{thm:BM-dynamical-balls} supplies the uniform covering
constant required in Definition~\ref{def:BM-covering}.

\begin{lem}[Differentiation by dynamical balls]
\label{lem:dynamical-differentiation}
Let $\mu$ and $\mu'$ be finite Radon measures supported on $\Gamma$.
Then, for $\mu$-almost every $x\in\Gamma$,
\begin{equation}
\begin{split}
0={}&\lim_{N\to\infty}
\sup\left\{
 \left|
 \frac{\mu'(B_n'(\underline{x},\epsilon))}
      {\mu(B_n'(\underline{x},\epsilon))}
 -D_\mu\mu'(x)
 \right|:
 \begin{array}{l}
  n\geq N,\quad 0<\epsilon\leq\epsilon_2,\\
  \underline{x}\in O_\omega(F_\Gamma),\quad x_0=x,\\
  \mu(B_n'(\underline{x},\epsilon))>0
 \end{array}
\right\}.
\end{split}
\label{eq:uniform-differentiation}
\end{equation}
\end{lem}

\begin{proof}
We include the argument in order to record precisely how the covering
property is used.  If $\xi$ is a finite signed Radon measure, define
\[
 M_{\mathscr V}\xi(x):=
 \sup_{\substack{B\in\mathscr V(x)\\ \mu(B)>0}}
 \frac{|\xi|(B)}{\mu(B)}.
\]

The covering property with constant $L$ gives the weak type estimate
\begin{equation}
 \mu\bigl(\{x:M_{\mathscr V}\xi(x)>t\}\bigr)
 \leq \frac{L}{t}|\xi|(\Gamma),
 \qquad t>0.
 \label{eq:weak-type}
\end{equation}
(Here and below, the $\mu$-measure of a set that is not known to be measurable is understood as outer measure.) Indeed, choose a centered set on which the quotient is greater than
$t$ for each point in the set on the left.  Definition~\ref{def:BM-covering}
decomposes a selected cover into at most $L$ pairwise-disjoint
subfamilies.  Summing first within each disjoint subfamily proves
\eqref{eq:weak-type}.

If $h$ is continuous, centeredness and fineness imply
\[
 \lim_{\rho\downarrow0}
 \sup_{\substack{B\in\mathscr V(x),\ \diam B<\rho\\ \mu(B)>0}}
 \left|\frac{1}{\mu(B)}\int_B h\,d\mu-h(x)\right|=0.
\]
Approximating an arbitrary $f\in L^1(\mu)$ by continuous functions and
applying \eqref{eq:weak-type} to $(f-h)\mu$ proves the same assertion
with $h(x)$ replaced by $f(x)$ for $\mu$-almost every $x$.

Write the Lebesgue decomposition of $\mu'$ with respect to $\mu$ as
$\mu'=f\mu+\mu'_s$.  Choose a Borel set $Z$ such that
$\mu(Z)=0$ and $\mu'_s(\Gamma\setminus Z)=0$.  Given $\delta>0$, choose
a compact set $K\subset Z$ such that
$\mu'_s(\Gamma\setminus K)<\delta$.  For every $x\notin K$, all
sufficiently small members of $\mathscr V(x)$ avoid $K$.  Applying
\eqref{eq:weak-type} to $\mu'_s|_{\Gamma\setminus K}$ and then letting
$\delta\downarrow0$ shows that the $\mathscr V$-derivative of $\mu'_s$
is zero for $\mu$-almost every $x$.  Consequently, $\mathscr V$
differentiates $\mu'$ with respect to $\mu$ and gives $D_\mu\mu'(x)$.
Finally, \eqref{eq:uniform-tail-diameter} converts the limit over
$\diam B\to0$ into the uniform tail limit \eqref{eq:uniform-differentiation}.
\end{proof}

We next apply Lemma~\ref{lem:dynamical-differentiation} to the Jacobian
introduced in Section~3.2.  The formulation below deliberately avoids
applying $\limsup$ or $\liminf$ directly to a family of sets.

\begin{thmm}[Uniform dynamical-ball Jacobian formula]
\label{thm:corrected-jacobian}
Let $\eta\in\mathcal M_{2,F_\Gamma}$ and
$\mu:=\eta\circ\pi_0^{-1}$.  For $(x,y)\in G(F_\Gamma)$ and
$n\in\mathbb N$, define the set of ratios
\begin{equation}
 \mathcal A_n^\mu(x,y):=
 \left\{
 \frac{\mu\bigl(F_{xy}(B_n'(\underline{x},\epsilon))\bigr)}
      {\mu\bigl(B_n'(\underline{x},\epsilon)\bigr)}:
 \begin{array}{l}
  0<\epsilon\leq\epsilon_2,\\
  \underline{x}\in O_\omega(F_\Gamma),\quad
  \pi_{01}(\underline{x})=(x,y),\\
  \mu(B_n'(\underline{x},\epsilon))>0
 \end{array}
 \right\}.
 \label{eq:ratio-family}
\end{equation}
For $N\in\mathbb N$, set
\begin{equation}
 E_N^\mu(x,y):=
 \sup\bigl\{|a-J_\eta(x,y)|:
 n\geq N,\ a\in\mathcal A_n^\mu(x,y)\bigr\}.
 \label{eq:tail-error}
\end{equation}

Then, for $\eta$-almost every $(x,y)\in \cG(F_\Gamma)$,
\begin{equation}
 \lim_{N\to\infty}E_N^\mu(x,y)=0.
 \label{eq:uniform-jacobian}
\end{equation}
Equivalently, if
\begin{equation}
 a_N^+(x,y):=\sup_{\substack{n\geq N\\a\in\mathcal A_n^\mu(x,y)}}a,
 \qquad
 a_N^-(x,y):=\inf_{\substack{n\geq N\\a\in\mathcal A_n^\mu(x,y)}}a,
 \label{eq:scalar-envelopes}
\end{equation}
then
\begin{equation}
 \lim_{N\to\infty}a_N^+(x,y)
 =\lim_{N\to\infty}a_N^-(x,y)
 =J_\eta(x,y)
 \label{eq:envelope-limit}
\end{equation}
for $\eta$-almost every $(x,y)\in \cG(F_\Gamma)$.
\end{thmm}

\begin{proof}
For every $(x,y)\in \cG(F_\Gamma)$, the graph of the local forward branch
$F_{xy}$ is unbranched.  Proposition~\ref{lkjsddsdew} implies that this graph contains
a relatively open neighborhood of $(x,y)$ in $\cG(F_\Gamma)$.  Compactness
of $\cG(F_\Gamma)$ therefore gives a finite open unbranched cover
$C_1,\ldots,C_r$ of $\cG(F_\Gamma)$, where each $C_j$ is a relatively open subset of $\cG(F_\Gamma)$ contained in the graph of a local forward branch $F_{x_jy_j}$.

Fix one member $C=C_j$.  Since $C$ is a Borel unbranched set, the maps
$\pi_0|_C$ and $\pi_1|_C$ are injective Borel maps.  The Lusin--Souslin
theorem \cite[Theorem~15.1]{kechris1995} shows that $\pi_0(C)$ and $\pi_1(C)$ are Borel and that the branch
$F^C:\pi_0(C)\to\pi_1(C)$ from Definition~\ref{def:branch of graph} is a Borel isomorphism.
Define a finite Borel measure on $\Gamma$ by
\begin{equation}
 \mu_C(A):=\mu\bigl(F^C(A\cap\pi_0(C))\bigr),
 \qquad A\subset\Gamma\text{ Borel}.
 \label{eq:branch-measure}
\end{equation}
This formula also removes the possible ambiguity in the notation
$\mu\circ F^C$: the measure is defined on the domain of $F^C$ by taking
the $\mu$-measure of its image.  Proposition~\ref{236nte} gives
\begin{equation}
 D_\mu\mu_C(x)=J_\eta(x,y)
 \label{eq:branch-RN}
\end{equation}
for $\eta$-almost every $(x,y)\in C$.

Apply Lemma~\ref{lem:dynamical-differentiation} to $\mu$ and $\mu_C$.
Since the first marginal of $\eta$ is $\mu$, there is a subset of $C$ of
full $\eta$-measure on which both \eqref{eq:branch-RN} and the uniform
differentiation conclusion hold.

Fix $(x,y)$ in this subset.  Recall that $C$ is relatively open in $\cG(F_\Gamma)$ and is contained in the graph of a local forward branch, which coincides with $F_{xy}$ near $x$ by Proposition~\ref{lkjsddsdew}. Hence
there is a neighborhood $U$ of
$x$ in the domain of $F_{xy}$ such that
\begin{equation}
 U\cap\pi_0(C)=\{z\in U:F_{xy}(z)\in\Gamma\}\ \text{ and }\ 
 F_{xy}(z)=F^C(z)
 \quad\text{for every }z\in U\cap\pi_0(C).
 \label{eq:local-branch-agreement}
\end{equation}
(For $z\in U\cap\Gamma$ the point $F_{xy}(z)$ need not belong to $\Gamma$, because $\Gamma$ is only backward invariant; conversely, $F_{xy}(z)\in\Gamma$ forces $z\in F^{-1}(\Gamma)=\Gamma$.)
By \eqref{eq:uniform-tail-diameter}, there exists $N_0=N_0(x,y)$ such
that
\[
 B_n'(\underline{x},\epsilon)\subset U
\]
whenever $n\geq N_0$, $0<\epsilon\leq\epsilon_2$, and
$\pi_{01}(\underline{x})=(x,y)$.  Since $\mu$ is supported on $\Gamma$, \eqref{eq:local-branch-agreement}
gives $F_{xy}(B)\cap\Gamma=F^C(B\cap\pi_0(C))$ for every Borel set $B\subset U$, and therefore yields
\begin{equation}
 \mu\bigl(F_{xy}(B_n'(\underline{x},\epsilon))\bigr)
 =\mu_C\bigl(B_n'(\underline{x},\epsilon)\bigr)
 \label{eq:numerator-identification}
\end{equation}
simultaneously for every such $n$, $\epsilon$, and $\underline{x}$.
Combining \eqref{eq:numerator-identification},
Lemma~\ref{lem:dynamical-differentiation}, and \eqref{eq:branch-RN}
proves \eqref{eq:uniform-jacobian} on a subset of $C$ of full
$\eta$-measure.  The cover $C_1,\ldots,C_r$ is finite, so the same
conclusion holds for $\eta$-almost every edge in $\cG(F_\Gamma)$.
The equivalence with \eqref{eq:envelope-limit} is immediate.
\end{proof}

\begin{remark}
The sets $\mathcal A_n^\mu(x,y)$ in \eqref{eq:ratio-family} are subsets
of $[0,+\infty)$, not real numbers.  Thus an expression such as
$\limsup_n\mathcal A_n^\mu(x,y)$ is ambiguous and, under the usual
set-theoretic interpretation, is again a set.  Equations
\eqref{eq:scalar-envelopes}--\eqref{eq:envelope-limit} instead apply
$\sup$ and $\inf$ to each numerical tail first and only then take scalar
limits.  The stronger form \eqref{eq:uniform-jacobian} is precisely the
uniformity needed in Section~5.
\end{remark}

\begin{cor}
\label{cor:uniform-log-error}
For $\eta$-almost every $(x,y)\in G(F_\Gamma)$,
\begin{equation}
\begin{split}
0={}&\lim_{N\to\infty}
\sup\left\{
 \left|
 \log\frac{\mu\bigl(F_{xy}(B_n'(\underline{x},\epsilon))\bigr)}
           {\mu\bigl(B_n'(\underline{x},\epsilon)\bigr)}
 -\log J_\eta(x,y)
 \right|:
 \begin{array}{l}
  n\geq N,\quad 0<\epsilon\leq\epsilon_2,\\
  \underline{x}\in O_\omega(F_\Gamma),\\
  \pi_{01}(\underline{x})=(x,y)
 \end{array}
\right\}.
\end{split}
\label{eq:uniform-log-error}
\end{equation}
\end{cor}

\begin{proof}
By (3.7), $0<J_\eta(x,y)<+\infty$ for $\eta$-almost every $(x,y)$.
Moreover, both coordinate marginals of $\eta$ are $\mu$, so
$x,y\in\supp\mu$ for $\eta$-almost every edge.  The inner-ball estimate
in (4.21), together with the fact that $F_{xy}$ is a local
diffeomorphism sending $x$ to $y$, then shows that the numerator and
denominator in \eqref{eq:uniform-log-error} are positive for every
admissible dynamical ball based at such an edge.
For such an edge, Theorem~\ref{thm:corrected-jacobian} places every
sufficiently deep ratio in a compact subinterval of $(0,+\infty)$
containing $J_\eta(x,y)$.  The conclusion follows from the uniform
continuity of the logarithm on that interval.
\end{proof}

\section{Proofs of Theorems~\ref{sdfasdfcbbsfsasdf} and~\ref{adfasdfqdsdsdxcc}}\label{sct:BD}

Let us first prove the Brin--Katok formula.  In addition to establishing the
formula, the proof below supplies the nonnegativity of the residual
entropy.  The essential new point is that the logarithmic errors are
controlled in absolute value by the functions $P_N$ introduced in
\eqref{eq:correct-PN}.

\begin{proof}[Proof of Theorem \ref{sdfasdfcbbsfsasdf}]
Assume first that $\eta\in\mathcal M_{2,F_\Gamma}$ has an ergodic lift
$\nu\in\mathcal M^e_{\omega,F_\Gamma}$, so that
\[
 \eta=\nu\circ\pi_{01}^{-1},
 \qquad
 \mu=\eta\circ\pi_0^{-1}=\nu\circ\pi_0^{-1}.
\]
Fix $\epsilon\in(0,\epsilon_2]$.  We claim that
\begin{equation}
 \lim_{n\to\infty}-\frac1n
 \log\mu\bigl(B_n'(\underline{x},\epsilon)\bigr)=H_\eta
 \label{eq:coordinate-BK}
\end{equation}
for $\nu$-almost every
$\underline{x}=(x_i)_{i=0}^\infty\in O_\omega(F_\Gamma)$.

For $0\leq k\leq n-1$, the definitions of the dynamical balls and the
local branches give the exact identity
\[
 F_{x_kx_{k+1}}
 \bigl(B_{n-k}'(\sigma^k(\underline{x}),\epsilon)\bigr)
 =B_{n-k-1}'(\sigma^{k+1}(\underline{x}),\epsilon),
\]
where $B_0'(\sigma^n(\underline{x}),\epsilon)=B'(x_n,\epsilon)$.
Telescoping the corresponding measures yields
\begin{equation}
\begin{split}
-\frac1n\log\mu\bigl(B_n'(\underline{x},\epsilon)\bigr)
={}&-\frac1n\log\mu\bigl(B'(x_n,\epsilon)\bigr)\\
&+\frac1n\sum_{k=0}^{n-1}
 \log\frac{
  \mu\bigl(F_{x_kx_{k+1}}
       (B_{n-k}'(\sigma^k(\underline{x}),\epsilon))\bigr)}
 {\mu\bigl(B_{n-k}'(\sigma^k(\underline{x}),\epsilon)\bigr)}.
\end{split}
\label{eq:telescoping}
\end{equation}

The first term on the right is negligible.  Indeed, by (4.11),
\[
 B(x,\lambda^{-1/4}\epsilon)\subset B'(x,\epsilon).
\]
Since $\supp\mu$ is compact, there exists $c_\epsilon>0$ such that
\begin{equation}
 \mu\bigl(B(x,\lambda^{-1/4}\epsilon)\bigr)
 \geq c_\epsilon
 \quad\text{for every }x\in\supp\mu.
 \label{eq:uniform-positive-mass}
\end{equation}
To see this directly, cover $\supp\mu$ by finitely many balls of radius
$\lambda^{-1/4}\epsilon/2$ centered in $\supp\mu$ and take the minimum
of their positive $\mu$-masses.  Since
$\nu\circ\pi_n^{-1}=\mu$ for every $n\in\mathbb N_0$, almost every orbit
has $x_n\in\supp\mu$ for all $n$.  Hence
\begin{equation}
 \lim_{n\to\infty}\frac1n
 \log\mu\bigl(B'(x_n,\epsilon)\bigr)=0
 \quad\text{for }\nu\text{-almost every }\underline{x}.
 \label{eq:terminal-term}
\end{equation}

For such an orbit, define
\begin{equation}
\begin{split}
G_n(\underline{x}):={}&\frac1n\sum_{k=0}^{n-1}
 \left[
 \log\frac{
  \mu\bigl(F_{x_kx_{k+1}}
       (B_{n-k}'(\sigma^k(\underline{x}),\epsilon))\bigr)}
 {\mu\bigl(B_{n-k}'(\sigma^k(\underline{x}),\epsilon)\bigr)}
 -\log J_\eta(x_k,x_{k+1})
 \right].
\end{split}
\label{eq:Gn-definition}
\end{equation}
By Corollary~3.1,
\begin{equation}
 \lim_{n\to\infty}\frac1n\sum_{k=0}^{n-1}
 \log J_\eta(x_k,x_{k+1})=H_\eta
 \quad\text{for }\nu\text{-almost every }\underline{x}.
 \label{eq:Jacobian-Birkhoff}
\end{equation}
Thus, in view of \eqref{eq:telescoping} and
\eqref{eq:terminal-term}, it remains to prove
$G_n\to0$ almost everywhere.

With $\epsilon\in(0,\epsilon_2]$ fixed as above, define
\begin{equation}
\begin{split}
P_N(x,y):={}&
\sup\left\{
 \left|
 \log\frac{\mu\bigl(F_{xy}(B_n'(\underline{x},\epsilon))\bigr)}
           {\mu\bigl(B_n'(\underline{x},\epsilon)\bigr)}
 -\log J_\eta(x,y)
 \right|:
 \begin{array}{l}
  n\geq N,\quad
  \underline{x}\in O_\omega(F_\Gamma),\\
  \pi_{01}(\underline{x})=(x,y)
 \end{array}
\right\}.
\end{split}
\label{eq:correct-PN}
\end{equation}
Then $P_1\geq P_2\geq\cdots\geq0$ and
$P_N(x,y)\to0$ for $\eta$-almost every $(x,y)$.  With this definition,
we set $P_N=0$ on the exceptional $\eta$-null set on which the displayed
ratios or $J_\eta$ are not defined.  Thus each $P_N$ is an everywhere
defined nonnegative function modulo completion.
With this convention,
the error term $G_n$ satisfies the two-sided estimate
\begin{equation}
 |G_n(\underline{x})|
 \leq \frac1n\sum_{k=0}^{n-1}P_{n-k}(x_k,x_{k+1}).
 \label{eq:two-sided-Gn}
\end{equation}
The absolute value in \eqref{eq:correct-PN} is essential: without it,
one obtains only an upper bound for $G_n$ and cannot conclude that
$G_n\to0$ from the dominated-convergence argument.

We next establish an integrable bound for the tail errors.  Let $L$ be
a Besicovitch--Morse covering constant for the family
\eqref{eq:manifold-family}, and let $M,M'\in\mathbb N$ be such that
\[
 \#F_\Gamma(x)\leq M,
 \qquad
 \#F_\Gamma^{-1}(x)\leq M'
 \quad\text{for all }x\in\Gamma.
\]
For $m\geq1$ and
$\underline{z}\in O_\omega(F_\Gamma)$, put
\[
 \mathscr R_m(\underline{z}):=
 \frac{\mu\bigl(F_{z_0z_1}
       (B_m'(\underline{z},\epsilon))\bigr)}
      {\mu\bigl(B_m'(\underline{z},\epsilon)\bigr)}.
\]
Here and below the ratio is considered only when its denominator is
positive.  On the full $\eta$-measure set relevant to the proof, both
its numerator and denominator are positive by the support argument in
Corollary~\ref{cor:uniform-log-error}.
For $t>0$, define
\[
\begin{split}
 I_{t,+}:={}&\bigl\{(z_0,z_1)\in G(F_\Gamma):
 \mathscr R_m(\underline{z})>e^t
 \text{ for some }m\geq1\text{ and }
 \pi_{01}(\underline{z})=(z_0,z_1)\bigr\},\\
 I_{t,-}:={}&\bigl\{(z_0,z_1)\in G(F_\Gamma):
 0<\mathscr R_m(\underline{z})<e^{-t}
 \text{ for some }m\geq1\text{ and }
 \pi_{01}(\underline{z})=(z_0,z_1)\bigr\}.
\end{split}
\]
These sets are universally measurable by the same standard-Borel
parameter argument\footnote{
The supremum in \eqref{eq:correct-PN} is taken over a generally
uncountable family of orbit extensions, so its measurability should not
be inferred from countability.  Choose the chart index $x\mapsto i_x$ by
a finite Borel partition subordinate to the chart cover.  On each chart
piece and for each fixed $n$, the local branches and the compact
dynamical balls depend Borel measurably on the parameters; consequently,
the ratio in \eqref{eq:correct-PN} is Borel on the admissible standard
Borel parameter space.  The supremum over its fibers is therefore upper
semianalytic and hence universally measurable.  Thus $P_N$ may be
integrated with respect to the completion of $\eta$, as is done in
Section~5.  If ordinary Borel functions are desired, an additional
countable reduction must be proved rather than assumed.}
all measures
below are understood on their completions.

We claim that
\begin{equation}
 \eta(I_{t,+})\leq LM'e^{-t},
 \qquad
 \eta(I_{t,-})\leq LMe^{-t}.
 \label{eq:geometric-tails}
\end{equation}

Here $M_*\in\mathbb N$ is a constant depending only on $(\Gamma,F)$; it is defined in the proof of the second inequality below.
For each edge $e=(z_0,z_1)\in I_{t,+}$, choose an admissible set
\[
 A_e=B_m'(\underline{z},\epsilon)
 \quad\text{such that}\quad
 \mu(F_{z_0z_1}(A_e))>e^t\mu(A_e).
\]
Apply
Theorem~\ref{thm:BM-dynamical-balls} to the centered family
$\{(z_0,A_e):e\in I_{t,+}\}$.  It produces at most $L$ disjoint
subfamilies whose unions cover $\pi_0(I_{t,+})$.  Within each disjoint
subfamily, the images $F_{z_0z_1}(A_e)$ have multiplicity at most $M'$:
if a point $y$ belongs to several such images, their distinct preimages
belong to the corresponding pairwise-disjoint sets $A_e$ and all lie in
$F_\Gamma^{-1}(y)$.  Therefore
\[
 \sum_e\mu(F_{z_0z_1}(A_e))\leq M'
\]
on each selected subfamily.  Summing over the at most $L$ subfamilies
gives
\[
 e^t\mu(\pi_0(I_{t,+}))\leq LM'.
\]
Since the first marginal of $\eta$ is $\mu$, the first inequality in
\eqref{eq:geometric-tails} follows.

All sets selected in this argument have positive $\mu$-measure.
Consequently, each pairwise-disjoint selected subfamily is at most
countable, so the displayed sums and the countable additivity used above
are legitimate.

For $e=(z_0,z_1)\in I_{t,-}$, use instead
\[
 A_e':=F_{z_0z_1}(A_e)
 =B_{m-1}'(\sigma(\underline{z}),\epsilon),
\]
which is centered at $z_1$ and belongs to the family in
\eqref{eq:manifold-family}; this is the reason for including depth zero
in Theorem~\ref{thm:BM-dynamical-balls}.  Now
$\mu(A_e)>e^t\mu(A_e')$.  Apply the covering theorem to the sets $A_e'$.

Inside each disjoint subfamily, the inverse images $A_e$ have
multiplicity at most $M_*$ at every point of $\Gamma$, where $M_*$ denotes the maximal cardinality of a $\kappa$-separated subset of $\Gamma$ and $\kappa:=(1-\lambda^{-3/4})\epsilon_0$.
Indeed, let $x\in\Gamma$ belong to $A_{e_1},\dots,A_{e_k}$, where $e_i=(z_0^i,z_1^i)$ and the sets $A'_{e_i}$ are pairwise disjoint. The points $a_i:=F_{z_0^iz_1^i}(x)\in A'_{e_i}$ are pairwise distinct elements of $F(x)$, but they need not lie in $\Gamma$ (recall that $\Gamma$ is only backward invariant), so the bound $\#F_\Gamma(x)\leq M$ cannot be applied directly. Since $x=g_{z_1^iz_0^i}(a_i)\in U_{\epsilon_0}(z_0^i)$, we have $d(z_0^i,z_0^j)<2\epsilon_0$ for all $i,j$; moreover, by \eqref{vrfdmf34re} and \eqref{veffb117}, $A'_{e_i}\subseteq B(z_1^i,\lambda^{1/4}\epsilon_1)$, and $\lambda^{1/4}\epsilon_1<\lambda^{-3/4}\epsilon_0$. If $d(z_1^i,z_1^j)\leq\kappa$ for some $i\neq j$, then $a_j\in U_{\epsilon_0}(z_1^i)\cap U_{\epsilon_0}(z_1^j)$, and Proposition~\ref{lkjsddsdew} gives $g_{z_1^iz_0^i}(a_j)=g_{z_1^jz_0^j}(a_j)=x=g_{z_1^iz_0^i}(a_i)$; as $g_{z_1^iz_0^i}$ is injective, $a_i=a_j$, a contradiction. Thus $z_1^1,\dots,z_1^k\in\Gamma$ are $\kappa$-separated, and $k\leq M_*$.
Hence
$e^t\mu(\pi_1(I_{t,-}))\leq LM_*$.  The second marginal of $\eta$ is also
$\mu$, proving the second inequality in
\eqref{eq:geometric-tails}.

Let $\cQ$ and $\cR$ be the forward and backward kernels of $\eta$ and set
\[
 I_{t,\cQ}:=\{(x,y)\in \cG(F_\Gamma):\cQ_x(y)<e^{-t}\},
 \qquad
 I_{t,\cR}:=\{(x,y)\in \cG(F_\Gamma):\cR_y(x)<e^{-t}\}.
\]
Disintegration and the bounds on the number of images and preimages give
\begin{equation}
 \eta(I_{t,\cQ})\leq Me^{-t},
 \qquad
 \eta(I_{t,\cR})\leq M'e^{-t}.
 \label{eq:kernel-tails}
\end{equation}
If $P_1(x,y)>t$, then for some admissible ratio
$r=\mathscr R_m(\underline{z})$ based at $(x,y)$,
\[
 |\log r-\log J_\eta(x,y)|>t.
\]
Either $|\log r|>t/2$ or $|\log J_\eta(x,y)|>t/2$.  Since
$J_\eta(x,y)=\cQ_x(y)/\cR_y(x)$, it follows that
\begin{equation}
 \{P_1>t\}\subset
 I_{t/2,+}\cup I_{t/2,-}\cup I_{t/2,\cQ}\cup I_{t/2,\cR}
 \quad\text{modulo an }\eta\text{-null set}.
 \label{eq:P1-event-inclusion}
\end{equation}
Consequently, \eqref{eq:geometric-tails} and
\eqref{eq:kernel-tails} imply
\begin{equation}
 \eta(P_1>t)
 \leq (L+1)(M+M'+M_*)e^{-t/2},
 \qquad t>0.
 \label{eq:P1-tail}
\end{equation}
In particular, $P_1\in L^1(\eta)$ and hence
$0\leq P_N\leq P_1$ belongs to $L^1(\eta)$ for every $N$.

The estimate \eqref{eq:P1-tail}, stationarity, and the Borel--Cantelli
lemma also show that, for every fixed $j\in\mathbb N$,
\begin{equation}
 \lim_{n\to\infty}\frac1n
 P_1(x_{n-j},x_{n-j+1})=0
 \quad\text{for }\nu\text{-almost every }\underline{x}.
 \label{eq:BC-tail}
\end{equation}
Indeed, for every $a>0$,
\[
 \sum_{n>j}
 \nu\bigl(P_1(x_{n-j},x_{n-j+1})>an\bigr)
 =\sum_{n>j}\eta(P_1>an)<\infty.
\]

Set
\[
 T_n(\underline{x}):=
 \frac1n\sum_{k=0}^{n-1}P_{n-k}(x_k,x_{k+1}).
\]
By \eqref{eq:two-sided-Gn}, $|G_n|\leq T_n$.  Fix $N\in\mathbb N$.
For $n>N$, monotonicity of the functions $P_j$ gives
\begin{equation}
\begin{split}
T_n(\underline{x})
\leq{}&\frac1n\sum_{k=0}^{n-N-1}P_N(x_k,x_{k+1})
 +\sum_{j=1}^{N}\frac1nP_1(x_{n-j},x_{n-j+1}).
\end{split}
\label{eq:triangular-splitting}
\end{equation}
The Birkhoff ergodic theorem applied to $P_N$, together with
\eqref{eq:BC-tail}, yields
\begin{equation}
 \limsup_{n\to\infty}T_n(\underline{x})
 \leq\int_{\cG(F_\Gamma)}P_N\,d\eta
 \quad\text{for }\nu\text{-almost every }\underline{x}.
 \label{eq:Tn-bound}
\end{equation}
Corollary~\ref{cor:uniform-log-error} gives $P_N\to0$ almost everywhere,
while $0\leq P_N\leq P_1\in L^1(\eta)$.  Dominated convergence therefore
implies $\int P_N\,d\eta\to0$.  Letting $N\to\infty$ in
\eqref{eq:Tn-bound}, we obtain
\begin{equation}
 \lim_{n\to\infty}G_n(\underline{x})=0
 \quad\text{for }\nu\text{-almost every }\underline{x}.
 \label{eq:Gn-zero}
\end{equation}
Equations \eqref{eq:telescoping}, \eqref{eq:terminal-term},
\eqref{eq:Jacobian-Birkhoff}, and \eqref{eq:Gn-zero} prove
\eqref{eq:coordinate-BK}.

We now return to the Bowen dynamical balls in \eqref{dynamical level}.  Put
\[
 \epsilon_3:=\lambda^{-1/2}\epsilon_2.
\]
For any $\delta\in(0,\epsilon_3)$, define
$\epsilon_-:=\lambda^{-1/4}\delta$ and
$\epsilon_+:=\lambda^{1/4}\delta$.  Both belong to $(0,\epsilon_2)$,
and \eqref{2222222222220kkp} gives
\begin{equation}
 B_n'(\underline{x},\epsilon_-)
 \subset B_n(\underline{x},\delta)
 \subset B_n'(\underline{x},\epsilon_+).
 \label{eq:Bowen-coordinate-sandwich}
\end{equation}
Applying \eqref{eq:coordinate-BK} to $\epsilon_-$ and $\epsilon_+$ and
using monotonicity of $\mu$ proves
\[
 \lim_{n\to\infty}-\frac1n
 \log\mu\bigl(B_n(\underline{x},\delta)\bigr)=H_\eta
\]
for $\nu$-almost every $\underline{x}$.  This is \eqref{vwh93a}.

It remains to prove $H_\eta\geq0$ for every
$\eta\in\mathcal M_{2,F_\Gamma}$.  If
$\rho\in\mathcal M^e_{2,F_\Gamma}$, Proposition~\ref{prop: extreme points}(2) supplies an
ergodic lift of $\rho$, and \eqref{vwh93a} shows
\[
 H_\rho=\lim_{n\to\infty}-\frac1n
 \log\mu_\rho(B_n(\underline{x},\delta))\geq0.
\]
Here $\mu_\rho:=\rho\circ\pi_0^{-1}$, and $\delta\in(0,\epsilon_3)$ is arbitrary.
Since $\mathcal M_{2,F_\Gamma}$ is compact, convex, and metrizable,
Choquet's theorem represents any $\eta\in\mathcal M_{2,F_\Gamma}$ as
the barycenter of a probability measure $\tau$ supported on
$\mathcal M^e_{2,F_\Gamma}$.  The affinity formula in Theorem~\ref{thm: properties of entropies}(2)
therefore gives
\[
 H_\eta=\int H_\rho\,d\tau(\rho)\geq0.
\]
This completes the proof of Theorem~\ref{sdfasdfcbbsfsasdf}.
\end{proof}

\medskip

We next deduce the Ma\~n\'e--Manning formula.  We use a direct
pointwise-dimension argument in which the order of the inner and outer
estimates is tracked explicitly after taking logarithms.

\begin{proof}[Proof of Theorem \ref{adfasdfqdsdsdxcc}]
Assume first that condition~(1) of Theorem~\ref{adfasdfqdsdsdxcc} holds.  Thus
$\eta=\nu\circ\pi_{01}^{-1}$ for some
$\nu\in\mathcal M^e_{\omega,F_\Gamma}$ and
$\mu=\nu\circ\pi_0^{-1}$.  By \eqref{eq:defchi},
\[
 \chi_\eta=\int_{\cG(F_\Gamma)}
 \log\|F_{x_0x_1}'(x_0)\|_{\mathfrak{g}}\,d\eta(x_0,x_1)
 \geq\log\lambda>0.
\]
For $\nu$-almost every
$\underline{x}=(x_i)_{i=0}^\infty$, the Birkhoff ergodic theorem and
conformality give
\begin{equation}
 \lim_{n\to\infty}-\frac1n
 \log\|g_{x_n\cdots x_0}'(x_n)\|_{\mathfrak{g}}
 =\lim_{n\to\infty}\frac1n\sum_{k=0}^{n-1}
 \log\|F_{x_kx_{k+1}}'(x_k)\|_{\mathfrak{g}}
 =\chi_\eta.
 \label{eq:Lyapunov-Birkhoff}
\end{equation}

Choose
\[
 \delta\in(0,\min\{\epsilon_3,\bfK^{-1}\})
\]
and then fix an orbit $\underline{x}$ for which both \eqref{eq:Lyapunov-Birkhoff} and \eqref{vwh93a} (with this $\delta$) hold; such orbits form a set of full $\nu$-measure. Write
\[
 s_n:=\|g_{x_n\cdots x_0}'(x_n)\|_{\mathfrak{g}},
 \qquad
 r_n:=\delta \bfK^{-1}s_n,
 \qquad
 R_n:=\delta \bfK s_n.
\]
Conformality and Definition~\ref{sdgsdgweldb}(e) imply
$s_{n+1}<\lambda^{-1}s_n$, so both $(r_n)$ and $(R_n)$ decrease to zero.
Moreover, \eqref{eq:Lyapunov-Birkhoff} gives
\begin{equation}
 \lim_{n\to\infty}-\frac1n\log r_n
 =\lim_{n\to\infty}-\frac1n\log R_n
 =\chi_\eta.
 \label{eq:radii-rates}
\end{equation}
The bounded-distortion inclusions \eqref{24j521} read
\begin{equation}
 B(x_0,r_n)
 \subset B_n(\underline{x},\delta)
 \subset B(x_0,R_n).
 \label{eq:metric-dynamical-sandwich}
\end{equation}

Let
\[
 a_n:=-\log\mu(B_n(\underline{x},\delta)),
 \qquad
 b(r):=-\log r.
\]
By Theorem~\ref{sdfasdfcbbsfsasdf}, $a_n/n\to H_\eta$.  For every sufficiently small $r>0$,
choose $n=n(r)$ so that $r_{n+1}<r\leq r_n$.  The left inclusion in
\eqref{eq:metric-dynamical-sandwich} implies
\[
 \frac{-\log\mu(B(x_0,r))}{-\log r}
 \geq \frac{a_n}{b(r_{n+1})}.
\]
Using \eqref{eq:radii-rates} and letting $r\downarrow0$ gives
\begin{equation}
 \liminf_{r\downarrow0}
 \frac{\log\mu(B(x_0,r))}{\log r}
 \geq\frac{H_\eta}{\chi_\eta}.
 \label{eq:lower-local-dimension}
\end{equation}
Similarly, choose $m=m(r)$ such that $R_{m+1}<r\leq R_m$.  Since
$B_{m+1}(\underline{x},\delta)\subset B(x_0,R_{m+1})\subset B(x_0,r)$,
we have
\[
 \frac{-\log\mu(B(x_0,r))}{-\log r}
 \leq \frac{a_{m+1}}{b(R_m)}.
\]
It follows that
\begin{equation}
 \limsup_{r\downarrow0}
 \frac{\log\mu(B(x_0,r))}{\log r}
 \leq\frac{H_\eta}{\chi_\eta}.
 \label{eq:upper-local-dimension}
\end{equation}
Combining \eqref{eq:lower-local-dimension} and
\eqref{eq:upper-local-dimension}, we obtain
\begin{equation}
 \lim_{r\downarrow0}
 \frac{\log\mu(B(x_0,r))}{\log r}
 =\frac{H_\eta}{\chi_\eta}
 \quad\text{for }\mu\text{-almost every }x_0.
 \label{eq:exact-local-dimension}
\end{equation}
Thus $\mu$ is exact dimensional, and the standard characterization of
the dimension of an exact-dimensional measure (see \cite[Theorem~4.4]{young1982dimension})
gives
\[
 \operatorname{HD}(\mu)=\frac{H_\eta}{\chi_\eta}.
\]
This proves Theorem~\ref{adfasdfqdsdsdxcc} under condition~(1).

Now assume condition~(2): $\mu\in\mathcal M^e_{F_\Gamma}$ and
$\eta\in\mathcal M_{2,F_\Gamma}$ has first marginal $\mu$.  Consider the
compact convex fiber
\[
 \mathscr K_\mu:=
 \{\rho\in\mathcal M_{2,F_\Gamma}:
   \rho\circ\pi_0^{-1}=\mu\}.
\]
By Proposition~\ref{prop: extreme points}(1), every extreme point $\rho$ of $\mathscr K_\mu$
belongs to $\mathcal M^e_{2,F_\Gamma}$.  Proposition~\ref{prop: extreme points}(2) then supplies
an ergodic lift of $\rho$, so condition~(1), already proved, applies to
the pair $(\mu,\rho)$.  If $\theta:=\operatorname{HD}(\mu)$, then
\begin{equation}
 H_\rho=\theta\,\chi_\rho
 \quad\text{for every }\rho\in\operatorname{ext}(\mathscr K_\mu).
 \label{eq:extreme-fiber-formula}
\end{equation}
By Choquet's theorem, there exists a probability measure $\tau$ on
$\operatorname{ext}(\mathscr K_\mu)$ whose barycenter is $\eta$.
Theorem~\ref{thm: properties of entropies}(2) and the linearity of the Lyapunov exponent give
\[
 H_\eta=\int H_\rho\,d\tau(\rho),
 \qquad
 \chi_\eta=\int\chi_\rho\,d\tau(\rho).
\]
Integrating \eqref{eq:extreme-fiber-formula} therefore yields
$H_\eta=\theta\chi_\eta$.  Since $\chi_\eta\geq\log\lambda>0$, we conclude
\[
 \operatorname{HD}(\mu)=\theta=\frac{H_\eta}{\chi_\eta}.
\]
This completes the proof of Theorem~\ref{adfasdfqdsdsdxcc}.
\end{proof}

\section{Bowen's inequality for correspondences}\label{lkjaspoiakjjjhsdhfscefd}

\subsection{Pressure functions}\label{sfsdfqwefaccadf}
We first fix a metric $d_3$ on $\cO_\omega (F_\Gamma)$ which is compatible with its product topology. For any $\udx =(x_i)_0^\infty, \underline{y}=(y_i)_0^\infty \in \cO_\omega (F_\Gamma)$, define
\begin{equation}\label{alkjlsoiejlfacvwedf} d_3(\udx, \underline{y}) := \sum_{i=0}^{\infty} 3^{-i} d(x_i, y_i). \end{equation}

Let $(\Gamma , F)$ be a $C^{1+\alpha}$ multi-valued conformal repeller. Recall the definition of pressure functions for $F$ and for the shift map $\sigma$ from \eqref{equ:zeropressurelow} and \eqref{equ:zeropressureupper}:
\begin{equation}\label{cwcw9dsc92g1b}
	P_F (t) := \sup \bigl\{ H_\eta   -t \chi_\eta  : \eta \in \cM_{2,F_\Gamma} \bigr\},
\end{equation}
\begin{equation}\label{9uh3grehvis}
	P_\sigma (t) :=\sup \bigl\{ H^{+}_{\eta} -t\chi_\eta  : \eta \in \cM_{2,F_\Gamma} \bigr\}.
\end{equation}
We call $P_F$ given by \eqref{cwcw9dsc92g1b} the pressure function for $F$ because $H_\eta$ plays a role of the measure-theoretic entropy for the correspondence $F$, see Section~\ref{alkjsdpfoijpqkjdfs}. The pressure function $P_\sigma$ given by \eqref{9uh3grehvis} is actually the classical \emph{topological pressure} of the geometric potential function $\udx \mapsto t \phi (\udx)$ with respect to the shift map $\sigma: \cO_\omega (F_\Gamma) \rightarrow \cO_\omega (F_\Gamma)$, where $\phi$ is a continuous function on $\cO_\omega (F_\Gamma)$ defined as
\begin{equation}\label{slkjsapokjslkcvsfasd}
\phi(\udx) = -\log \|F_{x_0 x_1}'(x_0)\|_{\mathfrak{g}}, \qquad \text{ where } (x_0, x_1) =\pi_{01} (\udx).
\end{equation}
This quantity (topological pressure) can be computed directly (without appealing to \eqref{9uh3grehvis}), see, for example, \cite[Proposition~2.8]{Bowenbook} or \cite[Theorem~3.3.2]{ConformalF}. This connection will be particularly useful when we establish the upper bound for the Hausdorff dimension of $\Gamma$. We summarize the above statements into a proposition and prove it:

\begin{prop}\label{prop:VP}
    The supremum in \eqref{9uh3grehvis} can be attained by some $\eta \in \cM_{2,F_\Gamma}$. Moreover,
    \begin{align}
	P_\sigma (t) &=\max \Bigl\{ h_{\nu} (\sigma) +t \int\! \phi\, \mathrm{d} \nu : \nu \in \cM_{\omega, F_\Gamma} \Bigr\}\label{9uh3grehvis2}\\
    &= \lim_{\epsilon \to 0^+} \limsup_{n \to +\infty} \frac{1}{n} \log \sum_{\udx \in E_n (\epsilon)} \exp \bigg( t\sum_{k=0}^{n-1} \phi \big( \sigma^k (\udx) \big) \bigg),\label{9uh3grehvis3}
\end{align}
    where $\phi$ is given by \eqref{slkjsapokjslkcvsfasd}, and $E_n (\epsilon)$ is an arbitrary maximal $(n, \epsilon)$-separated subset of $\cO_\omega (F_\Gamma)$, i.e., it is a maximal (in the sense of inclusion) subset of $\cO_\omega (F_\Gamma)$ satisfying that for any distinct $\udx, \underline{y} \in E_n (\epsilon)$, we have $d_3 \big( \sigma^k(\udx), \sigma^k (\underline{y}) \big) >\epsilon$ for some $k \in \{ 0, \dots, n \}$.
\end{prop}

Let us first show $\sigma$ is expansive in order to apply Rokhlin's formula (Theorem~\ref{thm: rokhlin formula}).
Let $\epsilon_2, \bfK >0$ be constants satisfying Theorem~\ref{bounded distortion for Euclidean dynamic balls}.

\begin{lem}\label{lem:pre_expansive}
    Let $(\Gamma, F)$ be a $C^{1+\alpha}$ multi-valued conformal repeller, $n \in \N$, and $\epsilon \in (0, \epsilon_2]$. If $\udx, \underline{y} \in \cO_\omega (F_\Gamma)$ satisfy $d_3 \big( \sigma^k (\udx), \sigma^k (\underline{y}) \big) \leq \epsilon$ for all $k \in [0,n] \cap \Z$, then
    \begin{equation}\label{beni}
        d(x_0, y_0) \leq \epsilon \bfK \| g_{x_n \dots x_0} ' (x_n) \|_\mathfrak{g} \leq \lambda^{-n} \epsilon \bfK.
    \end{equation}
\end{lem}

\begin{proof}
    Let $\udx =(x_i)_0^\infty$ and $\underline{y} := (y_i)_0^\infty$.
    We can see from \eqref{alkjlsoiejlfacvwedf} that $d_3 \big( \sigma^k (\udx), \sigma^k (\underline{y}) \big) \geq d(x_k, y_k)$, so we have $d(x_k ,y_k) \leq \epsilon \leq \epsilon_2$ for all $k \in [0,n] \cap \Z$. By Proposition~\ref{lkjsddsdew}, $g_{x_n \dots x_0}$ and $g_{y_n \dots y_0}$ are the same in their common domain. Together with \eqref{gyxy=x}, we get
    \begin{equation}
        g_{x_n \dots x_0} (y_n) =g_{y_n \dots y_0} (y_n) =g_{y_1 y_0}( g_{y_2 y_1} (\dots g_{y_n y_{n-1}} (y_n) \dots)) =y_0.
    \end{equation}
    Thus, $y_0 \in B_n (\udx, \epsilon)$.
    Then \eqref{beni} follows from \eqref{24j521} in Theorem~\ref{bounded distortion for Euclidean dynamic balls} and \eqref{veffb117}.
\end{proof}

\begin{cor}\label{lem:expansive}
    Let $(\Gamma, F)$ be a $C^{1+\alpha}$ multi-valued conformal repeller. Then the shift map $\sigma : \cO_\omega (F_\Gamma) \rightarrow \cO_\omega (F_\Gamma)$ is expansive, i.e., there is a constant $\delta >0$ such that if $\udx, \underline{y} \in \cO_\omega (F_\Gamma)$ satisfy $d_3 \big( \sigma^n (\udx), \sigma^n (\underline{y}) \big) < \delta$ for all $n \in \N_0$, then $\udx =\underline{y}$.
\end{cor}

\begin{proof}
    Let $\delta := \epsilon_2$. Assume $\udx =(x_i)_0^\infty, \underline{y}=(y_i)_0^\infty \in \cO_\omega (F_\Gamma)$ satisfy $d_3 \big( \sigma^n (\udx), \sigma^n (\underline{y}) \big) < \epsilon_2$ for all $n \in \N_0$. Applying Lemma~\ref{lem:pre_expansive} for any $n \in \N$ and letting $n \to +\infty$, \eqref{beni} implies $d(x_0, y_0)=0$, i.e., $x_0 =y_0$. Applying the above argument to $\sigma^k (\udx)$ and $\sigma^k (\underline{y})$, we get $x_k =y_k$ for any $k \in \N_0$. Hence $\udx =\underline{y}$.
\end{proof}

Although Proposition~\ref{prop:VP} follows by some proofs in \cite{li2023thermodynamic}, we provide a brief proof here.

\begin{proof}[Proof of Proposition~\ref{prop:VP}]
    By Corollary~\ref{lem:expansive}, $\sigma$ is expansive. Thus, by \cite[Theorem~3.5.6]{ConformalF}, the maximum in the right side of \eqref{9uh3grehvis2} can be attained by some $\nu \in \cM_{\omega, F_\Gamma}$.
    The right side of \eqref{9uh3grehvis2}, by the Variational Principle (\cite[2.17]{Bowenbook}), is the topological pressure of $t\phi$ with respect to $\sigma$, and \eqref{9uh3grehvis3} is exactly an expression for this topological pressure, see \cite[Theorem~3.3.2]{ConformalF}.
    
    It remains to prove that the right side of \eqref{9uh3grehvis} and \eqref{9uh3grehvis2} are equal, and that the supremum in \eqref{9uh3grehvis} can be attained.
    Note from Remark~\ref{tototo} and \eqref{slkjsapokjslkcvsfasd} that we have $\nu \circ \pi_{01}^{-1} \in \cM_{2,F_\Gamma}$ and $\int \!\phi\, \mathrm{d} \nu =-\chi_{\nu \circ \pi_{01}^{-1}}$ whenever $\nu \in \cM_{\omega, F_\Gamma}$. Hence, it is sufficient to prove
    \begin{equation}\label{vtbvp0v}
        H_\eta^+ =\max \{ h_\nu (\sigma) : \nu \in \cM_{\omega, F_\Gamma}, \nu \circ \pi_{01}^{-1} =\eta \}
    \end{equation}
    for any $\eta \in \cM_{2, F_\Gamma}$.
    Indeed, applying Theorem~\ref{thm: rokhlin formula} (we can apply it because $\sigma$ is expansive) and the conditional entropy notation from Section~\ref{sct: Proof of TheoremA}, we have
\begin{equation}\label{wf334fkf}
	h_\nu (\sigma) =H_\nu (x_0 |x_1, x_2, \dots) \quad \text{ and } \quad H_\eta^+ =h_{\heta} (\sigma) =H_\eta (x_0 |x_1).
\end{equation}
    If $\eta = \nu \circ \pi_{01}^{-1}$, then $\eta$ is the marginal distribution of $(x_0, x_1)$ when $\nu$ is the joint distribution of $(x_i)_0^\infty$. In this case, we have $h_\nu (\sigma) \leqslant H_\eta^+$ because the former one is conditioned on more information. Hence $H_\eta^+$ is an upper bound for the right side of \eqref{vtbvp0v}. The equality \eqref{vtbvp0v} holds because $H_\eta^+ =h_{\heta} (\sigma)$ and, by Proposition~\ref{asdfaksoilksdfsaacllksdf}, $\heta \in \cM_{\omega ,F_\Gamma}$ and $\heta \circ \pi_{01}^{-1} =\eta$.
\end{proof}

The pressure functions also have the following properties:

\begin{prop}\label{lkjasdfopijakjlsdfcsdcc}
	The pressure functions $P_\sigma$ and $P_F$ are non-negative at $t=0$, continuous, convex, strictly decreasing, diverging to $-\infty$ as $t\to +\infty$, and have unique zeros, denoted by $t^\sigma$ and $t^F$, respectively. Moreover, we have $P_\sigma (t) \geqslant P_F (t)$ for all $t \in \R$ and $0 \leqslant t^F \leqslant t^\sigma$.
\end{prop}

\begin{proof}
	Recall $P_F$ and $P_\sigma$ are given by \eqref{cwcw9dsc92g1b} and \eqref{9uh3grehvis}, respectively.
	First, $P_\sigma (0) \geqslant 0$ is from $H_\eta^+ \geq 0$ in \eqref{logM2} and $P_F (0) \geqslant 0$ is from $H_\eta \geq 0$ in Theorem~\ref{sdfasdfcbbsfsasdf}. They are convex because they are both the supremum of a family of affine functions.

    Recall from Proposition~\ref{lkjsddsdew} that $g_{x_1 x_0}$ and $g_{y_1 y_0}$ coincide on their common domain when $(x_0, x_1), (y_0, y_1) \in \cG(F_\Gamma)$ are sufficiently close. Thus $(x_0, x_1) \mapsto g_{x_1 x_0} '(x_1)$ is continuous. Since $\cG(F_\Gamma)$ is compact, we can choose $\lambda '>0$ such that $\| g_{x_1 x_0} '(x_1) \|_\mathfrak{g} \geq \lambda'^{-1}$, i.e., $\| F_{x_0 x_1} '(x_0) \|_\mathfrak{g} \leq \lambda '$ for all $(x_0, x_1) \in \cG (F_\Gamma)$. Combining with \eqref{eq:defchi}, we have
    \begin{equation}
        \log \lambda \leq \chi_\eta \leq \log \lambda '
    \end{equation}
    for all $\eta \in \cM_{2, F_\Gamma}$. This implies $P_\sigma$ and $P_F$ are continuous. Together with the fact that $H_\eta^+$ and $H_\eta$ are uniformly bounded from above for all $\eta$ (see \eqref{logM2}), it follows that $P_\sigma$ and $P_F$ diverge to $-\infty$ as $t\to +\infty$. Together with convexity, they are strictly decreasing and have unique zeros, and their zeros are non-negative because $P_\sigma (0) \geqslant 0$ and $P_F (0) \geqslant 0$.
	Finally, $P_\sigma (t) \geqslant P_F (t)$ follows directly from $H_\eta \leq H_\eta^+$ (from \eqref{logM2}), and thus $t^F \leqslant t^\sigma$.
\end{proof}

\subsection{Proof of Theorem~\ref{asdfbbdasdfswd}}

\begin{proof}[Proof of Theorem~\ref{asdfbbdasdfswd}]
We first prove that
\begin{equation}\label{efbenh}
    \operatorname{HD}(\Gamma) \geqslant t^F.
\end{equation}

Since both \(H_\eta\) and \(\chi_\eta\) are affine in \(\eta\) (by Theorem~\ref{thm: properties of entropies}~(2) and the definition of \(\chi_\eta\), respectively), and since \(\cM_{2,F_\Gamma}\) is compact and convex, the supremum in \eqref{cwcw9dsc92g1b} may be taken over the extreme points of \(\cM_{2,F_\Gamma}\). Hence,
\begin{equation}\label{cwcw9dsc92g1b2}
0
=
P_F(t^F)
=
\sup \bigl\{
H_\eta - t^F \chi_\eta
:
\eta \in \cM_{2,F_\Gamma}^e
\bigr\}.
\end{equation}

Recall from \eqref{eq:defchi} that \(\chi_\eta\) is uniformly bounded below by a positive constant independent of \(\eta\). Therefore,
\[
\sup \bigl\{
H_\eta/\chi_\eta - t^F
:
\eta \in \cM_{2,F_\Gamma}^e
\bigr\}
=
0,
\]
which yields
\begin{equation}\label{trjbs}
\sup \bigl\{
H_\eta/\chi_\eta
:
\eta \in \cM_{2,F_\Gamma}^e
\bigr\}
=
t^F.
\end{equation}

Let \(\eta \in \cM_{2,F_\Gamma}^e\) be arbitrary. By Proposition~\ref{prop: extreme points}, there exists
\(\nu \in \cM_{\omega,F_\Gamma}^e\) such that
\[
\eta = \nu \circ \pi_{01}^{-1}.
\]
Define
\[
\mu
:=
\eta \circ \pi_0^{-1}
=
\nu \circ \pi_0^{-1}
\in \cM_{F_\Gamma}.
\]
Applying Theorem~\ref{adfasdfqdsdsdxcc}~(1), we obtain
\[
\operatorname{HD}(\Gamma)
\geq
\operatorname{HD}(\mu)
=
H_\eta/\chi_\eta.
\]
Since this holds for every
\(\eta \in \cM_{2,F_\Gamma}^e\), \eqref{efbenh} follows from \eqref{trjbs}.

We now prove that
\[
\operatorname{HD}(\Gamma) \leqslant t^\sigma.
\]

Let \(\epsilon_2,\mathbf{K}>0\) be the constants satisfying Theorem~\ref{bounded distortion for Euclidean dynamic balls}. Fix an arbitrary \(t>t^\sigma\). Since \(P_\sigma\) is strictly decreasing, we have
\[
P_\sigma(t)<0.
\]

For each \(\epsilon>0\) and \(n\in\N\), let \(E_n(\epsilon)\) be a maximal \((n,\epsilon)\)-separated subset\footnote{
Consider the collection of all \((n,\epsilon)\)-separated subsets of \(\cO_\omega(F_\Gamma)\), partially ordered by inclusion. By Zorn's lemma, this collection contains a maximal element.
}
of \(\cO_\omega(F_\Gamma)\). By the characterization \eqref{9uh3grehvis3} of \(P_\sigma(t)\), we may choose
\(\epsilon \in (0,\epsilon_2)\) such that
\begin{equation}\label{sjekh0}
\limsup_{n\to+\infty}
\frac1n
\log
\sum_{\udx\in E_n(\epsilon)}
\exp\bigg(
t\sum_{k=0}^{n-1}
\phi(\sigma^k(\udx))
\bigg)
<
0.
\end{equation}

Consequently, there exists \(N\in\N\) such that for every \(n\geq N\),
\begin{equation}\label{brlnofdb}
\sum_{\udx\in E_n(\epsilon)}
\exp\bigg(
t\sum_{k=0}^{n-1}
\phi(\sigma^k(\udx))
\bigg)
<
1.
\end{equation}

Fix \(n\geq N\). Since \(\cO_\omega(F_\Gamma)\) is compact, the set \(E_n(\epsilon)\) is finite. Write
\[
m:=\#E_n(\epsilon)\in\N,
\]
and enumerate
\[
E_n(\epsilon)
=
\{
\udx^i
:
i\in [1,m]\cap\Z
\},
\qquad
\udx^i=(x_0^i,x_1^i,x_2^i,\dots).
\]
Then, writing $F_{x_0\cdots x_n}:=g_{x_n\cdots x_0}^{-1}$ for the composition of the local forward branches along a finite orbit,  \eqref{brlnofdb} becomes
\begin{equation}\label{bsrmo}
\sum_{i=1}^m
\|F_{x_0^i\cdots x_n^i}'(x_0^i)\|_{\mathfrak g}^{-t}
=
\sum_{\udx\in E_n(\epsilon)}
\exp\bigg(
t\sum_{k=0}^{n-1}
\phi(\sigma^k(\udx))
\bigg)
<
1.
\end{equation}

For each \(i\in [1,m]\cap\Z\), define
\[
B_{i,n}
:=
B\Bigl(
x_0^i,
\epsilon\mathbf K
\,
\|g_{x_n^i\cdots x_0^i}'(x_n^i)\|_{\mathfrak g}
\Bigr).
\]

Let $\udx=(x_0,x_1,\dots)\in\cO_\omega(F_\Gamma)$
be arbitrary. By maximality of \(E_n(\epsilon)\), the set $E_n(\epsilon)\cup\{\udx\}$
cannot be \((n,\epsilon)\)-separated. Hence there exists
\(i\in [1,m]\cap\Z\) such that
\[
d_3\bigl(
\sigma^k(\udx),
\sigma^k(\udx^i)
\bigr)
\leq \epsilon
\qquad
\text{for all }
k\in [0,n]\cap\Z.
\]
Applying Lemma~\ref{lem:pre_expansive}, we obtain
\[
d(x_0,x_0^i)
\leq
\epsilon\mathbf K
\,
\|g_{x_n^i\cdots x_0^i}'(x_n^i)\|_{\mathfrak g},
\]
that is,
\[
\pi_0(\udx)=x_0\in B_{i,n}.
\]

Recall from Definition~\ref{sdgsdgweldb}~(a) that
\[
F(x)\cap\Gamma\neq\emptyset
\qquad
\text{for every }x\in\Gamma.
\]
Therefore, for every \(x\in\Gamma\), there exists an orbit
\(\udx\in\cO_\omega(F_\Gamma)\) such that $\pi_0(\udx)=x$.
The previous argument then shows that
\(x\in B_{i,n}\) for some \(i\in [1,m]\cap\Z\). Hence,
\begin{equation}\label{eq:coverB}
    \{B_{i,n}\}_{i\in [1,m]\cap\Z}
\end{equation}
is a cover of \(\Gamma\).

Moreover,
\begin{equation}\label{alkjasdfopijaldmasdfqwedlkc}
\diam B_{i,n}
=
2\epsilon\mathbf K
\,
\|g_{x_n^i\cdots x_0^i}'(x_n^i)\|_{\mathfrak g}
=
2\epsilon\mathbf K
\,
\|F_{x_0^i\cdots x_n^i}'(x_0^i)\|_{\mathfrak g}^{-1}
\leq
2\epsilon\mathbf K\lambda^{-n}.
\end{equation}

Combining \eqref{alkjasdfopijaldmasdfqwedlkc} with \eqref{bsrmo}, we obtain
\begin{equation}\label{brkms}
\sum_{i=1}^m
(\diam B_{i,n})^t
\leq
(2\epsilon\mathbf K)^t.
\end{equation}

By \eqref{alkjasdfopijaldmasdfqwedlkc}, the maximal diameter of the sets in the cover \eqref{eq:coverB}
tends to \(0\) as \(n\to+\infty\), while \eqref{brkms} shows that the corresponding \(t\)-dimensional sums remain uniformly bounded. Therefore,
\[
\operatorname{HD}(\Gamma)\leq t.
\]
Since \(t>t^\sigma\) was arbitrary, we conclude that
\[
\operatorname{HD}(\Gamma)\leq t^\sigma.
\]

It remains to show
\begin{equation}\label{kutonk}
    t^\sigma-t^F
\leqslant
H_\eta^- /\chi_\eta
\end{equation}
for every measure
\(\eta\in\cM_{2,F_\Gamma}\) satisfying
\[
H_\eta^+ - t^\sigma\chi_\eta =0.
\]

Indeed, for such a measure \(\eta\),
\[
\begin{aligned}
P_F(t^\sigma-H_\eta^- /\chi_\eta)
&\geq
H_\eta-(t^\sigma-H_\eta^- /\chi_\eta)\chi_\eta \\
&=
H_\eta^+-H_\eta^-
-t^\sigma\chi_\eta
+H_\eta^- \\
&=
0.
\end{aligned}
\]
Hence, since $P_F$ is decreasing and $t_F$ is its unique zero, we have $t^\sigma-H_\eta^- /\chi_\eta\leqslant t^F$. This shows \eqref{kutonk}.
\end{proof}

\section{Proof of Theorem~\ref{thm: properties of entropies}}\label{sct: Proof of TheoremA}
In this section, we prove Theorem \ref{thm: properties of entropies} using tools from probability theory and information theory.
We first establish some notations for conditional entropies, which will be used frequently throughout this section.

For any Polish space $X$, let $\cM (X)$ denote the set of all Borel probability measure on $X$ equipped with the weak$^*$ topology.

Let $X$ be a Polish space. For any joint distribution $\eta \in \cM(X^2)$ of a pair $(x_0, x_1)$, we denote the respective conditional entropies by $H_\eta(x_0|x_1)$ and $H_\eta(x_1|x_0)$. Recall that when $\eta \in \cM_{2,F}$ for a finite correspondence $F$ on $X$, the forward and backward kernels $\cQ^\eta$ and $\cR^\eta$ serve as the conditional distributions, yielding
\begin{equation*}
    H_\eta (x_0 |x_1) = \int_X \! H(\cR^\eta_{x_1}) \, \mathrm{d} \mu (x_1) = H_\eta^+ \quad \text{and} \quad H_\eta (x_1 |x_0) = \int_X \! H(\cQ^\eta_{x_0}) \, \mathrm{d} \mu (x_0) = H_\eta^-,
\end{equation*}
where $\mu := \eta \circ \pi_0^{-1} = \eta \circ \pi_1^{-1}$ is the common marginal distribution. Similarly, for $\nu \in \cM(X^\omega)$, we write $H_\nu(x_{i_1}, x_{i_2}, \dots | x_{j_1}, x_{j_2}, \dots)$ to denote the analogous conditional entropy under the joint distribution $\nu$.

The following is useful to prove Theorem~\ref{thm: properties of entropies}~(1):

\begin{thmm}[Rokhlin formula]\label{thm: rokhlin formula}
    Let $F$ be a correspondence on a compact metric space $X$ such that the shift map $\sigma$ on $\cO_\omega (F)$ is expansive. For each $\nu \in \cM_{\omega, F}$ we have
    \begin{equation}\label{ffvfvdvdooo}
        h_\nu (\sigma) =H_\nu (x_0 |x_1, x_2, \dots).
    \end{equation}
    For each $\eta \in \cM_{2,F}$, we have
    \begin{equation}\label{jkdoe0fcxa}
        h_{\heta} (\sigma) =H_\eta (x_0 |x_1) =H_\eta^+
    \end{equation}
\end{thmm}

\begin{proof}
    Since $\sigma$ is expansive on the compact set $\cO_\omega (F_\Gamma)$, \eqref{ffvfvdvdooo} follows from \cite[Lemma~3.5.5 and Theorem~2.9.7]{ConformalF} ,i.e., the Rokhlin formula. If we apply \eqref{ffvfvdvdooo} for $\nu =\heta$, we get
    \begin{equation}\label{vwfvf}
        h_{\heta} (\sigma) =H_{\heta} (x_0 |x_1, x_2, \dots).
    \end{equation}
    Since $\heta$ is the distribution of a Markov process, $x_0$ is conditionally independent\footnote{See \cite[Chapter~8 and Chapter~11]{kallenberg2021fmp} for a comprehensive study of Markov processes and conditional independence. In particular, \cite[Theorems~8.5 and~8.9, Lemma~11.1]{kallenberg2021fmp} are useful in this proof.} of $(x_2, x_3, \dots)$ given $x_1$. Consequently, the conditional distribution of $x_0$ given $(x_1, x_2, \dots)$ depends only on $x_1$. Furthermore, since $\heta \circ \pi_{01}^{-1} =\eta$, this coincides precisely with the conditional distribution of $x_0$ given $x_1$ under the joint distribution $\eta$. This suggests
    \[
    H_{\heta} (x_0 |x_1, x_2, \dots) =H_\eta (x_0 |x_1) =H_\eta^+.
    \]
    Hence, \eqref{jkdoe0fcxa} follows from \eqref{vwfvf}.
\end{proof}

\begin{proof}[Proof of Theorem~\ref{thm: properties of entropies}~(1)]
    Suppose $F$ is single-valued. Then \eqref{finite image preimage} holds with $M=1$.
    Let $\eta \in \cM_{2,F}$ be arbitrary. Then $H_\eta^- =0$ follows by taking $M=1$ in \eqref{logM2}, and, moreover, by \eqref{equ:residueentropy}, we get $H_\eta^+ =H_\eta$. It remains to prove
    \begin{equation}\label{fwewf9}
        H_\eta^+ =h_{\eta \circ \pi_0^{-1}} (F)
    \end{equation}
    when $F$ is expansive.

       Since $F$ is single-valued, a point $x$ determines its full forward orbit $(x, F(x), F^2 (x), \dots)$. We can see that the projection $\pi_0 :\cO_\omega (F) \rightarrow X$ is a homeomorphism, and, moreover, induces a topological conjugacy between the topological dynamical systems $(\cO_\omega (F), \sigma)$ and $(X,F)$. Thus, $\sigma : \cO_\omega (F) \rightarrow \cO_\omega (F)$ and $F$ are expansive simultaneously, and they have the same measure-theoretic entropy:
    \begin{equation}\label{grviotiyi}
        h_{\heta} (\sigma) =h_{\eta \circ \pi_0^{-1}} (F)
    \end{equation}
    because $\heta \circ \pi_0^{-1} =\eta \circ \pi_0^{-1}$. Then \eqref{fwewf9} follows from \eqref{jkdoe0fcxa} and \eqref{grviotiyi}.
\end{proof}

A first thought for proving Theorem~\ref{thm: properties of entropies}~(2) is to deduce the affinity of $H_\eta$ from the affinities of $H_\eta^+$ and $H_\eta^-$ individually. However,
they are in general not affine.
The remaining part of this section is to prove Theorem~\ref{thm: properties of entropies}~(2).

\begin{lem}\label{cjjqnsnz}
	Let $X$ be a compact metric space and $T :X \rightarrow X$ be a continuous map. If $m \in \cM (\cM_{2,T}^e)$\footnote{Here we also see $T$ as a correspondence on $X$ assigning each $x \in X$ the singleton $\{ T(x) \}$, then $\cM_{2,T}$ and $\cM_{2,T}^e$ is defined in Section~\ref{sct: Invariant measures for correspondences}.}, then $\rho := \int \! \eta \, \mathrm{d} m(\eta) \in \cM_{2,T}$ and
	\begin{equation}\label{9299c}
		H_\rho (x_0 |x_1) =\int \! H_\eta (x_0 |x_1) \, \mathrm{d} m(\eta).
	\end{equation}
\end{lem}

\begin{proof}
	First, $\rho \in \cM_{2,T}$ can be verified directly by Definition~\ref{def: invariant measures}. To show \eqref{9299c}, we choose a countable dense subset $\{ f_1, f_2, \dots \}$ of $C(X)$. For each $\eta \in \cM_{2,T}^e$, we define
	\begin{equation*}
		X_\eta := \biggl\{ x \in X: \lim_{n \to +\infty} \frac{1}{n} \sum_{j=1}^n f_k (T^j (x)) =\int_X \! f_k \, \mathrm{d} (\eta \circ \pi_0^{-1}) \text{ for all } k \in \N \biggr\}.
	\end{equation*}
	Note that $\pi_0 : \cG (T) \rightarrow X$ is a homeomorphism, where $\cG (T)$ is the graph of $T$, and thus $\pi_{0*} : \cM_{2,T} \rightarrow \cM_T$ is a linear bijection. Thus, $\eta \circ \pi_0^{-1}$ is different for different $\eta$, so the family of Borel sets $\{ X_\eta \}_{\eta \in \cM_{2,T}^e}$ is pairwise disjoint. Moreover, $\eta \in \cM_{2,T}^e$ implies $\eta \circ \pi_0^{-1} \in \cM_T^e$, i.e., $\eta \circ \pi_0^{-1}$ is ergodic, so we have $$(\eta \circ \pi_0^{-1}) (X_\eta) =1$$ 
    for all $\eta \in \cM_{2,T}^e$ by the Birkhoff ergodic theorem. For each $\eta \in \cM_{2,T}$, let $\cR^\eta$ be its backward kernel, i.e., $\cR^\eta$ satisfying	\begin{equation}\label{fuucncnnns}
		\eta (A \times B) =\int_B \! \cR^\eta_y (A) \, \mathrm{d} (\eta \circ \pi_0^{-1}) (y)
	\end{equation}
	for all Borel sets $A,\, B \subseteq X$.

    We first choose the backward kernels measurably in $\eta$. Recall that $\cM_{2,T}^e$, being the set of extreme points of the metrizable compact convex set $\cM_{2,T}$, is a $G_\delta$ subset of it, hence a Polish space. Write $\mu:=\rho\circ\pi_1^{-1}=\rho\circ\pi_0^{-1}=\int\!\eta\circ\pi_0^{-1}\,\mathrm{d}m(\eta)$. Applying the disintegration theorem \cite[Theorem~3.4]{kallenberg2021fmp} to the Borel probability measure $m(\mathrm{d}\eta)\,\eta(\mathrm{d}x_0,\mathrm{d}x_1)$ on $\cM_{2,T}^e\times X^2$ and to the projection $(\eta,x_0,x_1)\mapsto(\eta,x_1)$, we obtain a probability kernel $(\eta,y)\mapsto\bar\cR_{(\eta,y)}$ from $\cM_{2,T}^e\times X$ to $X$ such that
	\begin{equation*}
		\int_E \eta (A \times B)\,\mathrm{d}m(\eta) =\int_E\!\int_B \! \bar\cR_{(\eta,y)} (A) \, \mathrm{d} (\eta \circ \pi_0^{-1}) (y)\,\mathrm{d}m(\eta)
	\end{equation*}
	for all Borel sets $E\subseteq\cM_{2,T}^e$ and $A,B\subseteq X$. Letting $A$ and $B$ range over a countable $\pi$-system generating $\sB(X)$, we see that for $m$-almost every $\eta$ the kernel $y\mapsto\bar\cR_{(\eta,y)}$ satisfies \eqref{fuucncnnns}. Hence we may, and do, assume that $\cR^\eta_y=\bar\cR_{(\eta,y)}$ for $m$-almost every $\eta$.

	Next, the sets $X_\eta$ are the fibres of a Borel map. Let $X_L\subseteq X$ be the Borel set of all $x$ for which the limits $\ell_k(x):=\lim_{n\to+\infty}\frac1n\sum_{j=1}^n f_k(T^j(x))$ exist for all $k\in\N$, and put $\ell:=(\ell_k)_{k\in\N}\colon X_L\to\R^{\N}$. The map $\Psi\colon\cM_{2,T}^e\to\R^{\N}$, $\Psi(\eta):=\bigl(\int_X f_k\,\mathrm{d}(\eta\circ\pi_0^{-1})\bigr)_{k\in\N}$, is continuous and injective, so by the Lusin--Souslin theorem \cite[Theorem~15.1]{kechris1995} its image is Borel and $\Psi^{-1}$ is Borel on it. Consequently $X_*:=\ell^{-1}\bigl(\Psi(\cM_{2,T}^e)\bigr)=\bigcup_{\eta}X_\eta$ is a Borel set with $\mu(X_*)=1$, the map $e:=\Psi^{-1}\circ\ell\colon X_*\to\cM_{2,T}^e$ is Borel, and $e\equiv\eta$ on $X_\eta$.

	Define $\cR^T_y:=\bar\cR_{(e(y),y)}$ for $y\in X_*$. Then $\cR^T$ is a probability kernel from $X_*$ to $X$, and for $m$-almost every $\eta$ we have $\cR^T_y =\cR^\eta_y$ for all $y \in X_\eta$. By \eqref{fuucncnnns}, for any $A,\, B \in \sB (X)$ we have
	\begin{equation}\label{ccjjnnxncuuroqp}
	\begin{aligned}
		\rho (A \times B) &=\int_{\cM_{2,T}^e} \! \eta (A \times B) \, \mathrm{d} m(\eta) =\int_{\cM_{2,T}^e} \! \int_B \! \cR^\eta_y (A) \, \mathrm{d} (\eta \circ \pi_0^{-1}) (y) \, \mathrm{d} m(\eta)\\
		&= \int_{\cM_{2,T}^e} \! \int_B \! \cR^T_y (A) \, \mathrm{d} (\eta \circ \pi_0^{-1}) (y) \, \mathrm{d} m(\eta)\\
		&\qquad \text{(because } \eta \circ \pi_0^{-1} (X_\eta) =1  \text{ and } \cR^T_y =\cR^\eta_y \text{ for all $y \in X_\eta$} \text{)}\\
		&=\int_B \! \cR^T_y (A) \, \mathrm{d} \mu (y),
	\end{aligned}
	\end{equation}
	where the last equality holds because $\mu =\rho \circ \pi_0^{-1} =\int \! \eta \circ \pi_0^{-1} \, \mathrm{d} m(\eta)$. By \eqref{fuucncnnns} and \eqref{ccjjnnxncuuroqp}, for each $A \in \sB (X)$, $\cR^T_y (A) =\cR^\rho_y (A)$ for $\mu$-almost every $y$. Since $X$ is compact and metrizable, there is a countable $\pi$-system generating $\sB (X)$, we get $\cR^T_y =\cR^\rho_y$ for $\mu$-almost every $y$. Thus,
	\begin{equation*}
	\begin{aligned}
		H_\rho (x_0 |x_1) &=\int_X \! H(\cR^\rho_y) \, \mathrm{d} \mu (y) =\int_X \! H(\cR^T_y) \, \mathrm{d} \mu (y)\\
		&=\int_{\cM_{2,T}^e} \! \int_X \! H(\cR^T_y) \, \mathrm{d} (\eta \circ \pi_0^{-1}) (y) \, \mathrm{d} m(\eta)\\
		&= \int_{\cM_{2,T}^e} \! \int_{X_\eta} \! H(\cR^\eta_y) \, \mathrm{d} (\eta \circ \pi_0^{-1}) (y) \, \mathrm{d} m(\eta) =\int_{\cM_{2,T}^e} \! H_\eta (x_0 |x_1) \, \mathrm{d} m(\eta).
	\end{aligned}
	\end{equation*}
	This proves \eqref{9299c}.
\end{proof}

Recall from Section~\ref{sct: Invariant measures for correspondences} that $\cM_{2,T}$ is compact and convex. By the Choquet theorem (see, e.g., \cite[Section~3]{Phelps2001}), each element in $\cM_{2,T}$ can be represented as the expectation of some Borel probability measure on $\cM_{2,T}^e$. Applying such representation to Lemma~\ref{cjjqnsnz}, we get
\begin{cor}\label{vmvmmvnqz}
	Under the same setting as in Lemma~\ref{cjjqnsnz}, if $m \in \cM (\cM_{2,T})$, then $\rho := \int \! \eta \, \mathrm{d} m(\eta) \in \cM_{2,T}$ and \eqref{9299c} holds.
\end{cor}

In the remaining part of this section, we fix a finite correspondence $F$ on a compact metric space $X$ satisfying \eqref{finite image preimage} with two positive constants $M$ and $M'$.
Define $\cO_{\Z} (F) := \{ (x_i)_{i \in \Z} :x_i \in X,\, x_{i+1} \in F(x_i)$ for all $i \in \Z\}$ and $\tsigma : \cO_{\Z} (F) \rightarrow \cO_{\Z} (F)$ as $\tsigma ((x_i)_{i \in \Z}) =((x_{i+1})_{i \in \Z})$. We still use $\pi_{01} : \cO_{\Z} (F) \rightarrow \cG (F)$ to represent the projection map given by $\pi_{01} ((x_i)_{i \in \Z})= (x_0, x_1)$ and define $\pi_\omega : \cO_{\Z} (F) \rightarrow \cO_\omega (F)$ as
\begin{equation*}
	\pi_\omega ((x_i)_{i \in \Z}) := (x_i)_{i \in \Z_{\geqslant 0}}.
\end{equation*}
Denote by $\cM_{\Z,F}$ be the set of all $\tsigma$-invariant Borel probability measures on $\cO_{\Z} (F)$. For a joint distribution $\tau \in \cM_{\Z,F}$ of $(x_i)_{i \in \Z}$, let $H_\tau (x_{i_1}, x_{i_2}, \dots |x_{j_1}, x_{j_2}, \dots)$ denote the conditional entropy. The condition $\# F(x) \leqslant M$ and $\# F^{-1} (x) \leqslant M'$ for all $x \in X$ ensures that conditioned on at least one $x_i$, the conditional entropy with respect to a measure in $\cM_{2,F},\, \cM_{\omega, F}$, or $\cM_{\Z,F}$ is finite.

\begin{lem}\label{xjxjw9ic}
	If $\tau \in \cM_{\Z,F}$, then $\eta := \tau \circ \pi_{01}^{-1} \in \cM_{2,F}$ and
	\begin{equation}\label{ccjcjjjnnnncnn}
		H_\eta (x_0 |x_1) -H_\eta (x_1 |x_0) =H_\tau (x_0 |x_1, x_2, \dots) -H_\tau (x_0 |x_{-1}, x_{-2}, \dots).
	\end{equation}
\end{lem}

\begin{proof}
	First, $\eta \in \cM_{2,F}$ 
    follows from the same argument as the proof of Proposition~\ref{3props: relations between invariant measure spaces}~(2).
    To prove \eqref{ccjcjjjnnnncnn}, we note that for each $n \in \N$,
	\begin{equation}\label{ccjjjmmmriz}
	\begin{aligned}
		H_\tau (x_0, x_{n+1} |x_1, \dots ,x_n) &=H_\tau (x_0 |x_1, \dots ,x_n) +H_\tau (x_{n+1} |x_0, x_1, \dots ,x_n)\\
		&= H_\tau (x_{n+1} |x_1, \dots ,x_n) +H_\tau (x_0 |x_1, \dots, x_n, x_{n+1}).
	\end{aligned}
	\end{equation}
	Since $\tau$ is $\tsigma$-invariant, we have $H_\tau (x_{n+1} |x_0, x_1, \dots ,x_n) =H_\tau (x_0 |x_{-1}, \dots, x_{-n-1})$ and $H_\tau (x_{n+1} |x_1, \dots ,x_{n-1}) =H_\tau (x_0 |x_{-1}, \dots, x_{-n})$. Thus, \eqref{ccjjjmmmriz} implies
	\begin{equation*}
			H_\tau \! (\! x_0 |x_1, \!\dots,\! x_{n+1} \!) -H_\tau \! ( \! x_0 |x_{-1}, \!\dots,\! x_{- n - 1}\!) =H_\tau \! (\! x_0|x_1, \!\dots ,\! x_n \!) -H_\tau \! ( \! x_0 |x_{-1}, \! \dots, \! x_{-n} \! ).
	\end{equation*}
	By induction on $n$, we get
	\begin{equation*}
	\begin{aligned}
		&H_\tau (x_0|x_1, \dots ,x_n) -H_\tau (x_0 |x_{-1}, \dots, x_{-n}) =H_\tau (x_0|x_1) -H_\tau (x_0 |x_{-1})\\
		&\quad =H_\tau (x_0|x_1) -H_\tau (x_1 |x_0) =H_\eta (x_0|x_1) -H_\eta (x_1 |x_0).
	\end{aligned}
	\end{equation*}
	By taking the limit as $n \to +\infty$, \eqref{ccjcjjjnnnncnn} follows from \cite[Theorem~2.8.6]{ConformalF}.
\end{proof}

\begin{proof}[Proof of Theorem~\ref{thm: properties of entropies}~(2)]
	First, $\rho \in \cM_{2,F}$ can be verified directly by Definition~\ref{def: invariant measures}~(2).
	
	For an arbitrary $\eta \in \cM_{2,F}$, by Proposition~\ref{3props: relations between invariant measure spaces}, there is $\nu \in \cM_{\omega, F}$ with $\eta =\nu \circ \pi_{01}^{-1}$. Note that $(\cO_{\Z} (F), \tsigma)$ can be seen as Rokhlin's natural extension of $(\cO_\omega (F), \sigma)$, see \cite[Remark~2.7.3]{ConformalF}. Thus, there is a $\tsigma$-invariant Borel probability measure $\tau$ on $\cO_{\Z} (F)$ such that $\nu =\tau \circ \pi_\omega^{-1}$, see \cite[Theorem~2.7.1]{ConformalF}. Then we get $\eta =\nu \circ \pi_{01}^{-1} =\tau \circ \pi_{01}^{-1}$, where $\tau \in \cM_{\Z,F}$. This shows $\pi_{01*} (\cM_{\Z,F}) =\cM_{2,F}$. According to \cite[Lemma~1.1]{Miller1999Invariant}, any correspondence on a compact metric space whose image is always non-empty has a measurable selection. Applying to the correspondence $\pi_{01*}^{-1}$
    gives a measurable map $\Phi : \cM_{2,F} \rightarrow \cM_{\Z,F}$ satisfying $\Phi (\eta) \circ \pi_{01}^{-1} =\eta$ for all $\eta \in \cM_{2,F}$. Recall $m \in \cM (\cM_{2,F})$. Define $m_\Z := m \circ \Phi^{-1} \in \cM (\cM_{\Z,F})$, then 
    define $m_\omega \in \cM (\cM_{\omega, F})$, $\tau_m \in \cM_{\Z, F}$, and $\nu_m \in \cM_{\omega, F}$ as follows:
    \begin{alignat}{9}
        &\cM_{\Z, F}& & \stackrel{\pi_{\omega *}}{\longrightarrow}&& \cM_{\omega, F} && \stackrel{\pi_{01*}}{\longrightarrow}&& \cM_{2,F}\\
        &m_\Z && \stackrel{\circ \pi_{\omega *}^{-1}}{\longmapsto} && m_\omega && \stackrel{\circ \pi_{01*}^{-1}}{\longmapsto} && m\label{1nvjfkr}\\
        \tau_m := &\int \! \tau \, \mathrm{d}& m_\Z (\tau) & \stackrel{\circ \pi_\omega^{-1}}{\longrightarrow} & \nu_m := &\int \! \nu \, \mathrm{d}& m_\omega (\nu)& \stackrel{\circ \pi_{01}^{-1}}{\longrightarrow} & \rho =&\int \! \eta \, \mathrm{d} m (\eta).\label{2nvjfkr}
    \end{alignat}
    Then their projection relations are clear as shown above.

	Applying Corollary~\ref{vmvmmvnqz} to the topological dynamical system $(\cO_\omega (F), \sigma)$ gives
	\begin{equation*}
		H_{\nu_m} (x_0 |x_1, x_2, \dots) =\int_{\cM_{\omega, F}} \! H_\nu (x_0 |x_1, x_2, \dots) \, \mathrm{d} m_\omega (\nu).
	\end{equation*}
	By the first relations in \eqref{1nvjfkr} and \eqref{2nvjfkr}, this implies
	\begin{equation}\label{cckcjnnzbzbzv}
		H_{\tau_m} (x_0 |x_1, x_2, \dots) =\int_{\cM_{\Z, F}} \! H_\tau (x_0 |x_1, x_2, \dots) \, \mathrm{d} m_\Z (\tau).
	\end{equation}
	Similarly, by applying Corollary~\ref{vmvmmvnqz} to the topological dynamical system $(\cO_{-\omega} (F), \reflectbox{$\sigma$})$, where $\cO_{-\omega} (F) =\{ (\dots, x_{-2}, x_{-1}, x_0) :x_i \in X$ and $x_i \in F(x_{i-1})$ for all $i \in \Z_{\leqslant 0} \}$ and $\reflectbox{$\sigma$} (\dots, x_{-1}, x_0) =(\dots, x_{-2}, x_{-1})$, we can get
	\begin{equation}\label{cckcjnnzbzbzv2}
		H_{\tau_m} (x_0 |x_{-1}, x_{-2}, \dots) =\int_{\cM_{\Z, F}} \! H_\tau (x_0 |x_{-1}, x_{-2}, \dots) \, \mathrm{d} m_\Z (\tau).
	\end{equation}
	By $\tau_m \circ \pi_{01}^{-1} =\rho$ and Lemma~\ref{xjxjw9ic}, the equalities \eqref{cckcjnnzbzbzv} and \eqref{cckcjnnzbzbzv2} imply
	\begin{align*}
		H_\rho (x_0 |x_1) &-H_\rho (x_1 |x_0) =H_{\tau_m} (x_0 |x_1, x_2, \dots) -H_{\tau_m} (x_0 |x_{-1}, x_{-2}, \dots)\\
		&= \int_{\cM_{\Z, F}} \! \bigl( H_\tau (x_0 |x_1, x_2, \dots) -H_\tau (x_0 |x_{-1}, x_{-2}, \dots) \bigr) \, \mathrm{d} m_\Z (\tau)\\
		&=\int_{\cM_{2,F}} \! \bigl( H_\eta (x_0 |x_1) -H_\eta (x_1 |x_0) \bigr) \, \mathrm{d} m(\eta),
	\end{align*}
    where the last equality is by Lemma~\ref{xjxjw9ic} and $m_\Z \circ \pi_{01*}^{-1} =m$.
	This proves \eqref{vkkvkkk}.
\end{proof}

 \appendix

\subsection*{Acknowledgments} This research began in 2023, when C. Siqueira was partially supported by CNPq/MCTI/FNDCT project 406750/2021-1, Brazil. From September 2025 to September 2026, C. Siqueira visited Daniel Smania at ICMC-USP (São Carlos, Brazil), and he is grateful to him for his support and warm hospitality. Y. Zhang is partially supported by the National Natural Science Foundation (No. 12671216), the Natural Science Foundation of Anhui Province (No. 2608085J001), the Startup Foundation
for Introducing Talent of Anhui University of Science and Technology (No. YJ20240010), and the USTC-AUST Mathematics Basic Discipline Research Center.

\bibliographystyle{amsplain}
\bibliography{oi}

\end{document}